\documentclass[letterpaper,11pt]{article}
\usepackage[margin=1in]{geometry}
\usepackage[T1]{fontenc}
\usepackage{lmodern}
\usepackage{amsmath,amssymb,amsthm,mathtools,microtype}
\usepackage{enumitem,aliascnt,xcolor}
\usepackage[colorlinks=true,linkcolor=blue,citecolor=red,urlcolor=blue]{hyperref}
\usepackage[nameinlink,noabbrev]{cleveref}
\usepackage{comment}
\usepackage{graphicx,subfig,float}

\newtheorem{theorem}{Theorem}[section]
\newaliascnt{lemma}{theorem}\newtheorem{lemma}[lemma]{Lemma}\aliascntresetthe{lemma}
\newaliascnt{corollary}{theorem}\newtheorem{corollary}[corollary]{Corollary}\aliascntresetthe{corollary}
\newaliascnt{proposition}{theorem}\newtheorem{proposition}[proposition]{Proposition}\aliascntresetthe{proposition}
\newaliascnt{definition}{theorem}\newtheorem{definition}[definition]{Definition}\aliascntresetthe{definition}
\theoremstyle{remark}\newtheorem{remark}[theorem]{Remark}

\numberwithin{equation}{section}
\newcommand{\Poi}{\mathrm{Poi}}
\newcommand{\R}{\mathbb R}
\newcommand{\C}{\mathbb C}
\newcommand{\E}{\mathbb E}

\newcommand{\cM}{\mathcal M}
\newcommand{\Pp}{\mathbb P}
\newcommand{\K}{\mathbf K}
\newcommand{\eps}{\varepsilon}
\newcommand{\cP}{\mathcal P}

\newcommand{\cG}{\mathcal G}
\newcommand{\norm}[1]{\left\lVert#1\right\rVert}

\DeclareMathOperator{\supp}{supp}
\DeclareMathOperator{\dist}{dist}
\DeclareMathOperator{\Var}{Var}\DeclareMathOperator{\Rea}{Re}
\DeclareMathOperator{\Ima}{Im}
\allowdisplaybreaks[1]
\setlist[itemize]{topsep=4pt,itemsep=2pt}

\usepackage{prettyref}
\newrefformat{eq}{(\hyperref[#1]{\getrefnumber{#1}})}
\newrefformat{e}{(\hyperref[#1]{\getrefnumber{#1}})}
\newrefformat{thm}{Theorem~\hyperref[#1]{\getrefnumber{#1}}}
\newrefformat{th}{Theorem~\hyperref[#1]{\getrefnumber{#1}}}
\newrefformat{chap}{Chapter~\hyperref[#1]{\getrefnumber{#1}}}
\newrefformat{sec}{Section~\hyperref[#1]{\getrefnumber{#1}}}
\newrefformat{seca}{Section~\hyperref[#1]{\getrefnumber{#1}}}
\newrefformat{algo}{Algorithm~\hyperref[#1]{\getrefnumber{#1}}}
\newrefformat{fig}{Figure~\hyperref[#1]{\getrefnumber{#1}}}
\newrefformat{tab}{Table~\hyperref[#1]{\getrefnumber{#1}}}
\newrefformat{rmk}{Remark~\hyperref[#1]{\getrefnumber{#1}}}
\newrefformat{clm}{Claim~\hyperref[#1]{\getrefnumber{#1}}}
\newrefformat{def}{Definition~\hyperref[#1]{\getrefnumber{#1}}}
\newrefformat{cor}{Corollary~\hyperref[#1]{\getrefnumber{#1}}}
\newrefformat{lmm}{Lemma~\hyperref[#1]{\getrefnumber{#1}}}
\newrefformat{lem}{Lemma~\hyperref[#1]{\getrefnumber{#1}}}
\newrefformat{prop}{Proposition~\hyperref[#1]{\getrefnumber{#1}}}
\newrefformat{pr}{Proposition~\hyperref[#1]{\getrefnumber{#1}}}
\newrefformat{app}{Appendix~\hyperref[#1]{\getrefnumber{#1}}}
\newrefformat{apx}{Appendix~\hyperref[#1]{\getrefnumber{#1}}}
\newrefformat{ex}{Example~\hyperref[#1]{\getrefnumber{#1}}}
\newrefformat{exer}{Exercise~\hyperref[#1]{\getrefnumber{#1}}}
\newrefformat{soln}{Solution~\hyperref[#1]{\getrefnumber{#1}}}
\newrefformat{subsec}{Section~\hyperref[#1]{\getrefnumber{#1}}}
\newrefformat{defn}{Definition~\hyperref[#1]{\getrefnumber{#1}}}
\newrefformat{remark}{Remark~\hyperref[#1]{\getrefnumber{#1}}}
\newrefformat{property}{\hyperref[#1]{\getrefnumber{#1}}}

\newcommand{\pth}[1]{\left( #1 \right)}
\newcommand{\qth}[1]{\left[ #1 \right]}
\newcommand{\sth}[1]{\left\{ #1 \right\}}
\newcommand{\bpth}[1]{\Bigg( #1 \Bigg)}
\newcommand{\bqth}[1]{\Bigg[ #1 \Bigg]}

\newcommand{\stepa}[1]{\overset{\rm (a)}{#1}}
\newcommand{\stepb}[1]{\overset{\rm (b)}{#1}}
\newcommand{\stepc}[1]{\overset{\rm (c)}{#1}}
\newcommand{\stepd}[1]{\overset{\rm (d)}{#1}}
\newcommand{\stepe}[1]{\overset{\rm (e)}{#1}}


\begin{document}
\title{Local statistical adaptation of the nonparametric maximum likelihood estimator in mixture models}
\author{Yanjun Han\thanks{Department of Mathematics and Center for Data Science, Courant Institute School of Mathematics, Computing, and Data Science, New York University. Email: \texttt{yanjunhan@nyu.edu}.}
\and Uriel Mart\'inez Le\'on\thanks{Center for Data Science, Courant Institute School of Mathematics, Computing, and Data Science, New York University. Email: \texttt{um2065@nyu.edu}.}
\and Jian Qian\thanks{Department of AI and Data Science, The University of Hong Kong. Email: \texttt{jianqian@hku.hk}.}}
\date{}\maketitle

\begin{abstract}
We establish a local adaptation property of the nonparametric maximum likelihood estimator (NPMLE) for one-dimensional Gaussian and Poisson mixtures. Without knowledge of the target interval, the NPMLE achieves a nearly parametric rate for squared Hellinger risk on each fixed bounded interval, uniformly over all mixing distributions. More generally, the NPMLE's local Hellinger risk scales optimally with the interval length. Combined with a truncation argument, our local results recover, up to logarithmic factors, the known global Hellinger rates under support or tail restrictions on the mixing distribution. Our local bounds also show that a simple plug-in estimator based on the NPMLE attains a nearly optimal rate for Fisher's species problem. 

Our proof uses an empirical process argument that, crucially, compares the NPMLE with locally perturbed mixing distributions. A key step is to control the boundary effects arising from the difference between localizing the mixing distribution and localizing the mixture density. We bound this discrepancy by a new functional inequality that may be of independent interest.
\end{abstract}

\tableofcontents

\section{Introduction}\label{sec:model}
The nonparametric maximum likelihood estimator (NPMLE), introduced in \cite{KieferWolfowitz1956}, is a widely used method for fitting mixture models. Let $\{p_\theta:\theta\in\Theta\}$ be a parametric family of densities with respect to a common dominating measure, and let $\cP(\Theta)$ denote the set of all probability measures on $\Theta$. Each $G\in\cP(\Theta)$ induces a mixture density
\[
p_G(x):=\int_\Theta p_\theta(x)\,dG(\theta),
\]
where $G$ is called the mixing distribution, or prior. Given observations $X_1,\ldots,X_n$, the NPMLE is obtained by maximizing the log-likelihood over $\cP(\Theta)$:
\begin{equation}
\widehat G\in\operatorname*{arg\,max}_{G\in\cP(\Theta)}
\sum_{i=1}^n\log p_G(X_i).
\label{eq:NPMLE}
\end{equation} 
Principal examples include the Gaussian location mixture $p_\theta=N(\theta,I)$ and the Poisson mixture $p_\theta=\Poi(\theta)$. The appeal of the NPMLE in \eqref{eq:NPMLE} lies in its computational tractability (the log-likelihood is concave in $G$, allowing the use of various optimization methods \cite{FrankWolfe1956,KoenkerMizera2014,yan2024learning}), flexibility (the same maximum likelihood principle applies across mixture models and requires no tuning parameters; see \cite{han2025besting} for an example), and statistical accuracy, measured by how closely the fitted mixture density $p_{\widehat{G}}$ approximates the true mixture density $p_{G^\star}$.

The statistical properties of the NPMLE have been extensively studied. In a standard setting, the observations $X_1,\ldots,X_n$ are i.i.d. drawn from a true mixture density $p_{G^\star}$, and the density estimation performance of the NPMLE is measured by the squared Hellinger distance $H^2(p_{\widehat G}, p_{G^\star})$, defined as
\begin{equation}\label{eq:Hellinger-global}
H^2(f,g) = \int (\sqrt{f}-\sqrt{g})^2
\end{equation}
for densities $f$ and $g$. The analysis typically assumes that the true prior $G^\star$ belongs to a class $\cG$ and applies the general empirical process theory of maximum likelihood estimation to bound $H^2(p_{\widehat G}, p_{G^\star})$ in terms of the covering or bracketing numbers of the density class $\{p_G: G\in \cG\}$ \cite{wong1995probability,geer2000empirical}. For example, in the Gaussian mixture model, the NPMLE is known to attain nearly optimal rates for mixture density estimation over a variety of prior classes in one dimension \cite{genovese2000rates,GhosalVanDerVaart2001,Zhang2009,PolyanskiyWu2021,ChenWu2026,hundrieser2026minimax}, with extensions to multiple dimensions \cite{SahaGuntuboyina2020,SoloffGuntuboyinaSen2025}. Similar analyses have been carried out for other mixture models, including Poisson mixtures \cite{jana2025optimal,shen2022empirical}, normal variance mixtures \cite{ghosal2007posterior,han2026empirical}, and $\chi^2$ mixtures \cite{ignatiadis2025empirical}, to name a few. 

In this paper, we ask a complementary question: can the NPMLE achieve a uniform \emph{local} Hellinger guarantee without imposing any restrictions on the mixing distribution $G^\star$? For one-dimensional densities $f,g$ and an interval $I\subseteq\R$, let
\begin{equation}\label{eq:Hellinger-local}
H^2(f,g;I)=\int_I(\sqrt f-\sqrt g)^2
\end{equation}
denote the local squared Hellinger distance on $I$, so that $H^2(f,g)=H^2(f,g;\R)$. For the Gaussian and Poisson mixture families, we show that, for every deterministic interval $I$ with ``length'' $L(I)\ge1$,
\begin{equation}\label{eq:target}
\sup_{G^\star\in\cP(\Theta)}
\E H^2(p_{\widehat G},p_{G^\star};I)
\le 
\frac{L(I)}{n}\cdot\mathrm{polylog}(n). 
\end{equation}
Here $\Theta=\R$ for Gaussian location mixtures and $\Theta=\R_+$ for Poisson mixtures. For $I=[a,b]$, the \emph{length function} is
\begin{equation}\label{eq:interval-length}
L(I)=
\begin{cases}
b-a,
& \text{for Gaussian location mixtures},\\
\sqrt b-\sqrt a,
& \text{for Poisson mixtures}.
\end{cases}
\end{equation}
The geometry behind the length function will be discussed later. 

The bound \eqref{eq:target} reveals a strong local adaptation property of the NPMLE. We highlight three aspects: 
\begin{enumerate}
    \item \emph{Uniformity over mixing distributions.} For Gaussian location mixtures, the NPMLE satisfies
    \[
    \sup_{G^\star\in\cP(\R)} \E H^2(p_{\widehat G},p_{G^\star};I) =\widetilde O(1/n)
    \]
    on any fixed interval of bounded length, such as $I=[-1,1]$, without support, tail, or complexity restrictions on $G^\star$. In other words, the same upper bound applies whether $I$ contains all of the mixing mass or only a vanishing fraction of it, and regardless of how the remaining mass is distributed outside $I$. This contrasts sharply with global Hellinger loss, under which no estimator can be uniformly consistent over the unrestricted class of mixing distributions. 

    \item \emph{Adaptation to the target interval.} The NPMLE is computed by maximizing the global likelihood over $\cP(\Theta)$, without knowing the target interval $I$. Nevertheless, the same fitted density satisfies \eqref{eq:target} for each deterministic interval, with dependence on $I$ only through the length function $L(I)$. Therefore, the NPMLE, a single global fit, adapts to every interval on which its accuracy is assessed, without requiring a separate fit or interval-dependent tuning.

    \item \emph{Near-optimality.}
    The upper bound is complemented by the minimax lower bound
    \begin{equation}\label{eq:minimax-LB}
    \inf_{\widehat G}
    \sup_{G^\star\in\cP(\Theta)}
    \E H^2(p_{\widehat G},p_{G^\star};I)
    \ge c\min\left\{\frac{L(I)}{n},\,1\right\},
    \end{equation}
    valid for every deterministic interval with $L(I)\ge1$, where $c>0$ is an absolute constant. Consequently, the length function $L(I)$ governs the minimax difficulty of local density estimation on $I$, and the unconstrained NPMLE is adaptively near-optimal up to logarithmic factors.
\end{enumerate}

Beyond revealing that the NPMLE adapts locally on every interval and uniformly over all mixing distributions, the local guarantee \eqref{eq:target} also connects to existing global theory of the NPMLE: under support or tail restrictions on $G^\star$, \eqref{eq:target} recovers existing global Hellinger rates up to logarithmic factors (see \prettyref{cor:global-gaussian} and \prettyref{cor:global-poisson} later). These bounds follow by choosing a support set containing most of the mixing mass, enlarging it to account for tails, and combining the local guarantee \eqref{eq:target} with a truncation bound outside that set. The dependence of global rates on $G^\star$ thus arises through the effective support of $G^\star$ and the mass left outside it. 

\begin{figure}[!t]
    \centering
    \includegraphics[width=\textwidth]{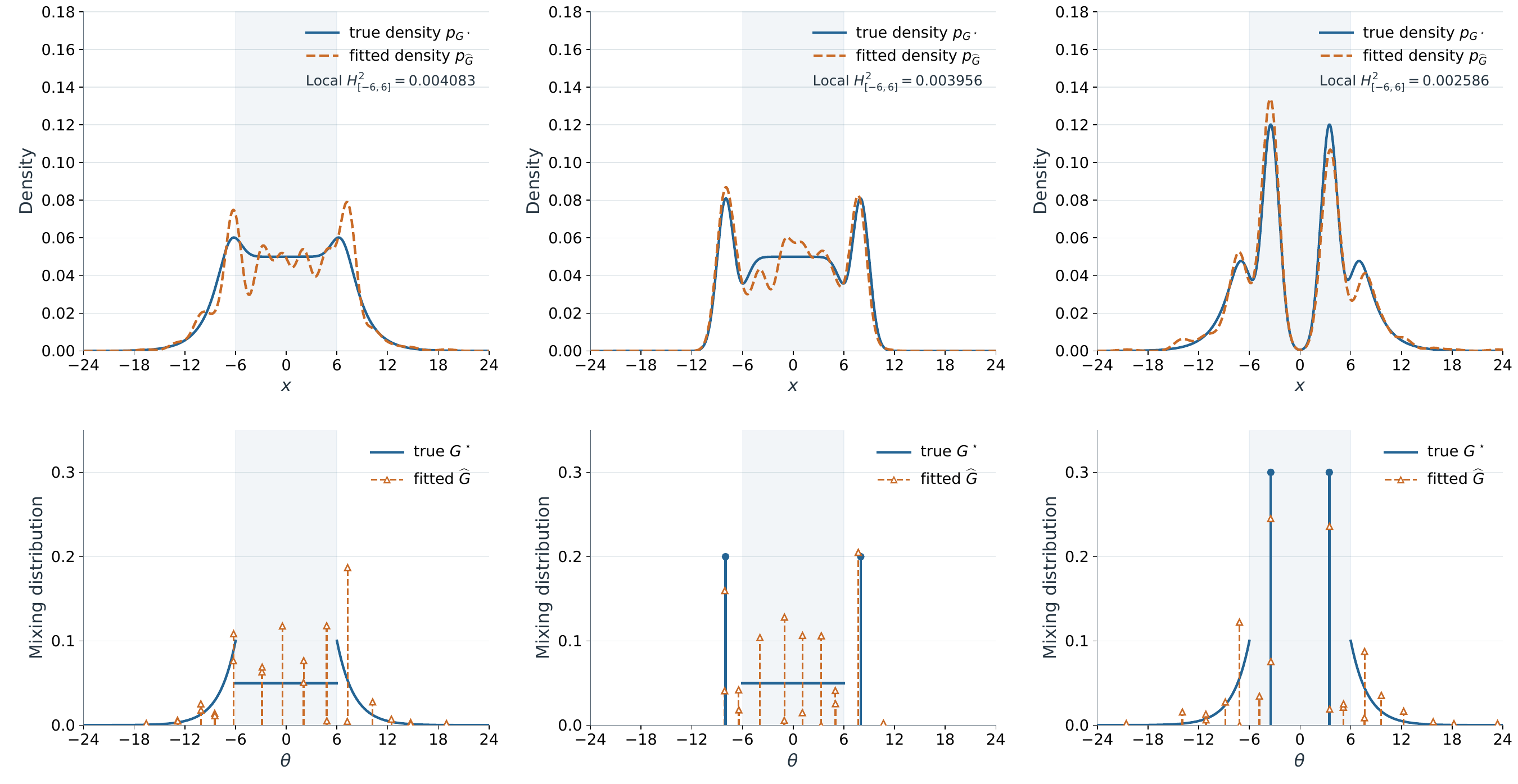}
    \caption{Top row: True and fitted mixture densities $p_{G^\star}$ and $p_{\widehat G}$. Bottom row: True and fitted mixing distributions $G^\star$ and $\widehat G$, where we use dots/triangles for discrete masses and lines for continuous densities. The sample size is $n=500$, and the target interval $I=[-6,6]$ is shaded. Each plot shows one representative run; the reported local squared Hellinger losses are averaged over $100$ independent runs. The NPMLE is approximated on a uniform grid spanning $[X_{\min},X_{\max}]$, with spacing $0.02$.}
    \label{fig:Hellinger}
\end{figure}

The same connection also gives a more refined view of local adaptation. Although \eqref{eq:target} is sharp in the \emph{worst case} and almost matched by the minimax lower bound in \eqref{eq:minimax-LB}, the local risk can be smaller for a given $G^\star$. For instance, suppose that $I$ is long but $G^\star|_I$ is concentrated on a few atoms. We may then apply \eqref{eq:target} on short intervals around those atoms, sum the resulting bounds, and use truncation to control the remainder. The resulting upper bound on $\E H^2(p_{\widehat G},p_{G^\star};I)$ reflects the local structure of $G^\star$ and can be smaller than the worst-case bound \eqref{eq:target} for the entire interval $I$. \prettyref{fig:Hellinger} illustrates such an example of \emph{instance-level} adaptation. Taking the left panel as a reference, we simplify $G^\star$ outside $I=[-6,6]$ in the middle panel and within $I$ in the right panel; the corresponding $G^\star$s are displayed in the bottom row. The top row illustrates the statistical adaptation of interest: the local Hellinger loss changes little when we simplify $G^\star$ outside $I$, but decreases substantially when we change $G^\star|_I$ from continuous to discrete. The bottom row suggests a stronger \emph{structural adaptation} of the NPMLE: the number of support points of $\widehat G$ in $I$ is substantially smaller in the right panel, where $G^\star|_I$ has only a few atoms. This observation is consistent with the structural adaptation established in a very recent work \cite{han2026self} under compact-support restrictions on both $G^\star$ and $\widehat G$; whether an analogous local result holds without these restrictions remains open.

We also remark that establishing \eqref{eq:target} presents distinct technical challenges and requires a careful adaptation of empirical process arguments to the local setting. Existing global analyses rely on the inequality $\ell_n(\widehat G)\ge\ell_n(G^\star)$, where $\ell_n$ denotes the log-likelihood. This comparison alone, however, allows underfitting on $I$ to be offset by overfitting outside $I$. Our analysis crucially exploits the full maximizing property of $\widehat G$ through comparisons with locally perturbed mixing distributions. A central obstacle is that the Gaussian and Poisson kernels spread the effects of these perturbations beyond $I$, creating boundary effects that obstruct a direct localization argument. We control these effects through new functional inequalities in the spirit of \cite{JiangZhang2009,shen2022empirical,ChenWu2026}, which may also be of independent interest. We defer detailed comparisons with existing approaches to \prettyref{subsec:discussion}. 

\subsection{Local Hellinger guarantees in mixture models}
\paragraph{Gaussian location mixtures.}
We start from the local Hellinger guarantee \eqref{eq:target} for one-dimensional Gaussian location mixtures. Let
\begin{equation}
 \phi(x)=(2\pi)^{-1/2}e^{-x^2/2},
 \qquad
 p_G(x)=\int_\R \phi(x-\theta)\,dG(\theta),
 \label{eq:model-density}
\end{equation}
be the Gaussian pdf and mixture pdf for a probability measure $G\in\cP(\R)$. We assume that the observations $X_1,\ldots,X_n$ are i.i.d. drawn from $p_{G^\star}$, for some unknown $G^\star\in \cP(\R)$. For a deterministic tolerance $\varepsilon_n\ge0$, define the (random) set of approximate MLEs
\begin{equation}
 \mathcal M_n(\varepsilon_n)
 =\left\{G\in\cP(\R):
 P_n\log p_G\ge\sup_{H\in\cP(\R)}P_n\log p_H-\varepsilon_n\right\}, 
 \label{eq:approx-MLE}
\end{equation}
where $P_n=\frac1n\sum_{i=1}^n\delta_{X_i}$ denotes the empirical distribution. This set is nonempty, and uniqueness of the NPMLE gives $\mathcal M_n(0)=\{\widehat G\}$. Our first result shows that the local guarantee \eqref{eq:target} holds simultaneously for all approximate MLEs.  

\begin{theorem}
\label{thm:local-gaussian}
For Gaussian mixtures, there exists an absolute constant $C<\infty$ such that, for every $n\ge 2$, every $\delta\in(0,1)$, every $G^\star\in\cP(\R)$, every deterministic $\varepsilon_n\ge0$, and every deterministic interval $I=[a,b]\subseteq\R$ with $b-a\le1$,
\begin{equation*}
 \Pp_{G^\star}\Bigl\{\sup_{\widetilde G\in\cM_n(\varepsilon_n)}
 H^2(p_{\widetilde G},p_{G^\star};I)>C\Big(\frac{\log^5 n+\log(1/\delta)}{n}+\varepsilon_n\Big)
 \Bigr\}\le\delta.
\end{equation*}
As a result, for every $\widetilde G\in \cM_n(\varepsilon_n)$ and every deterministic interval $I=[a,b]\subseteq\R$ with $b-a\ge1$, 
\begin{equation*}
 \sup_{G^\star\in \cP(\R)}\E_{G^\star} H^2(p_{\widetilde G}, p_{G^\star}; I) \le C(b-a)\Big(\frac{\log^5 n}{n}+\varepsilon_n\Big). 
\end{equation*}
\end{theorem}

In \prettyref{thm:local-gaussian}, the constant $C$ is uniform in $(G^\star,\varepsilon_n,\delta,I)$, and the bounds hold simultaneously for all approximate MLEs. Both bounds allow $I$ to depend on $n$, and the second bound follows from the first by partitioning $I$ into intervals of length at most $1$. Taking $\varepsilon_n=0$ yields \eqref{eq:target} for the exact NPMLE; we make no attempt to optimize the logarithmic factor. The same result also holds in the independent but not identically distributed (i.n.i.d., or compound) setting, where $X_i\sim N(\theta_i,1)$ independently for $i=1,\ldots,n$, with $G^\star$ replaced by the empirical distribution of the means, $G_n=\frac{1}{n}\sum_{i=1}^n\delta_{\theta_i}$. We discuss this extension in \prettyref{app:compound}.

Our next result shows that the local Hellinger guarantee achieved by the NPMLE (as well as approximate MLEs with a small enough $\eps_n$) is near-optimal in the minimax sense. 
\begin{theorem}\label{thm:gaussian-LB}
For Gaussian mixtures, there exists an absolute constant $c>0$ such that, for every $n\ge2$ and every deterministic interval $I=[a,b]$ with $b-a\ge1$,
\begin{equation*}
\inf_{\widehat G}\sup_{G^\star\in\cP(\R)}
\E_{G^\star} H^2(p_{\widehat G},p_{G^\star};I)
\ge c\min\Big\{\frac{b-a}{n},1\Big\}.
\end{equation*}
\end{theorem}

Combining \prettyref{thm:local-gaussian} and \prettyref{thm:gaussian-LB}, we conclude that the same unconstrained NPMLE achieves a nearly minimax optimal local Hellinger risk on every deterministic interval of length at least $1$, without knowledge of the target interval. This also justifies the length function of an interval $I=[a,b]$ to be $b-a$ for Gaussian location mixtures. We also expect that the lower bound in \prettyref{thm:gaussian-LB} can be sharpened by additional logarithmic factors in $n$; see, e.g., \cite{Kim2014,PolyanskiyWu2021,KimGuntuboyina2022}. We do not pursue this refinement, as our main focus is on the dependence on the interval length $b-a$ rather than the exact dependence on $n$.


\paragraph{Poisson mixtures.} Next we establish similar results for Poisson mixtures. With a slight abuse of notation, let
\begin{equation}\label{eq:poisson-pmf}
\Poi(x; \theta) = e^{-\theta}\frac{\theta^x}{x!}, \qquad p_G(x) = \int_{\R_+} \Poi(x;\theta) dG(\theta)
\end{equation}
be the Poisson pmf and mixture pmf for $x\in\mathbb N:=\{0,1,2,\ldots\}$ and a probability measure $G\in \cP(\R_+)$. Since Poisson random variables take discrete values, the local squared Hellinger distance on $I\subseteq\R_+$ becomes a sum: 
\begin{equation}
 H^2(p_G,p_H;I)
 =\sum_{x\in I\cap\mathbb N}\bigl(\sqrt{p_G(x)}-\sqrt{p_H(x)}\bigr)^2.
 \label{eq:poi-hellinger}
\end{equation}
Under the same sampling model $X_1,\dots,X_n\sim p_{G^\star}$ and the definition of approximate MLEs in \eqref{eq:approx-MLE} with $\cP(\R)$ replaced by $\cP(\R_+)$, we have the following counterpart of \prettyref{thm:local-gaussian}. 

\begin{theorem}
\label{thm:local-poisson}
For Poisson mixtures, there exists an absolute constant $C<\infty$ such that, for every $n\ge 2$, every $\delta\in(0,1)$, every $G^\star\in\cP(\R_+)$, every deterministic $\varepsilon_n\ge0$, and every deterministic interval $I=[a,b]\subseteq\R_+$ with $\sqrt{b}-\sqrt{a}\le1$,
\begin{equation*}
 \Pp_{G^\star}\Bigl\{\sup_{\widetilde G\in\cM_n(\varepsilon_n)}
 H^2(p_{\widetilde G},p_{G^\star};I)>C\Big(\frac{\log^5 n+\log(1/\delta)}{n}+\varepsilon_n\Big)
 \Bigr\}\le\delta.
\end{equation*}
As a result, for every $\widetilde G\in \cM_n(\varepsilon_n)$ and every deterministic interval $I=[a,b]\subseteq\R_+$ with $\sqrt{b}-\sqrt{a}\ge1$, 
\begin{equation*}
 \sup_{G^\star\in \cP(\R_+)}\E_{G^\star} H^2(p_{\widetilde G}, p_{G^\star}; I) \le C(\sqrt{b}-\sqrt{a})\Big(\frac{\log^5 n}{n}+\varepsilon_n\Big). 
\end{equation*}
\end{theorem}

Although the probabilistic statements in \prettyref{thm:local-poisson} and \prettyref{thm:local-gaussian} are similar, they use different length functions and hence different notions of what constitutes a ``sufficiently local'' interval: the condition $b-a\le1$ in the first bound for Gaussian location mixtures is replaced by $\sqrt{b}-\sqrt{a}\le1$ for Poisson mixtures. In fact, the natural coordinate for the observation space $x\in\mathbb N$ in the Poisson setting is $\sqrt{x}$, corresponding to the variance-stabilizing transformation for Poisson distributions. Indeed, Okamoto's inequality (see \cite[Eqs.~(15.21)--(15.22)]{PW-it}), a consequence of the standard Chernoff bound, states that for $X\sim\Poi(\theta)$ and $t\ge0$,
\begin{equation*}
\Pp(|\sqrt{X}-\sqrt{\theta}|\ge t)\le2e^{-t^2}.
\end{equation*}
As a result, the transformation $X\mapsto\sqrt{X}$ yields Gaussian-type tail decay around $\sqrt{\theta}$. An observation $X\sim \Poi(\theta)$ therefore satisfies $|\sqrt{X}-\sqrt{\theta}|=O_{\Pp}(1)$, motivating localization in the square-root coordinate.

For a fixed interval $I$ containing finitely many integers, earlier work \cite{LambertTierney1984,BohningPatilea2005} established joint asymptotic normality of the fitted Poisson probabilities $(p_{\widehat G}(x):x\in I)$ around their true values $(p_{G^\star}(x):x\in I)$, under assumptions on $G^\star$ such as bounded support and density lower bounds. Beyond providing a non-asymptotic guarantee, \prettyref{thm:local-poisson} captures the square-root geometry and leads to a stronger result: the interval $I=[j^2,(j+1)^2]$ has length $1$ in the square-root coordinate, while the number of integers it contains grows to infinity as $j\to\infty$. \prettyref{thm:local-poisson} controls not only the estimation error at each $x\in I\cap \mathbb N$, but also the aggregate error over all $x\in I\cap \mathbb N$, measured by the local Hellinger distance $H(p_{\widehat G},p_{G^\star};I)$, at the $n^{-1/2}\mathrm{polylog}(n)$ scale, uniformly over $j$ and $G^\star$. 


The next result shows that the square-root coordinate is intrinsic to the estimation problem, and justifies the length function of an interval $I=[a,b]$ to be $\sqrt{b}-\sqrt{a}$ for Poisson mixtures.
\begin{theorem}\label{thm:poisson-LB}
For Poisson mixtures, there exists an absolute constant $c>0$ such that, for every $n\ge2$ and every deterministic interval $I=[a,b]\subseteq\R_+$ with $\sqrt{b}-\sqrt{a}\ge1$,
\begin{equation*}
\inf_{\widehat G}\sup_{G^\star\in\cP(\R_+)}
\E_{G^\star} H^2(p_{\widehat G},p_{G^\star};I)
\ge c\min\Big\{\frac{\sqrt{b}-\sqrt{a}}{n},1\Big\}.
\end{equation*}
\end{theorem}

\subsection{Statistical applications}
\paragraph{Implications for global guarantees.}
The local bounds in \prettyref{thm:local-gaussian} yield the following global Hellinger guarantee for approximate MLEs.

\begin{corollary}\label{cor:global-gaussian}
For Gaussian mixtures, there exist absolute constants $C,c_0>0$ such that, for every $n\ge 2$, every $G^\star\in\cP(\R)$, every deterministic $\varepsilon_n\ge0$, and every measurable choice $\widetilde G\in\cM_n(\varepsilon_n)$,
\begin{equation*}
\E_{G^\star} H^2(p_{\widetilde G},p_{G^\star})
\le C\inf_{\text{compact }S\subseteq\R}\Big(
\bigl|S+[-c_0\sqrt{\log n},c_0\sqrt{\log n}]\bigr|\Big(\frac{\log^5 n}{n}+\varepsilon_n\Big)
+G^\star(S^c)
\Big).
\end{equation*}
Here for subsets $A,B\subseteq\R$, $A+B=\{a+b:a\in A,\ b\in B\}$ is their Minkowski sum, and $|A|$ denotes the Lebesgue measure.
\end{corollary}

\prettyref{cor:global-gaussian} gives an upper bound that reflects the structure of $G^\star$. One can choose a compact set $S$ containing most of the mass of $G^\star$, enlarge it by $c_0\sqrt{\log n}$ to account for Gaussian tails, and pay a truncation cost of $G^\star(S^c)$. This argument offers an alternative view of known global rates: We recover them by summing local bounds that hold uniformly over all mixing distributions, using assumptions on $G^\star$ only to choose $S$ and control the truncation error.

For comparison, when $d=1$, Saha and Guntuboyina \cite[Theorem~2.1]{SahaGuntuboyina2020} show that for every nonempty compact set $S\subseteq\R$ and every $M\ge\sqrt{10\log n}$, the NPMLE satisfies
\[
\E_{G^\star} H^2(p_{\widehat G},p_{G^\star})
\le C\left\{
  \frac{M\log^{3/2} n}{n}\bigl|S+[-1,1]\bigr|
  +(\log n)\inf_{p\ge 1/\log n}
  \int_\R \left(\frac{2\dist(\theta,S)}{M}\right)^p\,dG^\star(\theta)
\right\}.
\]
For fixed $S$ and $M$, the integrand converges pointwise to $\mathbf{1}_{\{\theta\notin S\}}$ as $p\downarrow0$. In this sense, $G^\star(S^c)$ is the $p=0$ counterpart of the integral in their bound. Our proof based on \prettyref{thm:local-gaussian} yields this natural tail term directly, even when $G^\star$ has no finite moment of positive order.

In fact, \prettyref{cor:global-gaussian} recovers their bound up to logarithmic factors. To see this, take $\varepsilon_n=0$ and replace $S$ by $S'=S+[-M/2,M/2]$ in the corollary. By Markov's inequality,
\[
G^\star((S')^c)
=G^\star\bigl(\dist(\theta,S)>M/2\bigr)
\le \inf_{p\ge 1/\log n}
\int_\R \left(\frac{2\dist(\theta,S)}{M}\right)^p\,dG^\star(\theta).
\]
Since $M\ge\sqrt{10\log n}$, we can cover $S'+[-c_0\sqrt{\log n},c_0\sqrt{\log n}]$ by $O(M)$ translates of $S+[-1,1]$. This gives their bound with $\log^{3/2} n$ replaced by $\log^5 n$ in the first term and the prefactor $\log n$ removed from the second.

 Specializing \prettyref{cor:global-gaussian} (with $\varepsilon_n=0$) to several prior classes $\cG$ recovers the following density estimation guarantees for the NPMLE:
\begin{enumerate}
    \item When $\cG=\cP([-M,M])$ is the class of mixing distributions supported on $[-M,M]$, taking $S=[-M,M]$ in \prettyref{cor:global-gaussian} gives $\sup_{G^\star\in \cG}\E H^2(p_{\widehat G},p_{G^\star})=\widetilde O_M(\frac{1}{n})$, which is optimal up to logarithmic factors \cite{PolyanskiyWu2021}. 
    \item When $\cG=\{G\in\cP(\R):G\text{ is $1$-sub-Gaussian}\}$ is the class of $1$-sub-Gaussian priors, choosing $S=[-M,M]$ with $M=C\sqrt{\log n}$ for a sufficiently large constant $C$ in \prettyref{cor:global-gaussian} gives $\sup_{G^\star\in \cG}\E H^2(p_{\widehat G},p_{G^\star})=\widetilde O(\frac{1}{n})$, again optimal up to logarithmic factors \cite{PolyanskiyWu2021}.
    \item When $\cG=\{G\in\cP(\R):\sup_{t\ge0}t^pG(|\theta|>t)\le K^p\}$ is a weak $\ell_p$ ball with $p>0$, choosing $S=[-M,M]$ with $M\asymp n^{\frac{1}{p+1}}$ in \prettyref{cor:global-gaussian} yields $\sup_{G^\star\in \cG}\E H^2(p_{\widehat G},p_{G^\star})=\widetilde O_{p,K}(n^{-\frac{p}{1+p}})$, matching the lower bound in \cite{KimGuntuboyina2022} up to logarithmic factors.
    \item When $\cG$ consists of discrete priors whose $m$ heaviest atoms carry total mass at least $1-q^m$ for every $m\ge1$, with $q\in(0,1)$ fixed, taking $S$ to be the locations of the $\lceil\log n/\log(1/q)\rceil$ heaviest atoms gives $G^\star(S^c)\le 1/n$ and hence $\sup_{G^\star\in\cG}\E H^2(p_{\widehat G},p_{G^\star})=\widetilde O_q(\frac{1}{n})$. The atom locations are unrestricted, so $\cG$ includes priors with no finite moment of positive order, where the result of \cite[Theorem 2.1]{SahaGuntuboyina2020} does not directly apply. 
    \item\label{ex:example4} When $\cG$ consists of priors supported on at most $s$ points, taking $S=\supp(G^\star)$ gives $\sup_{G^\star\in \cG}\allowbreak \E H^2(p_{\widehat G},p_{G^\star}) = \widetilde O(\frac{s}{n})$, matching the lower bound of \cite[Lemma 2.4]{SahaGuntuboyina2020} up to logarithmic factors. More generally, the same rate holds locally whenever the restriction $G^\star|_I$ is supported on at most $s$ points. In this case, the proof of \prettyref{cor:global-gaussian} with $\R$ replaced by $I$ gives $\E H^2(p_{\widehat G},p_{G^\star};I)=\widetilde O(\frac{s}{n})$, regardless of the length of $I$ or the behavior of $G^\star$ outside $I$. This explains the local adaptation illustrated in \prettyref{fig:Hellinger}.
\end{enumerate}

For NPMLE upper bounds with state-of-the-art logarithmic factors in the first three examples and for finitely supported priors, we refer to \cite{Zhang2009,SahaGuntuboyina2020,MaWuYang2025,ChenWu2026,hundrieser2026minimax}. We also note that, when $G^\star$ is compactly supported and the NPMLE $\widehat G$ is constrained to the same compact set, the recent work \cite{ZhangVolgushev2026} establishes $H^2(p_{\widehat G},p_{G^\star})=O_{\Pp}(1/n)$ for finitely supported $G^\star$, without a logarithmic factor.

Similarly, we obtain the following Poisson counterpart of \prettyref{cor:global-gaussian}, which accounts for the square-root geometry. 

\begin{corollary}\label{cor:global-poisson}
For Poisson mixtures, there exist absolute constants $C,c_0>0$ such that, for every $n\ge2$, every $G^\star\in\cP(\R_+)$, every deterministic $\varepsilon_n\ge0$, and every measurable choice $\widetilde G\in\cM_n(\varepsilon_n)$,
\begin{equation*}
\E_{G^\star} H^2(p_{\widetilde G},p_{G^\star})
\le C\inf_{\text{compact }S\subseteq\R_+}\Big(
\bigl|\sqrt S+[-c_0\sqrt{\log n},c_0\sqrt{\log n}]\bigr|\Big(\frac{\log^5 n}{n}+\varepsilon_n\Big)
+G^\star(S^c)
\Big).
\end{equation*}
Here for $S\subseteq\R_+$, we write $\sqrt S=\{\sqrt\theta:\theta\in S\}$.
\end{corollary}

To illustrate this geometric effect, consider the moment class $\cG=\{G\in\cP(\R_+):\int\theta^p\,dG(\theta)\le M^p\}$ with $p>0$. Taking $S=[0,n^{\frac{2}{2p+1}}]$ in \prettyref{cor:global-poisson} gives $\E H^2(p_{\widehat G},p_{G^\star})=\widetilde O_{p,M}(n^{-\frac{2p}{2p+1}})$ uniformly over $G^\star\in\cG$, which is optimal up to logarithmic factors \cite[Theorem 2]{shen2022empirical}. 



\paragraph{Predicting the number of unseen species.} The local Hellinger guarantee for Poisson mixtures in \prettyref{thm:local-poisson} applies to predicting the number of unseen species, a classical problem dating back to Fisher \cite{fisher1943relation}. Specifically, given a sample of $n$ i.i.d. observations $X_1,\dots,X_n$ drawn from an unknown discrete distribution $P=(p_x)_{x\in \mathcal X}$, the goal is to estimate the number of
\emph{unseen} symbols that would be observed if an independent sample $X_1',\dots,X_m'$ were drawn from $P$, i.e.,
\begin{align*}
U = U_{n,m} = |\{X_1',\dots,X_m'\} \backslash \{X_1,\dots,X_n\}|. 
\end{align*}
In a Poissonized version of this problem, as studied in \cite{fisher1943relation,efron1976estimating,orlitsky2016optimal,polyanskiy2019dualizing}, the sample sizes $N\sim \Poi(n)$ and $M\sim \Poi(m)$ are independent. Denote the counts of symbol $x$ in the observed and unobserved samples by $N_x = \sum_{i\in [N]} \mathbf{1}_{\{X_i=x\}}$ and $N_x' = \sum_{i\in [M]} \mathbf{1}_{\{X_i'=x\}}$, respectively. Then $N_x\sim \Poi(np_x)$ and $N_x'\sim \Poi(mp_x)$ are mutually independent across $x\in \mathcal X$, and
\begin{align*}
U = \sum_x \mathbf{1}_{\{N_x =0, N_x'>0\}}. 
\end{align*}
Following \cite{orlitsky2016optimal,polyanskiy2019dualizing}, let $r:=\frac{m}{n}$ denote the extrapolation ratio. We measure the risk of an estimator $\widehat{U}$ by its normalized mean squared error
\begin{align}\label{eq:normalized-risk}
\mathcal{R}_{n,r}(\widehat{U}) := \sup_P \frac{\E_P[(\widehat U-U)^2]}{m^2}. 
\end{align}

Several estimators of $U$ have been proposed in the literature. Good and Toulmin \cite{good1956number} showed that an unbiased estimator for $U$ is $\widehat{U}^{\rm GT} = \sum_{j\ge 1}-(-r)^j \Phi_j$, where $\Phi_j := \sum_x \mathbf{1}_{\{N_x = j\}}$ is the $j$th profile count. While the Good--Toulmin estimator achieves the optimal parametric rate $O_r(n^{-1})$ for $0<r\le 1$, its variance can grow exponentially with $n$ for $r>1$. Extending the idea of Efron and Thisted \cite{efron1976estimating}, Orlitsky et al. \cite{orlitsky2016optimal} employ a class of smoothing techniques to achieve a better bias-variance tradeoff, and their best estimator (via binomial smoothing) achieves a risk upper bound of $O_r(n^{-\log_3(1+2/r)})$ for $r>1$. The minimax optimal rate (up to logarithmic factors) was established in \cite[Theorem 11]{polyanskiy2019dualizing} to be $\widetilde{\Theta}_r(n^{-2/\max\{2,r+1\}})$ for all $r>0$, using an estimator constructed via a linear program that dualizes Le Cam's method.

We construct a new plug-in estimator based on the NPMLE. Specifically, let $\widehat{G}$ be the Poisson mixture NPMLE fitted to the histogram $\{N_x\}$ of the observed sample: for $\Phi_j = \sum_x \mathbf{1}_{\{N_x = j\}}$ and $p_G(j) = \int_{\R_+} \Poi(j;\theta) dG(\theta)$, define
\begin{align}\label{eq:NPMLE-fisher}
\widehat G \in \operatorname*{arg\,max}_{G\in \cP(\R_+)} \left\{\bpth{n^3 - \sum_{j\ge 1}\Phi_j } \log p_G(0) + \sum_{j\ge 1} \Phi_j \log p_G(j)\right\}
\end{align}
if $\sum_{j\ge 1}\Phi_j \le n^3$; otherwise set $\widehat G = \delta_0$, the delta mass at zero. Here $\sum_{j\ge 1}\Phi_j = \sum_x \mathbf{1}_{\{N_x>0\}}$ is the number of distinct symbols (species) in the observed sample, so $|\mathcal X| - \sum_{j\ge 1}\Phi_j$ is the total number of unseen species in the domain. Since the domain size $|\mathcal X|$ is unknown, we replace it with $n^3$ in \eqref{eq:NPMLE-fisher}.\footnote{This is a technical choice. If an upper bound $K$ on $|\mathcal X|$ is known, we may use $K$ in place of $n^3$ in \eqref{eq:NPMLE-fisher}. However, the current choice of $n^3$ works even if it underestimates the domain size, e.g., when $|\mathcal{X}|=\infty$. See \prettyref{app:fisher} for details.} By the inequality $\sum_{j\ge 1}\Phi_j \le \sum_{j\ge 1}j\Phi_j = N\sim \Poi(n)$, the event $\sum_{j\ge 1}\Phi_j\le n^3$ holds with high probability. To motivate the estimator, suppose for the moment that $|\mathcal X|\le n^3$ and pad $\mathcal X$ with zero-probability symbols to size $n^3$. Then $\widehat{G}$ estimates $G^\star:=n^{-3}\sum_{x\in\mathcal X} \delta_{np_x}$. Since \[\E[U] = \sum_x e^{-np_x}(1-e^{-mp_x}) = n^3 \int_{\R_+} e^{-\theta}(1-e^{-r\theta}) dG^\star(\theta),\]
and $U$ concentrates around its mean $\E[U]$, a natural NPMLE plug-in estimator for $U$ is
\begin{align}\label{eq:plug-in-fisher}
\widehat{U}^{\rm NPMLE} := n^3\int_{\R_+} e^{-\theta}(1-e^{-r\theta}) d\widehat{G}(\theta).
\end{align}
For arbitrary $\mathcal X$, this simple, tuning-free estimator $\widehat{U}^{\rm NPMLE}$ achieves the optimal rate of \cite{polyanskiy2019dualizing} up to logarithmic factors.

\begin{theorem}\label{thm:fisher}
For every $n\ge 2$ and $r>0$, the estimator $\widehat{U}^{\rm NPMLE}$ in \eqref{eq:plug-in-fisher} achieves
\begin{align*}
   \mathcal{R}_{n,r}(\widehat{U}^{\rm NPMLE}) \le C\pth{\frac{\log^5 n}{n}}^{\frac{2}{\max\{2,r+1\}}}, 
\end{align*}
where $C>0$ is a constant depending only on $r$.  
\end{theorem}

We note that although the plug-in estimator in \eqref{eq:plug-in-fisher} depends on $r$, the underlying NPMLE $\widehat G$ in \eqref{eq:NPMLE-fisher} does not. Thus, \prettyref{thm:fisher} shows that a single NPMLE fit suffices to estimate the entire species discovery curve $r\mapsto U_{n,rn}$ at a near-optimal rate for each $r>0$.

The proof of \prettyref{thm:fisher} is deferred to \prettyref{app:fisher}. We briefly explain the role of the local Hellinger guarantee in our proof. One step requires an upper bound on the weighted squared Hellinger distance $\sum_{j\ge 1} (\sqrt{p_{\widehat G}(j)} - \sqrt{p_{G^\star}(j)})^2/j$, for which the global Hellinger bound on $H^2(p_{\widehat G},p_{G^\star})$ would be too loose. By partitioning $j\ge 1$ into smaller intervals and applying the local guarantees in \prettyref{thm:local-poisson} to each interval, we obtain a sharper bound that is crucial to our proof.

\subsection{Discussions}\label{subsec:discussion}
\paragraph{Uniformity.} We note that the uniformity of \eqref{eq:target} over $G^\star$ is less surprising when we are allowed to construct an estimator that uses the target interval $I$. For Gaussian location mixtures, for example, we can replace every observation outside $I$ by a special symbol $\bot$ and let $\widehat G_I$ be the maximizer of the censored log-likelihood: 
\begin{equation*} 
\ell_{n,I}(G)=\sum_{i=1}^n\Bigl(\mathbf{1}_{\{X_i\in I\}}\log p_G(X_i)+\mathbf{1}_{\{X_i\notin I\}}\log\bigl(1-p_G(I)\bigr)\Bigr), \qquad G\in\cP(\R), 
\end{equation*} 
where $p_G(I)=\int_I p_G(x)dx$. The censored observations follow a distribution $q_G$ on $I\cup\{\bot\}$, with density $q_G(x)=p_G(x)$ on $I$ and a point mass $q_G(\bot)=1-p_G(I)$. The Hellinger distance satisfies $H(q_{G^\star},q_{\widehat G})\ge H(p_{G^\star},p_{\widehat G};I)$, while the metric entropy of $\{q_G:G\in\cP(\R)\}$ is essentially the same as that of $\{p_G|_I:G\in\cP(\R)\}$ and thus reflects only the local complexity on $I$. As a result, the standard MLE theory \cite{wong1995probability} yields \eqref{eq:target} for $\widehat G_I$. The striking feature of \eqref{eq:target} is therefore the adaptation of the ordinary NPMLE: a single global likelihood fit achieves these local guarantees without using the target interval $I$.

\paragraph{Comparison with global adaptation of the NPMLE.} We also note that global adaptation results for the NPMLE, in the spirit of \prettyref{cor:global-gaussian} and \prettyref{cor:global-poisson}, are well established in the literature \cite{Zhang2009,SahaGuntuboyina2020,shen2022empirical,hundrieser2026minimax}. These results highlight two complementary aspects of the NPMLE's adaptation to $G^\star$. First, even though the NPMLE is computed without knowledge of the support of $G^\star$, its global risk bound reflects the number of local intervals needed to cover that support. For example, \cite{Zhang2009} partitioned a long interval into shorter ones and combined their contributions to the metric entropy, so that the complexity term in the global risk bound scales with the number of intervals in the partition. This approach was extended in \cite{SahaGuntuboyina2020} to higher dimensions and arbitrary compact sets, and in \cite{shen2022empirical} to Poisson mixtures with the same square-root geometry in the construction of local intervals. Second, the truncation set can be chosen freely in the analysis to adapt to the support geometry and tail behavior of $G^\star$. To achieve this adaptation, \cite{Zhang2009} introduced a truncation argument based on bounding the $p$-th moment of the tail likelihood factor for a small $p>0$. This argument was also used in \cite{SahaGuntuboyina2020,shen2022empirical}.

These connections do not, however, explain the local adaptation of the NPMLE. First, in the global density estimation arguments above, partitioning serves to bound the overall metric entropy of $\{p_G: G\in \cG\}$, but does not establish separate Hellinger guarantees on the subintervals. In addition, these arguments rely only on the likelihood comparison $\ell_n(\widehat G)\ge\ell_n(G^\star)$, which controls the overall fit but allows underfitting on $I$ to be offset by overfitting outside $I$. Our proof instead uses $\ell_n(\widehat G)\ge\ell_n(\widehat G+h)$ for a suitable local perturbation $h$ essentially supported on $I$, and the corresponding entropy bound requires us to cover mixture densities only on a neighborhood of $I$. Second, existing truncation arguments crucially rely on the tail having small probability mass. For a local guarantee on an arbitrary interval $I$, no such assumption is available: $G^\star$ may assign nearly all its mass to $I^c$. We must therefore control the boundary effects caused by the spread of the Gaussian and Poisson kernels without treating the contribution of $I^c$ as negligible. To address this central difficulty, we develop a functional inequality (\prettyref{prop:commutator}) that provides relative control of these boundary effects. This inequality is similar in spirit to the celebrated result of \cite[Lemma 1]{JiangZhang2009} (and the recent refinement in \cite{ChenWu2026}), while we use it for density estimation rather than empirical Bayes. In turn, we obtain the global guarantees in \prettyref{cor:global-gaussian} and \prettyref{cor:global-poisson} by summing the uniform local bounds and paying a truncation cost of $G^\star(S^c)$. As shown after \prettyref{cor:global-gaussian}, we recover the one-dimensional Gaussian risk bound of Saha and Guntuboyina \cite[Theorem~2.1]{SahaGuntuboyina2020} up to logarithmic factors by enlarging $S$ and applying Markov's inequality.

\paragraph{Self-regularization and structural adaptation.}
Beyond its statistical performance, the NPMLE also has important \emph{structural properties}. For instance, the NPMLE for univariate Gaussian and Poisson mixtures is known to be unique and to have at most $n$ atoms \cite{Lindsay1983a}. For Gaussian location mixtures with sub-Gaussian $G^\star$, \cite{PolyanskiyWu2020} substantially sharpened this support-size bound to $O(\log n)$ with high probability. They call this phenomenon \emph{self-regularization}: global likelihood maximization itself controls the complexity of the fitted mixing distribution. Very recently, \cite{han2026self} shows that a constrained-support NPMLE has support size $O_{\Pp}(1)$ when $G^\star$ is compactly supported and finitely atomic, demonstrating structural adaptation to $G^\star$ for a constrained version of the NPMLE. Our results, in particular \prettyref{fig:Hellinger} and item~\ref{ex:example4} of the list after \prettyref{cor:global-gaussian}, reveal a complementary form of adaptation: the NPMLE can exploit simple mixing structure within every target interval, even when the mixing distribution is arbitrarily complex elsewhere. An interesting open direction is to extend our analysis of local \emph{statistical} adaptation to this local \emph{structural} adaptation.

\paragraph{Extension to other mixture models.}
Conceptually, the local guarantee \eqref{eq:target} extends beyond Gaussian and Poisson mixtures. As a simple example, consider the degenerate model with $\Theta=\{1,\dots,N\}$ and $p_\theta=\delta_\theta$. Here, the mixing distribution $G^\star$ is a pmf $(q_1,\dots,q_N)$ on $\Theta$, and the NPMLE $\widehat G$ is the empirical distribution $(\widehat q_1,\dots,\widehat q_N)$, with $\widehat q_j=\frac{1}{n}\sum_{i=1}^n{\bf 1}_{X_i=j}$. Since the Dirac kernel has no spread, the natural counterpart of \eqref{eq:target} is $\E[(\sqrt{q_j}-\sqrt{\widehat q_j})^2]=O(n^{-1})$, uniformly in $(N,j,G^\star)$, which follows from $n\widehat{q}_j\sim \mathrm{B}(n,q_j)$ and simple algebra. The main difficulty of extending \eqref{eq:target} to general mixtures lies in the functional inequalities in \prettyref{prop:commutator} and \prettyref{prop:poi-commutator}, which rely heavily on the analytic structure of Gaussian and Poisson mixtures; a general version of these inequalities remains unavailable. Potential extensions include analogous inequalities for exponential families under suitable regularity conditions, and higher-dimensional versions obtained by applying the one-dimensional inequalities coordinate by coordinate. We leave these extensions for future work.

\subsection{Organization}
The rest of the paper is organized as follows. \prettyref{sec:program} outlines the proof of \prettyref{thm:local-gaussian}, introducing the local perturbation argument and the functional inequality that controls the boundary error arising from interchanging localization and Gaussian convolution. \prettyref{sec:proof-local} carries out this program and completes the proof. \prettyref{sec:poisson} adapts the argument to Poisson mixtures and proves \prettyref{thm:local-poisson}. The proofs of the functional inequalities, minimax lower bounds, global Hellinger risk bounds, and extensions to the compound setting are deferred to the appendices.

\subsection{Acknowledgements and AI statement}
We thank Yandi Shen for helpful discussions during the early stages of this project, and Yihong Wu for insightful comments on an earlier draft. The authors formulated the problem, proposed the local Hellinger bound in \eqref{eq:target}, developed the localized Hellinger program in \prettyref{subsec:ideal-program}, and identified the boundary issue. GPT-6 Pro was used to discover an initial form of the functional inequality that resolves this issue. The authors then substantially simplified both its statement and its proof: we recast the inequality in the relative form given in \prettyref{prop:commutator}, identified its connection to a reverse Poincar\'e inequality, and rewrote the proof using polynomial approximation. AI tools also helped with the simulations in \prettyref{fig:Hellinger}. The authors wrote the paper and take full responsibility for its contents.



\section{Proof outline}
\label{sec:program}

This section outlines the proof of \prettyref{thm:local-gaussian}. In \prettyref{subsec:global-program}, we revisit a classical argument due to Pfanzagl \cite{pfanzagl1988consistency} for bounding the global Hellinger risk of the NPMLE and identify its key components. In \prettyref{subsec:ideal-program}, we adapt the argument to local Hellinger risk and show that these components carry over to an \emph{ideal} setting in which localization \emph{commutes} with Gaussian convolution. In \prettyref{subsec:nonideal-program}, we explain how to handle the failure of this commutation using an auxiliary regularization, a smooth weight, and a key functional inequality. Throughout, we use the standard empirical process notation $Pf=\int f(x)p_{G^\star}(x)\,dx$ and $P_n f=n^{-1}\sum_{i=1}^n f(X_i)$.

\subsection{Review of the global argument}
\label{subsec:global-program}

We first review a classical argument due to Pfanzagl \cite{pfanzagl1988consistency} (see also \cite[Sec.~3.4.5]{vdv-wellner}) for bounding the global Hellinger risk $\E H^2(p_{G^\star},p_{\widehat G})$ of the NPMLE. While this argument does not produce new results, our purpose here is to identify its key components that we will adapt to the analysis of local Hellinger risk. 

For every $H\in \cP(\R)$, define the following \emph{criterion function} (using the language of \cite{vdv-wellner}): 
\begin{align}\label{eq:criterion-function}
\psi_H(x) = \frac{p_{G^\star}(x) - p_H(x)}{p_{(G^\star+H)/2}(x)} = \frac{2(p_{G^\star}(x) - p_H(x))}{p_{G^\star}(x) + p_H(x)}. 
\end{align}
Here in \eqref{eq:criterion-function}, we can replace the denominator $p_{(G^\star+H)/2}(x)$ by $p_{(1-t)G^\star+tH}$ for any $t\in (0,1)$, and we choose $t=\frac{1}{2}$ for simplicity. We record three important properties of this criterion function: 
\begin{enumerate}
    \item \label{property:1} $P_n \psi_{\widehat G}\le 0$ for the NPMLE $\widehat G$. This follows from
    \begin{align*}
    P_n \psi_{\widehat G} = 2P_n\pth{1-\frac{p_{\widehat G}}{p_{(G^\star+\widehat G)/2}}} \stepa{\le} 2P_n \log \frac{p_{(G^\star+\widehat G)/2}}{p_{\widehat G}} \stepb{\le} 0, 
    \end{align*}
    where (a) uses $\log t\ge 1-t^{-1}$ for $t>0$, and (b) uses the definition of the NPMLE. Here the convexity of $\cP(\R)$ is crucially used, to ensure that $(G^\star + \widehat G)/2$ is a feasible solution to \eqref{eq:NPMLE}.   
    \item \label{property:2} $P\psi_H \ge H^2(p_{G^\star},p_H)$ for every $H\in \cP(\R)$. This follows from
    \begin{align*}
    P\psi_H = \int \frac{2p_{G^\star}(p_{G^\star}-p_H)}{p_{G^\star}+p_H} = \int \frac{(p_{G^\star}-p_H)^2}{p_{G^\star}+p_H} \ge H^2(p_{G^\star},p_H), 
    \end{align*}
    where the last step uses $p_{G^\star} + p_H\le (\sqrt{p_{G^\star}} + \sqrt{p_H})^2$. 
    \item \label{property:3} $P\psi_H^2\le 8H^2(p_{G^\star},p_H)$ for every $H\in \cP(\R)$. This follows from
    \begin{align*}
    P\psi_H^2 = 4\int \frac{p_{G^\star}(p_{G^\star}-p_H)^2}{(p_{G^\star}+p_H)^2}\le 4\int \frac{(p_{G^\star}-p_H)^2}{p_{G^\star}+p_H}\le 8H^2(p_{G^\star},p_H), 
    \end{align*}
    where the last step uses $(\sqrt{p_{G^\star}} + \sqrt{p_H})^2\le 2(p_{G^\star}+p_H)$. 
\end{enumerate}

Based on these properties, we are ready to present a uniform concentration argument. For $\varepsilon>0$, let $N(\varepsilon) := N(\varepsilon,\{\psi_H: H\in \cP(\R)\},L_\infty(S))$ be the $\varepsilon$-covering number of the class of criterion functions under the $L_\infty$ norm on a set $S\subseteq \R$ to be determined. Since $|\psi_H|\le 2$, Bernstein's inequality, a union bound on the $\varepsilon$-net, and a classical covering argument show that with probability at least $1-e^{-t}$, 
\begin{equation}
 (P-P_n)(\psi_H 1_S)
 \le\eta P(\psi_H^2 1_S)
   +C_\eta\left\{\frac{\log N(\varepsilon)+t}{n}+\varepsilon\right\},
 \qquad \forall H\in \cP(\R).
 \label{eq:net-program}
\end{equation}
Here $\eta>0$ is an arbitrary constant, and $C_\eta>0$ depends only on $\eta$. Applying $H=\widehat G$ to \eqref{eq:net-program} and using properties \prettyref{property:1}--\prettyref{property:3} of $\psi_H$, we have that with probability at least $1-e^{-t}-np_{G^\star}(S^c)$, 
\begin{equation}\label{eq:global-hellinger-bound}
H^2(p_{G^\star}, p_{\widehat G}) \le \frac{C_\eta}{1-8\eta}\left\{\frac{\log N(\varepsilon)+t}{n}+\varepsilon + p_{G^\star}(S^c)\right\}
\end{equation}
for every $\eta\in (0,\frac{1}{8})$. Choosing $\eta=\frac{1}{16}, \varepsilon=\frac{1}{n}$, and a large support set $S$ with $p_{G^\star}(S^c)\le n^{-2}$ in \eqref{eq:global-hellinger-bound} yields a global Hellinger risk bound of $\E H^2(p_{G^\star},p_{\widehat G}) \le \frac{C}{n}\log N(n^{-1})$. Thus, the global Hellinger risk is controlled by the metric entropy of the class of criterion functions $\{\psi_H:H\in\cP(\R)\}$ on an effective support set $S$ of $p_{G^\star}$. For example, if $G^\star$ is compactly supported, taking $S=\supp(G^\star)+[-c_0\sqrt{\log n},c_0\sqrt{\log n}]$ for sufficiently large $c_0>0$ gives $p_{G^\star}(S^c)\le n^{-2}$ and $\log N(n^{-1})=\mathrm{polylog}(n)$, and hence the desired bound $\E H^2(p_{G^\star},p_{\widehat G})\le \mathrm{polylog}(n)/n$.

The present choice of criterion function satisfies properties~\prettyref{property:1}--\prettyref{property:3}, but is nonlocal in two respects. First, the bounds on $P\psi_H$ and $P\psi_H^2$ involve the global squared Hellinger distance $H^2(p_{G^\star},p_H)$. Second, bounding the metric entropy $\log N(\varepsilon)$ requires covering the criterion functions $\psi_H$ on the entire effective support $S$, which in turn requires approximating the mixture densities $p_H$ on $S$. To obtain a local Hellinger guarantee, we therefore seek criterion functions that localize both the population bounds and the entropy calculation to the target interval. This is the topic of \prettyref{subsec:ideal-program}.

\subsection{The ideal local program}
\label{subsec:ideal-program}
Now we shift our focus to the local Hellinger loss $H^2(p_{G^\star},p_{\widehat G}; I)$, for a fixed interval $I\subseteq \R$. Our first step is to write the criterion function $\psi_H$ in \eqref{eq:criterion-function} as 
\begin{equation}
 \psi_H(x;v)=\frac{v_H(x)}{p_H(x)+v_H(x)/2}, 
 \label{eq:direction-score}
\end{equation}
with the perturbation direction $v_H:=p_{G^\star} - p_H$.\footnote{For notational simplicity, we write $\psi_H(x;v)$ instead of $\psi_H(x;v_H)$.} This direction $v_H$ is not localized to the target interval $I$; a natural localized counterpart is
\begin{equation}\label{eq:local-perturbation-direction}
v_{H,I}(x) := \K\{1_I(G^\star-H)\},\qquad
 (\K\mu)(x):=\int\phi(x-\theta)\,d\mu(\theta).
\end{equation}
In other words, $v_{H,I}$ is the Gaussian convolution kernel $\K$ applied to the signed measure $1_I(G^\star-H)$. As a result, we define the \emph{localized} criterion function as
\begin{equation}\label{eq:local-criterion-function}
\psi_H(x;v_I)=\frac{v_{H,I}(x)}{p_H(x)+v_{H,I}(x)/2}. 
\end{equation}
We note that the denominator $p_H(x)+v_{H,I}(x)/2$ of $\psi_H(x;v_I)$ in \eqref{eq:local-criterion-function} is strictly positive for every $x$, but need not be a probability density. Indeed, $v_{H,I}$ integrates to the total mass of the signed measure $1_I(G^\star-H)$, namely $G^\star(I)-H(I)$, which could be non-zero.  

Before we establish the counterparts of properties \prettyref{property:1}--\prettyref{property:3} in \prettyref{subsec:global-program} for $\psi_H(\cdot;v_I)$, we note that the calculation would be particularly simple \emph{if}
\begin{equation}
 \K\{1_I(G^\star-H)\}(x)
 =1_I(x)\{p_{G^\star}(x)-p_H(x)\},\qquad x\in\R.
 \label{eq:ideal-commute}
\end{equation}
In other words, \eqref{eq:ideal-commute} states that the localization operator $1_I$ commutes with the Gaussian convolution kernel $\K$. This equality is an \emph{idealized} hypothesis and does \emph{not} hold in general for Gaussian mixtures. Nevertheless, we will assume \eqref{eq:ideal-commute} throughout this subsection to gain useful intuition behind the localized criterion function $\psi_H(\cdot;v_I)$. We will remove this unrealistic assumption in \prettyref{subsec:nonideal-program}. 

Assuming \eqref{eq:ideal-commute}, the criterion function in \eqref{eq:local-criterion-function} becomes
\begin{equation}
 \psi_H(x;v_I)
 =1_I(x)\frac{2(p_{G^\star}(x)-p_H(x))}
 {p_{G^\star}(x)+p_H(x)}. 
 \label{eq:ideal-indicator-score}
\end{equation}
For $\Delta_{H,I} := G^\star(I) - H(I)$, we establish analogous properties to \prettyref{subsec:global-program}: 
\begin{enumerate}
    \item $P_n\psi_{\widehat G}(\cdot; v_I)\le \Delta_{\widehat G,I}$ for the NPMLE $\widehat G$. In fact, using $\log t\ge 1-t^{-1}$ for $t>0$, 
    \begin{align*}
    P_n\psi_{\widehat G}(\cdot; v_I) = 2P_n\pth{1 - \frac{p_{\widehat G}}{p_{\widehat G} + v_{\widehat G,I}/2}} \le 2P_n\log \frac{p_{\widehat G} + v_{\widehat G,I}/2}{p_{\widehat G}}. 
    \end{align*}
    To proceed, note that the nonnegative measure $p_{\widehat G} + v_{\widehat G,I}/2$ has total mass $s:=1+\Delta_{\widehat G,I}/2$. Therefore, writing $p_{\widehat G} + v_{\widehat G,I}/2 = sq$ with $q\in \cP(\R)$, we have
    \begin{align*}
    P_n\log \frac{p_{\widehat G} + v_{\widehat G,I}/2}{p_{\widehat G}} = P_n\log \frac{q}{p_{\widehat G}} + \log s \le \log s \le \frac{\Delta_{\widehat G,I}}{2}. 
    \end{align*}
    \item $P\psi_H(\cdot;v_I) - \Delta_{H,I} \ge H^2(p_{G^\star}, p_H; I)$ for every $H\in \cP(\R)$. By \eqref{eq:ideal-indicator-score}, 
    \begin{align*}
     P\psi_H(\cdot;v_I)-\Delta_{H,I}
     &=\int_I\left\{
     \frac{2p_{G^\star}(p_{G^\star}-p_H)}{p_{G^\star}+p_H}
     -(p_{G^\star}-p_H)\right\}\,dx\\
     &=\int_I\frac{(p_{G^\star}-p_H)^2}{p_{G^\star}+p_H}\,dx
     \ge H^2(p_{G^\star}, p_H; I), 
    \end{align*}
    where the last step uses $p_{G^\star} + p_H\le (\sqrt{p_{G^\star}} + \sqrt{p_H})^2$. 
    \item $P\sth{\psi_H(\cdot;v_I)^2} \le 8H^2(p_{G^\star}, p_H; I)$. Again by \eqref{eq:ideal-indicator-score}, 
    \begin{align*}
 P\{\psi_H(\cdot;v_I)^2\}
 =4\int_I\frac{p_{G^\star}(p_{G^\star}-p_H)^2}
 {(p_{G^\star}+p_H)^2}\,dx \le4\int_I\frac{(p_{G^\star}-p_H)^2}{p_{G^\star}+p_H}\,dx\le 8H^2(p_{G^\star}, p_H; I),
\end{align*}
    where the last step uses $(\sqrt{p_{G^\star}} + \sqrt{p_H})^2\le 2(p_{G^\star}+p_H)$. 
\end{enumerate}
Compared with the properties in \prettyref{subsec:global-program}, there is an additional quantity $\Delta_{H,I}$ to account for the non-probability measure, and the first two moments of the new criterion function $\psi_H(\cdot;v_I)$ now involve the local squared Hellinger distance $H^2(p_{G^\star},p_H;I)$ on $I$. However, we remind the readers that these moment calculations are conditional on the expression in \eqref{eq:ideal-indicator-score}, which itself is a consequence of the idealized commutation hypothesis \eqref{eq:ideal-commute}.

Based on the above properties, we can apply the same uniform concentration argument in \eqref{eq:net-program} (with $S=\R$) to obtain that, with probability at least $1-e^{-t}$, 
\begin{align*}
 (P-P_n)\psi_H(\cdot;v_I)
 \le\eta P\{\psi_H(\cdot;v_I)^2\}
   +C_\eta\left\{\frac{\log N_I(\varepsilon)+t}{n}+\varepsilon\right\},
 \qquad \forall H\in \cP(\R). 
\end{align*}
Here $N_I(\varepsilon):=N(\varepsilon, \{\psi_H(\cdot;v_I): H\in \cP(\R)\}, \|\cdot\|_\infty)$ is the $\varepsilon$-covering number of the class of localized criterion functions $\psi_H(\cdot;v_I)$. Choosing $H=\widehat G$, $\eta = \frac{1}{16}$, and $\varepsilon=\frac{1}{n}$, a similar argument to \eqref{eq:global-hellinger-bound} yields $\E H^2(p_{G^\star}, p_{\widehat G}; I) \le \frac{C}{n}\log N_I(n^{-1})$. A crucial observation here is that the entropy calculation for $\log N_I(n^{-1})$ is now local to the target interval $I$, thanks to the localization in \eqref{eq:ideal-indicator-score}, i.e. the criterion functions $\psi_H(\cdot;v_I)$ now vanish outside $I$. 

We comment on the main insight behind the local argument and the challenges moving forward. In \prettyref{subsec:global-program}, we use the defining property of the NPMLE through the inequality $\ell_n((G^\star+\widehat G)/2)\le \ell_n(\widehat G)$, where $\ell_n$ denotes the log-likelihood. In \prettyref{subsec:ideal-program}, we exploit the same property but replace the global perturbation direction $G^\star-\widehat G$ with the local direction $1_I(G^\star-\widehat G)$, accounting for the resulting change in total mass. In the ideal setting, this comparison isolates the fit on $I$, so that underfitting on $I$ cannot be masked by overfitting elsewhere. However, both the moment calculations and the metric entropy argument rely crucially on \eqref{eq:ideal-commute}, which fails because Gaussian convolution $\K$ spreads the effect of the perturbation across the boundary of $I$. Controlling this boundary effect is the central theme of the next subsection.

\subsection{The actual local argument}
\label{subsec:nonideal-program}
Now we present the actual proof outline of \prettyref{thm:local-gaussian} without assuming \eqref{eq:ideal-commute}. We make two changes to the ideal program. First, we use a smooth cutoff function $w$ in place of $1_I$, which will be convenient in the subsequent analytical argument. Second, we introduce a tiny regularization parameter $\rho>0$ to the denominator of \eqref{eq:direction-score}, in the same style as Jiang and Zhang \cite{JiangZhang2009}. This regularization parameter will play an important role in the functional inequality, and will also help with the metric entropy calculation for the class of regularized criterion functions. We note that both $w$ and $\rho$ are auxiliary quantities introduced only in the proof, but not part of the NPMLE definition.  

Specifically, for a cutoff function $w: \R\to [0,1]$ and a regularization parameter $\rho>0$ to be specified later, we define a smoothed perturbation direction and a regularized criterion function as
\begin{equation}
 v_{H,w}:=\K\{w(G^\star-H)\},\qquad
 \psi_{H,\rho}(x;v_w):=\frac{v_{H,w}(x)}{p_H(x)+v_{H,w}(x)/2+\rho}. 
 \label{eq:local-regularized-score-program}
\end{equation}
Compared with \eqref{eq:local-perturbation-direction} and \eqref{eq:local-criterion-function}, we have replaced $1_I$ by $w$ in the perturbation direction, and added $\rho>0$ to the denominator of $\psi_{H,\rho}$. For a fixed interval $I$ with $|I|\le 1$, our target is to show that, for all appropriately chosen cutoff $w$ and sufficiently small $\rho>0$, the following properties hold: 
\begin{enumerate}
    \item \label{property:final-1} Empirical mean: For the NPMLE $\widehat G$, $P_n \psi_{\widehat G, \rho}(\cdot; v_w) \le \Delta_{\widehat G,w} + Cn\rho$, where
    \begin{equation}\label{eq:Delta}
    \Delta_{H,w} := \int v_{H,w}(x)dx = \int w d(G^\star - H), \quad H\in \cP(\R). 
    \end{equation}
    \item \label{property:final-2} Population mean: For every $H\in \cP(\R)$, it holds that 
    \begin{equation}\label{eq:key-mean}
        P\psi_{H,\rho}(\cdot;v_w)  \ge \Delta_{H,w} + c\mathcal A_{H,w,\rho}-C\rho \log^{7/2}(1/\rho), 
    \end{equation}
    where 
    \begin{equation}\label{eq:A}
     \mathcal A_{H,w,\rho} := \int\frac{v_{H,w}^2}{w(p_H+v_{H,w}/2+\rho)}\,dx.
    \end{equation}
    \item \label{property:final-3} Population second moment: For every $H\in \cP(\R)$, it holds that $P\{\psi_{H,\rho}(\cdot;v_w)^2\} \le C\mathcal A_{H,w,\rho}$. 
    \item \label{property:final-4} Connection to the local Hellinger distance: For every $H\in \cP(\R)$, the quantity $\mathcal A_{H,w,\rho}$ controls the local Hellinger distance on $I$ via the inequality $H^2(p_H,p_{G^\star};I) \le C(\mathcal A_{H,w,\rho}+\rho)$. 
    \item \label{property:final-5} Metric entropy bound: For the class of regularized criterion functions $\psi_{H,\rho}(\cdot;v_w)$, we have
    \[
     \log N\left(\rho,
     \{\psi_{H,\rho}(\cdot;v_w):H\in\cP(\R)\},
     \|\cdot\|_\infty\right)\le C\log^5(1/\rho).
    \]
\end{enumerate}
The above properties mimic the counterparts in \prettyref{subsec:global-program} and \prettyref{subsec:ideal-program}. Specifically, property \prettyref{property:final-1} is similar to \prettyref{subsec:ideal-program}, with a quantity $\Delta_{H,w}$ to account for a possibly nonzero mass of $v_{H,w}$. Properties \prettyref{property:final-2} and \prettyref{property:final-3} relate the population moments to a new quantity $\mathcal A_{H,w,\rho}$, which by property \prettyref{property:final-4} upper bounds the target local Hellinger loss $H^2(p_H,p_{G^\star};I)$. Finally, property \prettyref{property:final-5} crucially establishes a $\mathrm{polylog}(1/\rho)$ metric entropy bound on the class of regularized criterion functions, even though the mixing distribution $H\in \cP(\R)$ is unconstrained. We note that by choosing $\rho = n^{-D}$ for a large enough constant $D>0$, all remainders in the above properties are negligible, and a similar empirical process argument to \prettyref{subsec:ideal-program} yields the desired $\mathrm{polylog}(n)/n$ upper bound on $\mathcal A_{\widehat G,w,\rho}$, and thus on $H^2(p_{\widehat G},p_{G^\star};I)$. 

Although the detailed proofs of these properties are deferred to \prettyref{sec:proof-local}, we outline several key ingredients of establishing properties \prettyref{property:final-2}--\prettyref{property:final-4} without the ideal assumption \eqref{eq:ideal-commute}. The first ingredient is a carefully chosen cutoff function $w$, which we call ``admissible'' below. 
\begin{definition}[Admissible cutoff functions]\label{defn:admissible-gaussian}
Fix constants $C_{\rm w}\ge2$ and $r_0\in(0,1)$.
A continuously differentiable function $w:\R\to\R$ is called
an \emph{admissible cutoff function} with center $x_0\in \R$ and scale $R>0$ if it satisfies
\begin{equation}
 0<w(x)\le1,\qquad w(x_0)=1,\qquad
 |(\log w)'(x)|\le R^{-1},\qquad x\in\R,
 \label{eq:w-loglip}
\end{equation}
and
\begin{equation}
 w(x)\le C_{\rm w}e^{-|x-x_0|/R},\qquad x\in\R.
 \label{eq:w-tail}
\end{equation}
In addition, for every $c\in\R$, the ratio $S_c(x)=\frac{w(x+c)}{w(c)}$ admits a convergent power series $S_c(x)=\sum_{r=0}^\infty \beta_{c,r}x^r$ for all $|x|<r_0R$, with the coefficient bound
\begin{equation}
\beta_{c,0}=1,\qquad
 |\beta_{c,r}|\le C_{\rm w}(r_0R)^{-r}, \qquad r\ge 1. 
 \label{eq:cutoff-analytic}
\end{equation}
\end{definition}

\begin{remark}\label{remark:cutoff-gaussian}
An admissible cutoff function exists for every $x_0\in \R$ and $R>0$. For example, we can take
\[
 w(x)=\frac{1}{\cosh((x-x_0)/R)},\qquad
 C_{\rm w}=2,\qquad r_0=\frac14.
\]
Since $\cosh t\ge1$ and $|\tanh t|\le1$ for all $t\in \R$, this function satisfies \eqref{eq:w-loglip}. The inequality $\cosh t\ge e^{|t|}/2$ proves \eqref{eq:w-tail}. To verify \eqref{eq:cutoff-analytic}, write $t=(c-x_0)/R$ and 
\[
S_c(x)
 =\frac{1}{\cosh(x/R)+\tanh(t)\sinh(x/R)}.
\]
This function admits an analytical extension to all complex $z\in \C$ with $|z|\le \frac{R}{4}$, and its denominator has real part at least $e^{-1/4}(\cos\frac{1}{4}-\sin\frac{1}{4}) \approx 0.56 > \frac{1}{2}$ on the circle $|z|=\frac{R}{4}$. Therefore $|S_c(z)|\le 2$ for all $|z|=\frac{R}{4}$, and Cauchy's estimate gives the coefficient bound $|\beta_{c,r}|\le2(4/R)^r$. 
\end{remark}

Our proof does not require a specific choice of $w$. It suffices that $w$ be admissible with center $x_0$ and scale $R$, with $I\subseteq[x_0-R,x_0+R]$. Intuitively, $w$ plays the role of a smoothed version of $1_I$ that remains strictly positive everywhere. Given such a cutoff, our second ingredient is a functional inequality that controls the error arising from the failure of the commutation identity in \eqref{eq:ideal-commute}. For a signed measure $\mu$ on $\R$, we write $\|\mu\|_{\rm TV}=|\mu|(\R)$ for its total variation.

\begin{proposition}
\label{prop:commutator}
Fix $C_{\rm w},r_0$ and $\kappa>0$. There are positive constants $A_0,C,\rho_0$, depending only on $\kappa,C_{\rm w},r_0$, such that the following holds for every $\rho\in (0,\rho_0)$. Let $w$ be an admissible cutoff function in \prettyref{defn:admissible-gaussian} with parameters $(C_{\rm w},r_0)$ and scale $R=A_0 \log^{5/2}(1/\rho)$. Let $\mu$ be a finite signed measure with $\|\mu\|_{\rm TV}\le2$, and $\nu$ be a finite nonnegative measure with $\nu(\R)\le 3/2$. Then
\begin{equation*}
 \int_\R\frac{|\K(w\mu)-w\K\mu|^2}{w(\K\nu+\rho)}\,dx
 \le\kappa\int_\R\frac{|\K(w\mu)|^2}{w(\K\nu+\rho)}\,dx+C\rho^{10}.
\end{equation*}
\end{proposition}

To apply the proposition, set
\[
 \mu=G^\star-H,\qquad
 \nu=\left(1-\frac w2\right)H+\frac w2G^\star.
\]
Here $\|\mu\|_{\rm TV}\le2$, and $\nu$ is nonnegative with $\nu(\R)\le3/2$. It is then clear that the integral on the RHS is precisely $\mathcal A_{H,w,\rho}$ in \eqref{eq:A}. The LHS measures the squared weighted $L_2$ error between $\K(w\mu)$ and $w\K\mu$; this discrepancy is the boundary effect that arises when we interchange localization by $w$ and convolution by $\K$. In the ideal program of \prettyref{subsec:ideal-program}, the discrepancy vanishes by assumption: \eqref{eq:ideal-commute} asserts that $\K(w\mu)=w\K\mu$ for $w=1_I$. In the actual argument, \prettyref{prop:commutator} bounds this error, up to a negligible remainder, by $\kappa\mathcal A_{H,w,\rho}$ for any fixed $\kappa>0$, say $\kappa=0.01$. The key point is that this control is \emph{relative}: the boundary error need not be small in absolute terms, but it can be absorbed into the main term $\mathcal A_{H,w,\rho}$. This relative control allows us to establish properties \prettyref{property:final-2}--\prettyref{property:final-4} uniformly over $G^\star$, without requiring the mass $G^\star(I^c)$ to be small.

We conclude this section by sketching the proof of \prettyref{prop:commutator} and explaining the roles of $w$ and $\rho$. First, the strict positivity of $w$ ensures that the weighted error on the LHS is well defined: if $w=1_I$, then it is infinite. Our proof also uses the Lipschitz bound on $\log w$ in \eqref{eq:w-loglip}. Second, following \cite{JiangZhang2009}, we introduce the regularization parameter $\rho>0$ in the denominator. Besides providing the uniform lower bound $\K\nu+\rho\ge\rho$, this regularization gives a Lipschitz bound on $\log(\K\nu+\rho)$. Specifically, \prettyref{lem:floor-score} in the appendix, which itself is a simple consequence of \cite[Proposition 1]{JiangZhang2009}, states that $|(\log(\K\nu+\rho))'|\le C\sqrt{\log(1/\rho)}$ uniformly in $\nu$. Together with \eqref{eq:w-loglip}, this shows that the denominator $w(\K\nu+\rho)$ varies by at most a constant factor on each interval $I_c=[c-\lambda/2,c+\lambda/2]$ of length $\lambda=1/\sqrt{\log(1/\rho)}$. It therefore suffices to prove a bound on each $I_c$ of the form
\begin{equation}\label{eq:func-ineq-reduced}
\int_{I_c} |\K(w\mu) - w\K\mu|^2 \le \kappa \int_{I_c} |\K(w\mu)|^2 + \text{remainder}. 
\end{equation}
We claim that \eqref{eq:func-ineq-reduced} is essentially a \emph{reverse Poincar\'e inequality}. To see why, a first-order expansion $w(x)\approx w(c)+w'(c)(x-c)$ around $x=c$ suggests
\begin{align*}
\K(w\mu)(x)-w(x)\K\mu(x)
 \approx w'(c)\int(\theta-x)\phi(x-\theta)\,d\mu(\theta)
 =w'(c)(\K\mu)'(x). 
\end{align*}
At this level of approximation, together with $\K(w\mu) \approx w(c)(\K\mu)(x)$, the desired inequality becomes
\begin{equation}\label{eq:reverse-poincare}
\int_{I_c} |(\K\mu)'|^2 \le \frac{\kappa}{|(\log w)'(c)|^2} \int_{I_c} |\K\mu|^2 + \text{remainder}. 
\end{equation}
This is the reverse Poincar\'e form: we seek to control the derivative of $\K\mu$ on $I_c$ by the function itself on the same interval.

Following the same idea of \cite{ChenWu2026}, the reason behind \eqref{eq:reverse-poincare} is that $\K\mu$ admits a low-degree polynomial approximation on $I_c$: an approximation of degree $k=O(\log(1/\rho))$ achieves a uniform error $O(\rho^{10})$. For a polynomial $P$ of degree $k$, Markov's inequality \cite{HilleSzegoTamarkin1937} gives $\|P'\|_{L_2(I_c)} \le (Ck^2/\lambda) \|P\|_{L_2(I_c)}$, suggesting a leading factor of $O(k^4/\lambda^2)=O(\log^5(1/\rho))$ in \eqref{eq:reverse-poincare}. By our choice of $R=A_0\log^{5/2}(1/\rho)$ with a large enough constant $A_0>0$, this factor is at most $\kappa R^2$ for a fixed $\kappa$, which gives \eqref{eq:reverse-poincare} in view of \eqref{eq:w-loglip}. The proof of \prettyref{prop:commutator} in \prettyref{app:functional} follows this argument, but controls the full power series rather than the first-order approximation. This requires repeated applications of Markov's inequality to control the higher derivatives; see \prettyref{lem:short-block-Markov}.

\section{Gaussian mixtures: Proof of \texorpdfstring{\prettyref{thm:local-gaussian}}{Theorem \getrefnumber{thm:local-gaussian}}}
\label{sec:proof-local}

This section carries out the details of the proof program in \prettyref{subsec:nonideal-program} and proves \prettyref{thm:local-gaussian}. This section is organized as follows. \prettyref{subsec:empirical-bound} establishes property \prettyref{property:final-1}, which holds for all approximate MLEs. \prettyref{subsec:local-curvature} establishes properties \prettyref{property:final-2}--\prettyref{property:final-4}, which is the key technical part of our local program. \prettyref{subsec:score-concentration} establishes the metric entropy bound in property \prettyref{property:final-5} and carries out the uniform concentration argument, and \prettyref{subsec:proof-local-main} completes the proof of \prettyref{thm:local-gaussian}. This section assumes the functional inequality \prettyref{prop:commutator}, whose proof is deferred to \prettyref{app:functional}. 

We recall some notations from \prettyref{sec:program}. As described in \prettyref{subsec:nonideal-program}, our argument relies on a regularized criterion function 
\begin{equation*}
 \psi_{H,\rho}(x;v_w)=\frac{v_{H,w}(x)}{p_H(x)+v_{H,w}(x)/2+\rho}, 
\end{equation*}
where $v_{H,w} = \K\{w(G^\star-H)\}$. We set $\rho=n^{-D}$ for a sufficiently large fixed constant $D>3$, and for a deterministic interval $I=[a,b]$ with $b-a\le 1$, we use the admissible cutoff $w$ from \prettyref{remark:cutoff-gaussian} (so that $r_0 = \frac{1}{4}$ and $C_{\rm w}=2$), with center $x_0=(a+b)/2$ and scale $R=A_0\log^{5/2}(1/\rho)$, where $A_0$ is the constant given in \prettyref{prop:commutator} with $\kappa=\frac{1}{16}$.

\subsection{Empirical mean}
\label{subsec:empirical-bound}
We first show that the empirical mean of $\psi_{H,\rho}(\cdot; v_w)$ is roughly upper bounded by $\Delta_{H,w}$ when $H$ is an approximate MLE, where we recall that 
\begin{equation}
 \Delta_{H,w} = \int_\R w\,d(G^\star-H) = \int_\R v_{H,w}(x)\,dx. 
 \label{eq:int-h-Delta}
\end{equation}
This result, i.e. property \prettyref{property:final-1} in \prettyref{subsec:nonideal-program}, is established in the following lemma. 

\begin{lemma}
\label{lem:regularized-Pn}
For every $\widetilde G\in\mathcal M_n(\varepsilon_n)$,
\begin{equation*}
 P_n\psi_{\widetilde G,\rho}(\cdot;v_w)
 =P_n\frac{v_{\widetilde G,w}}{p_{\widetilde G}+v_{\widetilde G,w}/2+\rho}
 \le\Delta_{\widetilde G,w}+2\varepsilon_n+2\sqrt{2\pi} n\rho.
\end{equation*}
\end{lemma}

\begin{proof}
For any $H\in\cP(\R)$, let
\begin{equation}
 \nu_H=\left(1-\frac w2\right)H+\frac w2G^\star. 
 \label{eq:midpoint-mixture}
\end{equation}
Since $0<w\le1$, this measure is nonnegative.  Consider the measure $q=\K(\nu_{\widetilde G}+\zeta_\rho)$, where $\zeta_\rho$ is a data-dependent measure
\begin{equation*}
\zeta_\rho = \sqrt{2\pi}\rho \sum_{i=1}^n \delta_{X_i}. 
\end{equation*}
This measure has total mass
\begin{equation*}
s := q(\R) = 1+\frac{\Delta_{\widetilde G,w}}{2}+\sqrt{2\pi}n\rho>0, 
\end{equation*}
and at each observation $X_i$, we have $\K(\zeta_\rho)(X_i) \ge \rho$, and therefore
\begin{align}\label{eq:pointwise-bound}
q(X_i) = \K(\nu_{\widetilde G})(X_i) + \K(\zeta_\rho)(X_i) \ge p_{\widetilde G}(X_i) + \frac{1}{2}v_{\widetilde G,w}(X_i) + \rho. 
\end{align}

As a result, 
\begin{align*}
 P_n\psi_{\widetilde G,\rho}(\cdot;v_w)
 &=2P_n\left(1-\frac{p_{\widetilde G}+\rho}
                         {p_{\widetilde G}+v_{\widetilde G,w}/2+\rho}\right)\\
 &\stepa{\le} 2P_n\log\frac{p_{\widetilde G}+v_{\widetilde G,w}/2+\rho}
                        {p_{\widetilde G}+\rho}\\
 &\stepb{\le} 2P_n\log\frac{q}
                        {p_{\widetilde G}}= 2P_n\log\frac{q/s}{p_{\widetilde G}} + 2\log s\\
 &\stepc{\le}2\varepsilon_n+2\log s \stepd{\le} 2\varepsilon_n+\Delta_{\widetilde G,w}+2\sqrt{2\pi} n\rho.
\end{align*}
Here (a) uses $1-t^{-1}\le \log t$ for $t>0$, (b) uses \eqref{eq:pointwise-bound} on the support of $P_n$, (c) uses the definition of $\widetilde G\in \cM_n(\varepsilon_n)$, and (d) plugs in the definition of $s$ and $\log s\le s-1$. 
\end{proof}

\subsection{Population moments}
\label{subsec:local-curvature}

Next we establish properties \prettyref{property:final-2}--\prettyref{property:final-4} in \prettyref{subsec:nonideal-program}. Before turning to the proof, we introduce some notation for this subsection only. Recall that for each $H\in\cP(\R)$,
\begin{equation}
 v_H=p_{G^\star}-p_H,\qquad
 v_{H,w}=\K\{w(G^\star-H)\}. 
 \label{eq:basic-local-defs}
\end{equation}
We write \( d=p_H+\frac{v_{H,w}}{2}+\rho \) for the denominator of $\psi_{H,\rho}$, and \( e=v_{H,w}-wv_H \) for the error incurred by interchanging localization by $w$ and convolution by $\K$. Under this notation, define
\begin{equation}
 \mathcal A_{H,w,\rho}=\int_\R\frac{v_{H,w}^2}{wd},\qquad
 \mathcal E_{H,w,\rho}=\int_\R\frac{e^2}{wd}.
 \label{eq:AE}
\end{equation}
Here $\mathcal A_{H,w,\rho}$ agrees with the definition in \eqref{eq:A}, and $\mathcal E_{H,w,\rho}$ will be an error quantity used in the proof. The following lemma establishes properties \prettyref{property:final-2}--\prettyref{property:final-4} in \prettyref{subsec:nonideal-program}. 

\begin{lemma}
\label{lem:curvature-variance-loss} 
Under the parameters $(C_{\rm w},r_0,\kappa)=(2,\frac{1}{4},\frac{1}{16})$ at the beginning of this section, let $A_0$ be the constant in \prettyref{prop:commutator}, and $w$ be an admissible cutoff function
with center $x_0$ and scale $R=A_0\log^{5/2}(1/\rho)\ge 1$. Suppose that $I=[a,b]$ is centered at $x_0=(a+b)/2$ and $|I|\le 1$. There exist absolute constants $c,C,\rho_0>0$ depending only on $(C_{\rm w},r_0,\kappa)$ such that for all $\rho\in (0,\rho_0)$,
\begin{align}
 P\psi_{H,\rho}(\cdot;v_w)-\Delta_{H,w}
 &\ge c\mathcal A_{H,w,\rho}-C\rho\log^{7/2}(1/\rho),
 \label{eq:population-curvature-final}\\
 P\{\psi_{H,\rho}(\cdot;v_w)^2\}
 &\le C\mathcal A_{H,w,\rho}, \label{eq:second-moment-final}\\
 H^2(p_{G^\star},p_H;I)
 &\le C(\mathcal A_{H,w,\rho}+\rho).
 \label{eq:local-H-final}
\end{align}
\end{lemma}

\begin{proof}
We first collect several useful inequalities. For an admissible cutoff function $w$, integrating the derivative bound in \eqref{eq:w-loglip} gives
\begin{equation}\label{eq:w-ratio}
 e^{-|x-y|/R}\le\frac{w(y)}{w(x)}\le e^{|x-y|/R},
 \qquad w(x)\ge e^{-|x-x_0|/R}.
\end{equation}
As a result, 
\begin{align}
 |v_{H,w}(x)|
 &\le\K\{w(G^\star+H)\}(x)\notag\\
 &\le w(x)\int e^{|x-\theta|/R}\phi(x-\theta)\,d(G^\star+H)(\theta)
 \le Cw(x), 
 \label{eq:h-cutoff-bound}
\end{align}
where the last step uses the mass bound $(G^\star+H)(\R)=2$ and $\sup_{t\in \R} e^{|t|/R}\phi(t) = \phi(0)e^{1/(2R^2)}$. 

For the denominator $d$, we have a simple lower bound
\begin{equation}
 d = p_H+\frac{v_{H,w}}{2} + \rho
 \ge\frac{\K(wG^\star)+\K(wH)}2 + \rho,
 \label{eq:midpoint-lower}
\end{equation}
as well as an upper bound
\begin{equation}\label{eq:midpoint-upper}
 d=p_H+\frac12\K(wG^\star)-\frac12\K(wH)+\rho
 \le p_H+p_{G^\star}+\rho. 
\end{equation}

\paragraph{Proof of \eqref{eq:population-curvature-final}.} To prove the bound on the mean, use \eqref{eq:int-h-Delta} and the definition of $d$:
\begin{align*}
 P\psi_{H,\rho}(\cdot;v_w)-\Delta_{H,w}
 &=\int_\R\frac{(p_{G^\star}-d)v_{H,w}}{d}\\
 &=\int_\R\frac{v_H v_{H,w}}{d}-\frac12\int_\R\frac{v_{H,w}^2}{d}
   -\rho\int_\R\frac{v_{H,w}}{d}.
\end{align*}
Substitution of $v_H=(v_{H,w}-e)/w$ yields
\begin{align}
 P\psi_{H,\rho}(\cdot;v_w)-\Delta_{H,w}
 &=\int_\R\left(\frac1w-\frac12\right)\frac{v_{H,w}^2}{d}
 -\int_\R\frac{ev_{H,w}}{wd}
 -\rho\int_\R\frac{v_{H,w}}{d} \notag \\
 &\ge \frac12\mathcal A_{H,w,\rho} - \sqrt{\mathcal E_{H,w,\rho}\mathcal A_{H,w,\rho}} - \rho\int_\R\frac{v_{H,w}}{d}, 
 \label{eq:population-identity}
\end{align}
by $w\le1$ and Cauchy--Schwarz. For the second term, we apply \prettyref{prop:commutator} with $\mu=G^\star-H$ and $\nu=\nu_H$ from \eqref{eq:midpoint-mixture}.  We have $\|\mu\|_{\rm TV}\le2$, $\nu_H(\R)\le3/2$, and $\K\nu_H+\rho=d$. \prettyref{prop:commutator}, with $\kappa=\frac{1}{16}$, therefore gives
\begin{equation}
 \mathcal E_{H,w,\rho}\le \frac{1}{16}\mathcal A_{H,w,\rho}+C \rho^{10}.
 \label{eq:energy-comparison}
\end{equation}
Using the elementary inequality $uv\le u^2/8+2v^2$, we have
\[
 \sqrt{\mathcal A_{H,w,\rho}\mathcal E_{H,w,\rho}}
 \le\frac18\mathcal A_{H,w,\rho}+2\mathcal E_{H,w,\rho}
 \le \frac14\mathcal A_{H,w,\rho}+2C\rho^{10}. 
\]

For the last term, \eqref{eq:h-cutoff-bound}, \eqref{eq:midpoint-lower}, and $|v_{H,w}|\le \K(wG^\star)+\K(wH)$ imply
\begin{equation*}
 \rho\frac{|v_{H,w}|}{d}
 \le\min\{2\rho,|v_{H,w}|\}
 \le C\min\{\rho,w(x)\}.
\end{equation*}
Let $s=R\log(C_{\rm w}/\rho)$. Splitting the integral in and outside $[x_0-s,x_0+s]$, and using the tail bound $w(x)\le C_{\rm w}e^{-|x-x_0|/R}$ in \eqref{eq:w-tail}, we have
\[
 \int_\R\min\{\rho,w(x)\}\,dx
 \le 2s\rho+2C_{\rm w}\int_s^\infty e^{-t/R}\,dt
 =2R\rho\{\log(C_{\rm w}/\rho)+1\}.
\]
For sufficiently small $\rho$, we plug in the choice of $R=A_0\log^{5/2}(1/\rho)$ to obtain
\begin{equation*}
 \rho\int_\R\frac{|v_{H,w}(x)|}{d(x)}\,dx\le C\rho\log^{7/2}(1/\rho).
\end{equation*}
A combination of these three terms proves \eqref{eq:population-curvature-final}, with $c=1/4$.

\paragraph{Proof of \eqref{eq:second-moment-final}.} For the second moment, we claim that
\begin{equation}
 d(x)\ge \frac{1}{6}w(x)p_{G^\star}(x),\qquad x\in\R.
 \label{eq:d-dominates}
\end{equation}
The lower bound in \eqref{eq:midpoint-lower} gives
\begin{align*}
 d(x) &\ge\frac12\K(wG^\star)(x)+\rho \\
 &\ge \frac12 \int_{|x-\theta|\le R} \phi(x-\theta)w(\theta)dG^\star(\theta) + \rho. 
\end{align*}
When $|x-\theta|\le R$, \eqref{eq:w-ratio} implies $w(\theta)\ge \frac{1}{3}w(x)$. Moreover, 
\[
  \int_{|x-\theta|>R}\phi(x-\theta)\,dG^\star(\theta) \le\phi(R) \le e^{-R^2/2} < \rho 
\]
for sufficiently small $\rho$, as $R=A_0\log^{5/2}(1/\rho)$. It then follows that
\[
 d(x)\ge\frac{w(x)}{6}\pth{p_{G^\star}(x) - \int_{|x-\theta|>R}\phi(x-\theta)\,dG^\star(\theta)} + \rho \ge \frac{1}{6} w(x)p_{G^\star}(x)
\]
for sufficiently small $\rho$, proving \eqref{eq:d-dominates}. Hence
\[
 P\{\psi_{H,\rho}(\cdot;v_w)^2\}
 =\int_\R\frac{v_{H,w}^2}{wd}\frac{wp_{G^\star}}{d}
 \le 6\mathcal A_{H,w,\rho}.
\]

\paragraph{Proof of \eqref{eq:local-H-final}.} 
We have the following chain of inequalities: 
\begin{align*}
 H^2(p_{G^\star},p_H;I)
 &= \int_I (\sqrt{p_{G^\star}}-\sqrt{p_H})^2 \stepa{\le}\int_I\frac{v_H^2}{p_{G^\star}+p_H}\\
 &\stepb{\le}\int_I \pth{\frac{v_H^2}{p_{G^\star}+p_H+\rho} + \rho} \stepc{\le}\int_I\frac{v_H^2}{d}+\rho\\
 &\stepd{\le} C\int_I\frac{wv_H^2}{d}+\rho=C\int_I\frac{(v_{H,w}-e)^2}{wd}+\rho\\
 &\stepe{\le} 2C(\mathcal A_{H,w,\rho}+\mathcal E_{H,w,\rho})+\rho.
\end{align*}
Here (a) uses the definition of $v_H = p_{G^\star}-p_H$, (b) follows from $|v_H|\le p_{G^\star} + p_H$ and simple algebra, (c) uses $|I|\le 1$ and \eqref{eq:midpoint-upper}, (d) uses $\sup_{x\in I} w(x)^{-1}\le C$ from \eqref{eq:w-ratio}, $|I|\le 1$, and $R\ge 1$, and (e) uses $(x-y)^2\le 2(x^2+y^2)$ and the definitions of $\mathcal A_{H,w,\rho}$ and $\mathcal E_{H,w,\rho}$. Finally, applying the functional inequality \eqref{eq:energy-comparison} to the above inequality proves \eqref{eq:local-H-final}.
\end{proof}

\subsection{Metric entropy and uniform concentration}
\label{subsec:score-concentration}

For fixed $G^\star,x_0,w$, and $\rho$, let
\begin{equation*}
 \Psi=\{\psi_{H,\rho}(\cdot;v_w):H\in\cP(\R)\}
\end{equation*}
be the class of regularized criterion functions when $H$ ranges over $\cP(\R)$. For $r>0$, let $N(r,\Psi,\|\cdot\|_\infty)$ denote the covering number of $\Psi$ under radius $r$ and the $L_\infty$ loss. 

\begin{lemma}
\label{lem:score-entropy}
Suppose that $w$ is an admissible cutoff function 
with parameters $(C_{\rm w},r_0)$ and scale $R=A_0\log^{5/2}(1/\rho)$. There exist absolute constants $C,\rho_0>0$ depending only on $(C_{\rm w},r_0,A_0)$ such that, for all $\rho\in (0,\rho_0)$,
\begin{equation*}
 \log N\left(\rho,\Psi,\norm\cdot_\infty\right)
 \le C \log^5(1/\rho).
\end{equation*}
This cover can be chosen to be proper. 
\end{lemma}

The proof is given in \prettyref{app:proof-score-entropy}. \prettyref{lem:score-entropy} implies the following uniform concentration bound. 

\begin{lemma}
\label{lem:score-concentration}
Under the conditions of \prettyref{lem:score-entropy}, for every fixed $\eta>0$ and $u>0$, with probability at least $1-e^{-u}$, 
\begin{equation}
 (P-P_n)\psi_{H,\rho}(\cdot;v_w)
 \le\eta P\{\psi_{H,\rho}(\cdot;v_w)^2\}
 +C_\eta\left\{\frac{\log^5(1/\rho)+u}{n}+\rho\right\}
 \label{eq:score-concentration}
\end{equation}
holds for every $H\in\cP(\R)$.
\end{lemma}

\begin{proof}
Choose a finite set $\mathcal N\subset\Psi$ as in \prettyref{lem:score-entropy}, so that $|\mathcal N|\le\exp(C\log^5(1/\rho))$ and every $\psi_{H,\rho}(\cdot;v_w)$ lies within $\rho$ of some $f\in\mathcal N$ in the supremum norm. Since every $f\in \Psi$ satisfies $|f|\le 2$, for every fixed $f\in \mathcal N$, Bernstein's inequality gives
\begin{equation}
 (P-P_n)f
 \le\sqrt{\frac{2tPf^2}{n}}+\frac{4t}{3n}
 \label{eq:Bernstein-score}
\end{equation}
with probability at least $1-e^{-t}$. Take $t=\log|\mathcal N|+u$. A union bound over $f\in \mathcal N$, together with the AM-GM inequality
\[
 \sqrt{\frac{2tPf^2}{n}}
 \le\eta Pf^2+\frac{t}{2\eta n},
\]
gives that with probability at least $1-e^{-u}$, every $f\in\mathcal N$ satisfies
\begin{equation}
 (P-P_n)f\le\eta Pf^2+C_\eta\frac{\log^5(1/\rho)+u}{n}.
 \label{eq:finite-net-concentration}
\end{equation}

To achieve uniformity over $\Psi$, for any $H\in \cP(\R)$, choose $f\in\mathcal N$ with $\|\psi_{H,\rho}(\cdot;v_w)-f\|_\infty\le\rho$.  Then
\begin{align*}
 |(P-P_n)(\psi_{H,\rho}(\cdot;v_w)-f)|&\le2\rho,\\
 |P\{\psi_{H,\rho}(\cdot;v_w)^2\}-Pf^2|
 &\le P\{|\psi_{H,\rho}(\cdot;v_w)-f|\,|\psi_{H,\rho}(\cdot;v_w)+f|\}\le4\rho.
\end{align*}
Substituting these inequalities into \eqref{eq:finite-net-concentration} proves \eqref{eq:score-concentration} for every $H$ on the same event. 
\end{proof}

\subsection{Completing the proof}
\label{subsec:proof-local-main}

Now we are ready to complete the proof of \prettyref{thm:local-gaussian}. Choose the cutoff function $w$ at the beginning of \prettyref{sec:proof-local}, with parameters $(C_{\rm w},r_0,\kappa)=(2,\frac{1}{4},\frac{1}{16})$, and $\rho=n^{-D}$ for a sufficiently large constant $D>3$ to ensure that $\rho$ is sufficiently small. By \prettyref{lem:score-concentration}, with probability at least $1-\delta$, every approximate MLE $\widetilde G\in \cM_n(\eps_n)$ satisfies
\begin{align}\label{eq:basic-concentration}
(P-P_n)\psi_{\widetilde G,\rho}(\cdot;v_w)
 \le \eta P\{\psi_{\widetilde G,\rho}(\cdot;v_w)^2\} +
 C_\eta\left\{\frac{\log^5(1/\rho)+\log(1/\delta)}{n}+\rho\right\}. 
\end{align}
By \prettyref{lem:regularized-Pn} and \eqref{eq:population-curvature-final} in \prettyref{lem:curvature-variance-loss}, the LHS is lower bounded by
\begin{align*}
(P-P_n)\psi_{\widetilde G,\rho}(\cdot;v_w) &\ge \Delta_{\widetilde G,w} + c\mathcal A_{\widetilde G,w,\rho} - C\rho\log^{7/2}(1/\rho) - (\Delta_{\widetilde G,w} + C\varepsilon_n + Cn\rho) \\
&\ge c\mathcal A_{\widetilde G,w,\rho} - C\pth{\varepsilon_n + \frac{1}{n}},
\end{align*}
using the choice of $\rho=n^{-D}$ with $D>3$. On the other hand, the second moment bound \eqref{eq:second-moment-final} gives $P\{\psi_{\widetilde G,\rho}(\cdot;v_w)^2\}\le C\mathcal A_{\widetilde G,w,\rho}$. Plugging both bounds into \eqref{eq:basic-concentration} and choosing a sufficiently small constant $\eta>0$, on the same event with probability at least $1-\delta$, we have
\begin{align*}
    \mathcal A_{\widetilde G,w,\rho} \le C\left\{\frac{\log^5 n+\log(1/\delta)}{n}+\eps_n\right\}
\end{align*}
for every approximate MLE $\widetilde G\in \cM_n(\eps_n)$. By \eqref{eq:local-H-final} in \prettyref{lem:curvature-variance-loss}, the above inequality implies the first statement of \prettyref{thm:local-gaussian}. The second statement of \prettyref{thm:local-gaussian} follows from the first by partitioning $I$ into intervals of length at most $1$, and integrating the tails in each subinterval.

\section{Local Hellinger bounds for Poisson mixtures}
\label{sec:poisson}

In this section we prove \prettyref{thm:local-poisson} for Poisson mixtures. Throughout this section, $(\K\mu)(x)=\int_{\R_+}\Poi(x;\theta)\,d\mu(\theta)$ for a finite signed measure $\mu$ on $\R_+$, so that $p_G=\K G$. Our argument is similar to \prettyref{sec:proof-local}, with the definition of the regularized criterion function $\psi_{H,\rho}$ changed into
\begin{equation}\label{eq:criterion-function-poi}
\psi_{H,\rho}(x; v_w) = \frac{v_{H,w}(x)}{p_H(x) + v_{H,w}(x)/2 + \rho m_x}, 
\end{equation}
where $v_{H,w}=\K\{w(G^\star-H)\}$ is the same as \eqref{eq:basic-local-defs}, and $m_x:=\Poi(x;x)\asymp (x+1)^{-1/2}$. The change of regularization from $\rho$ to $\rho m_x$, albeit seemingly minor, plays an important role. Indeed, the factor $m_x$ is well suited to the square-root geometry of the Poisson distribution: 
\begin{equation}
 \frac{\Poi(x;\theta)}{m_x}=e^{x-\theta-x\log(x/\theta)} \le e^{-(\sqrt{x}-\sqrt{\theta})^2}, \qquad x,\theta \ge 0, 
 \label{eq:poi-kernel-tail}
\end{equation}
with the usual conventions when $x=0$ or $\theta=0$. In addition, since $m_x\le \min\{1,(2\pi x)^{-1/2}\}\le \sqrt{x+1}-\sqrt{x}$ for all $x\in \mathbb N$, for every interval $J\subseteq\R_+$,
\begin{equation}
 \sum_{x\in\mathbb N \cap J}m_x\le 1+|\sqrt{J}|.
 \label{eq:poi-counting}
\end{equation}
Besides \eqref{eq:poi-counting}, the empirical mean of the criterion function, i.e., \eqref{eq:poi-empirical} in \prettyref{lem:poi-statistical}, relies on this extra factor of $m_x$. Intuitively, this is because $p_H(x)\le \sup_{\theta\ge 0} \Poi(x;\theta)=m_x\to 0$ as $x\to\infty$, and changing $\rho$ into $\rho m_x$ ensures that the regularization will not always dominate $p_H(x)$ at large counts. 

This section is organized as follows. In \prettyref{subsec:poi-cutoff}, we introduce the admissibility requirement of $w$ and the functional inequality for Poisson mixtures. In \prettyref{subsec:proof-poisson-main}, we establish properties \prettyref{property:final-1}--\prettyref{property:final-5} of \prettyref{subsec:nonideal-program} for Poisson mixtures, and use them to complete the proof of \prettyref{thm:local-poisson}. All proofs are deferred to \prettyref{app:poisson}. 

\subsection{A functional inequality for Poisson mixtures}
\label{subsec:poi-cutoff}

As in the Gaussian case, we first specify the properties of the cutoff function $w$. 

\begin{definition}[Admissible cutoff functions for Poisson mixtures]
\label{defn:admissible-poisson}
Fix constants $C_{\rm w}\ge2$ and $r_0\in(0,1)$, and let $\rho\in(0,e^{-1}]$.  A function $w:\R_+\to\R$ is called an \emph{admissible cutoff function} with center $x_0\ge0$ and scale $R\ge1$ if it satisfies $0<w\le 1$, $w(x_0)=1$, and
\begin{equation}
 |\log w(\theta)-\log w(\theta')|\le\frac{|\sqrt\theta-\sqrt{\theta'}|}R,\qquad \theta,\theta'\ge0.
 \label{eq:poi-w-slow}
\end{equation}
It also satisfies the tail bounds
\begin{align}
 \sum_{x\ge0}m_xw(x)&\le C_{\rm w}R\log(1/\rho),
 \label{eq:poi-w-sum}\\
 \{x\in\mathbb N:w(x)>\rho^4\}&\subseteq\{x:|\sqrt x-\sqrt{x_0}|\le C_{\rm w}R\log(1/\rho)\}.
 \label{eq:poi-w-window}
\end{align}
In addition, for every $c\ge R^2$, the ratio $S_c(z)=w(ce^{2z/\sqrt c})/w(c)$ admits a convergent power series $S_c(z)=\sum_{r=0}^\infty\beta_{c,r}z^r$ for all $|z|<r_0R$, with the coefficient bound
\begin{equation}
 \beta_{c,0}=1,\qquad|\beta_{c,r}|\le C_{\rm w}(r_0R)^{-r},\qquad r\ge1.
 \label{eq:poi-w-analytic}
\end{equation}
Finally, it is nearly constant on $[0,4R^2]$:
\begin{equation}
 \left|\frac{w(\theta)}{w(\theta')}-1\right|\le C_{\rm w}\rho^7,\qquad \theta,\theta'\in[0,4R^2].
 \label{eq:poi-w-flat}
\end{equation}
\end{definition}

The parameters $(C_{\rm w},r_0)$ play the same roles as in \prettyref{defn:admissible-gaussian}: $r_0R$ is the radius of analyticity, and $C_{\rm w}$ bounds the coefficients and controls localization. The Lipschitz bound \eqref{eq:poi-w-slow} is the counterpart of \eqref{eq:w-loglip} in the coordinate $\sqrt x$, and the tail bounds \eqref{eq:poi-w-sum}--\eqref{eq:poi-w-window} replace the Gaussian exponential envelope \eqref{eq:w-tail}. The coefficient bounds \eqref{eq:poi-w-analytic} have exactly the same form as \eqref{eq:cutoff-analytic}, while the current definition of $S_c(z)$ uses the parametrization $z = \frac{\sqrt{c}}{2}\log(\theta/c)$, the natural parameter $\log \theta$ in the exponential family representation of the Poisson family shifted and scaled so that $z\approx\sqrt\theta-\sqrt c$ for $\theta\approx c$. Finally, compared to the Gaussian case, \prettyref{defn:admissible-poisson} involves the parameter $\rho>0$, and the flatness condition \eqref{eq:poi-w-flat} is an additional requirement to handle small counts.  

\begin{figure}[!t]
 \centering
 \includegraphics[width=\textwidth]{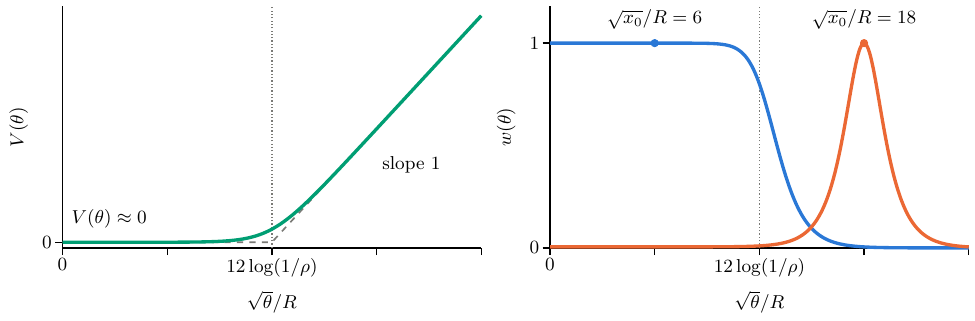}
 \caption{The function $V$ (left) and the cutoff $w$ (right) of \eqref{eq:poi-w-example}, as functions of $\sqrt\theta/R$, for $\rho=e^{-1}$.  The cutoff is shown for two centers $x_0$, marked by dots.}
 \label{fig:poi-cutoff}
\end{figure}

An admissible cutoff exists for every $\rho\in(0,e^{-1}]$, $R\ge1$ and $x_0\ge0$.  Specifically, we use
\begin{equation}
 w(\theta)=\operatorname{sech}\{V(\theta)-V(x_0)\},\qquad
 V(\theta)=\log\bigl(1+\rho^{12}e^{\sqrt\theta/R}\bigr),\qquad \theta\ge0.
 \label{eq:poi-w-example}
\end{equation}
\prettyref{fig:poi-cutoff} displays $V$ and $w$ in the coordinate $\sqrt\theta/R$. When both $x_0$ and $\theta$ are large, $V(\theta)-V(x_0)$ is close to $(\sqrt\theta-\sqrt{x_0})/R$, and $w$ is close to the cutoff of \prettyref{remark:cutoff-gaussian} in the coordinate $\sqrt\theta$. In general, $w(\theta)$ localizes around $\theta = x_0$ while satisfying the flatness condition \eqref{eq:poi-w-flat} for small $\theta$. 

\begin{lemma}
\label{lem:poi-cutoff}
For every $\rho\in(0,e^{-1}]$, $R\ge1$ and $x_0\ge0$, the cutoff \eqref{eq:poi-w-example} is admissible in the sense of \prettyref{defn:admissible-poisson}, with center $x_0$, scale $R$ and parameters $(C_{\rm w},r_0)=(17,\frac14)$.
\end{lemma}

The proof is given in \prettyref{app:poi-cutoff}.  As in the Gaussian case, the functional inequality below holds for any admissible cutoff, without requiring the specific choice \eqref{eq:poi-w-example}.

\begin{proposition}
\label{prop:poi-commutator}
Fix $C_{\rm w}\ge2$, $r_0\in(0,1)$ and $\kappa>0$.  There are positive constants $A_0,C,\rho_0$, depending only on $\kappa,C_{\rm w},r_0$, such that the following holds for every $\rho\in(0,\rho_0)$.  Let $w$ be an admissible cutoff function in \prettyref{defn:admissible-poisson} with parameters $(C_{\rm w},r_0)$, center $x_0\ge0$ and scale $R=A_0\log^{5/2}(1/\rho)$.  Let $\mu$ be a finite signed measure on $\R_+$ with $\|\mu\|_{\rm TV}\le2$, and $\nu$ be a finite nonnegative measure on $\R_+$ with $\nu(\R_+)\le3/2$.  Then
\begin{equation}
 \sum_{x\ge0}
 \frac{|\K(w\mu)(x)-w(x)\K\mu(x)|^2}
 {w(x)\{\K\nu(x)+\rho m_x\}}
 \le\kappa\sum_{x\ge0}
 \frac{|\K(w\mu)(x)|^2}{w(x)\{\K\nu(x)+\rho m_x\}}
 +C\rho^{10}.
 \label{eq:poi-commutator}
\end{equation}
\end{proposition}

The proof, given in \prettyref{app:proof-poi-commutator}, follows that of \prettyref{prop:commutator} by partitioning the counts $x\ge R^2$ into intervals of length of order $1/\sqrt{\log(1/\rho)}$ in the coordinate $\sqrt x$. On each interval, \prettyref{lem:poi-floor-score}, obtained by refining the argument of \cite[Lemma~13]{shen2022empirical}, shows that the denominator $\K\nu(x)+\rho m_x$ is comparable to a constant. Thus the main step again reduces to a reverse Poincar\'e inequality similar to the Gaussian case. For the remaining counts $0\le x<R^2$, the flatness condition \eqref{eq:poi-w-flat} makes their contribution to the left-hand side of \eqref{eq:poi-commutator} negligible.

\subsection{Proof of \texorpdfstring{\prettyref{thm:local-poisson}}{Theorem \getrefnumber{thm:local-poisson}}}
\label{subsec:proof-poisson-main}

For the remainder of this section, fix $(C_{\rm w},r_0)=(17,\frac14)$ as in \prettyref{lem:poi-cutoff}.
Let $I=[a,b]\subseteq\R_+$ with $\sqrt b-\sqrt a\le1$, and let $x_0=\{(\sqrt a+\sqrt b)/2\}^2$, so that
\begin{equation}
 |\sqrt x-\sqrt{x_0}|\le\frac12,\qquad x\in I.
 \label{eq:poi-interval}
\end{equation}
We set $\rho=n^{-D}$ for a sufficiently large fixed constant $D>3$, and use the cutoff $w$ of \eqref{eq:poi-w-example} with center $x_0$ and scale $R=A_0\log^{5/2}(1/\rho)$, where $A_0$ is the constant of \prettyref{prop:poi-commutator} with $\kappa=\frac1{16}$.  For $H\in\cP(\R_+)$, use the criterion function $\psi_{H,\rho}$ in \eqref{eq:criterion-function-poi}, and set
\[
\begin{aligned}
 \Delta_{H,w}&:
 =\int_{\R_+}w(\theta)\,d(G^\star-H)(\theta),\\
 \mathcal A_{H,w,\rho}&:=\sum_{x\in\mathbb N}
 \frac{v_{H,w}(x)^2}{w(x)\{p_H(x)+v_{H,w}(x)/2+\rho m_x\}}.
\end{aligned}
\]
The next two lemmas establish properties \prettyref{property:final-1}--\prettyref{property:final-5} of \prettyref{subsec:nonideal-program} for Poisson mixtures. They replace \prettyref{lem:regularized-Pn}, \prettyref{lem:curvature-variance-loss}, and \prettyref{lem:score-entropy}, and the proofs are given in \prettyref{app:proof-poi-statistical} and \prettyref{app:proof-poi-entropy}, respectively.

\begin{lemma}
\label{lem:poi-statistical}
Let $A_0$ be the constant of \prettyref{prop:poi-commutator} with $\kappa=\frac1{16}$, and let $w$ be the cutoff \eqref{eq:poi-w-example} with center $x_0$ and scale $R=A_0\log^{5/2}(1/\rho)$.  Suppose that $I$ satisfies \eqref{eq:poi-interval}.  There exist absolute constants $c,C,\rho_0>0$ such that the following holds for all $\rho\in(0,\rho_0)$.  For every $\widetilde G\in\mathcal M_n(\varepsilon_n)$,
\begin{equation}
 P_n\psi_{\widetilde G,\rho}(\cdot;v_w)\le\Delta_{\widetilde G,w}+2\varepsilon_n+2n\rho.
 \label{eq:poi-empirical}
\end{equation}
For every $H\in\cP(\R_+)$, 
\begin{align}
 P\psi_{H,\rho}(\cdot;v_w)-\Delta_{H,w}&\ge c\mathcal A_{H,w,\rho}-C\rho\log^{7/2}(1/\rho),
 \label{eq:poi-curvature}\\
 P\{\psi_{H,\rho}(\cdot;v_w)^2\}&\le C\mathcal A_{H,w,\rho},
 \label{eq:poi-variance}\\
 H^2(p_{G^\star},p_H;I)&\le C(\mathcal A_{H,w,\rho}+\rho).
 \label{eq:poi-loss}
\end{align}
\end{lemma}

\begin{lemma}
\label{lem:poi-entropy}
Let $w$ be the cutoff \eqref{eq:poi-w-example} with center $x_0\ge0$ and scale $R=A_0\log^{5/2}(1/\rho)$.  There exist absolute constants $C,\rho_0>0$ depending only on $A_0$ such that, for all $\rho\in(0,\rho_0)$,
\begin{equation}
 \log N\bigl(\rho,\{\psi_{H,\rho}(\cdot;v_w):H\in\cP(\R_+)\},\norm\cdot_\infty\bigr)\le C\log^5(1/\rho).
 \label{eq:poi-entropy}
\end{equation}
This cover can be chosen to be proper.
\end{lemma}

We now complete the proof of \prettyref{thm:local-poisson}. Using the metric entropy bound in \prettyref{lem:poi-entropy} and the same argument of \prettyref{lem:score-concentration}, for every fixed $\eta>0$, with probability at least $1-\delta$, we have
\[
 (P-P_n)\psi_{H,\rho}(\cdot;v_w)
 \le\eta P\{\psi_{H,\rho}(\cdot;v_w)^2\}
 +C_\eta\left\{\frac{\log^5(1/\rho)+\log(1/\delta)}{n}+\rho\right\}
\]
simultaneously for every $H\in\cP(\R_+)$. On this event, let $\widetilde G\in\mathcal M_n(\varepsilon_n)$ be any measurable choice of the approximate MLE.  By \eqref{eq:poi-empirical} and \eqref{eq:poi-curvature}, the left-hand side satisfies
\[
\begin{aligned}
 (P-P_n)\psi_{\widetilde G,\rho}(\cdot;v_w)
 &\ge c\mathcal A_{\widetilde G,w,\rho}
       -C\rho\log^{7/2}(1/\rho)-2\varepsilon_n-2n\rho\\
 &\ge c\mathcal A_{\widetilde G,w,\rho}
       -C\left(\varepsilon_n+\frac1n\right),
\end{aligned}
\]
using $\rho=n^{-D}$ with $D>3$.  By \eqref{eq:poi-variance} and the same choice of $\rho$, the right-hand side is upper bounded by
\[
\begin{aligned}
\eta C\mathcal A_{\widetilde G,w,\rho}
 +C_\eta\frac{\log^5 n+\log(1/\delta)}{n}.
\end{aligned}
\]
Choose a fixed $\eta>0$ such that $\eta C\le c/2$. Solving the resulting inequality shows that, on the same event,
\[
 \mathcal A_{\widetilde G,w,\rho}
 \le C\left\{\frac{\log^5 n+\log(1/\delta)}{n}+\varepsilon_n\right\}
\]
for every $\widetilde G\in\mathcal M_n(\varepsilon_n)$, and \eqref{eq:poi-loss} gives the first statement of \prettyref{thm:local-poisson}.  The second statement follows from the first by covering $I=[a,b]$ with at most $2(\sqrt b-\sqrt a)$ intervals $I_j$ with length at most $1$ under the square-root coordinate, and integrating the tails on each $I_j$.

\appendix

\section{Proof of the functional inequality}
\label{app:functional}
\label{sec:analytic}
\label{app:proofs-for-proposition}

This section proves \prettyref{prop:commutator}. Throughout the proof, we write
\begin{equation} \label{eq:d-mixture-floor}
 e=\K(w\mu)-w\K\mu,\qquad d=\K\nu+\rho.
\end{equation}

\subsection{Preliminaries}
\label{subsec:preliminaries}

We first bound the logarithmic derivative of the denominator $d$ in \eqref{eq:d-mixture-floor}. 

\begin{lemma}
\label{lem:floor-score}
For $d$ in \eqref{eq:d-mixture-floor} and every measure $\nu$ with $\nu(\R)\le 3/2$, there is a universal constant $C>0$ such that
\begin{equation*}
 \left|\frac{d'(x)}{d(x)}\right|\le C\sqrt{\log(1/\rho)},
 \qquad x\in\R.
\end{equation*}
\end{lemma}

\begin{proof}
Let $m=\nu(\R)\ge 0$. If $m=0$, then $d\equiv \rho$ is a constant, and the result holds. If $m>0$, let $G=\nu/m$, so that $d=mp_G+\rho$. Since $m\le 3/2$, \cite[Proposition~1, (3.4)]{JiangZhang2009} gives
\[
 \frac{|d'(x)|}{d(x)}
 =\frac{|p_G'(x)|}{p_G(x)+\rho/m}
 \le\frac{|p_G'(x)|}{\max\{p_G(x),2\rho/3\}}
 \le\sqrt{\log\!\frac{1}{2\pi(2\rho/3)^2}}
 \le C\sqrt{\log(1/\rho)}.
\]
\end{proof}

The next result is the Markov's inequality for polynomials. 

\begin{lemma}
\label{lem:short-block-Markov}
For every interval $I$ of length $\lambda>0$ and every polynomial $P$ of degree at most $k\ge1$,
\begin{equation*}
 \norm{P^{(r)}}_{L_2(I)}
 \le\left(\frac{Ck^2}{\lambda}\right)^r\norm P_{L_2(I)},
 \qquad 0\le r\le k.
\end{equation*}
The constant $C$ is absolute.
\end{lemma}

\begin{proof}
Markov's inequality \cite{HilleSzegoTamarkin1937} states that $\|P'\|_{L_2[-1,1]}\le Ck^2\|P\|_{L_2[-1,1]}$. Iterating this bound and rescaling to the interval $I$ give the target result. 
\end{proof}

\subsection{Local polynomial approximation}
\label{app:proof-poly-approx}

A main step in the proof of \prettyref{prop:commutator} is a polynomial approximation result for $\K\mu$ and $\K(w\mu)$ on a short interval. Let $\mu$ be a finite signed measure with $\|\mu\|_{\rm TV}\le2$. Around $c\in \R$, the identity $\phi(u-z)=\phi(u)e^{uz-z^2/2}$ gives
\begin{equation}
 (\K\mu)(c+u)=\phi(u)F_c(u),\qquad
 (\K(w\mu))(c+u)=w(c)\phi(u)H_c(u),
 \label{eq:kernel-factor}
\end{equation}
where
\begin{align}
 F_c(u)&=\int e^{uz-z^2/2}\,d\mu_c(z),
 \label{eq:Fc-def}\\
 H_c(u)&=\int S_c(z)e^{uz-z^2/2}\,d\mu_c(z).
\label{eq:Hc-def}
\end{align}
Here $\mu_c(A)=\mu(c+A)$ is the translation of $\mu$ by $-c$, and we recall that $S_c(z) = \frac{w(c+z)}{w(c)}$ is the ratio function in \prettyref{defn:admissible-gaussian}. Our target is to find a degree-$k$ polynomial $P_{c,k}$, with $k\asymp \log(1/\rho)$, such that $F_c - P_{c,k}$ is uniformly small on the unit interval $[-1,1]$. In addition, motivated by the expressions in \eqref{eq:Fc-def} and \eqref{eq:Hc-def}, we also want $S_c(D)P_{c,k}$ to be a good approximation of $H_c$ on the same interval. Here $D$ is the differential operator, so that for the infinite series $S_c(x)=\sum_{r=0}^\infty \beta_{c,r}x^r$, we define
\[
 S_c(D)P=\sum_{r=0}^{\deg P}\beta_{c,r}P^{(r)}.
\]
The following lemma states the desired approximation results. 

\begin{lemma}
\label{lem:poly-approx}
Under the conditions of \prettyref{prop:commutator}, let $C,A_0>0$ be large absolute constants depending only on $C_{\rm w},r_0$, and take $k=\lceil C\log(1/\rho)\rceil$. There is a polynomial $P_{c,k}$ of degree at most $k$ such that
\begin{align*}
 \norm{F_c-P_{c,k}}_{L_\infty([-1,1])}
 &\le\rho^{10},
 \\
 \norm{H_c-S_c(D)P_{c,k}}_{L_\infty([-1,1])}
 &\le\rho^{10}.
\end{align*}
\end{lemma}

\begin{proof}
Expanding \eqref{eq:Fc-def} as a series of $u$: 
\begin{equation*}
 F_c(u)=\sum_{j\ge0}\alpha_j u^j,
 \qquad
 \alpha_j=\frac1{j!}\int z^j e^{-z^2/2}\,d\mu_c(z).
\end{equation*}
Let $P_{c,k}(u)=\sum_{j=0}^k\alpha_ju^j$. For $j\ge1$, since $\sup_{t\ge 0} t^je^{-t^2/2}=(j/e)^{j/2}$ and $\|\mu_c\|_{\rm TV}\le 2$, we have
\begin{equation*}
 |\alpha_j|
 \le\frac{2}{j!}\left(\frac je\right)^{j/2}
 \le2\left(\frac ej\right)^{j/2}.
\end{equation*}
In particular, $|\alpha_j|\le C2^{-j}$ for all sufficiently large $j$. It follows that $\norm{F_c-P_{c,k}}_{L_\infty([-1,1])}\le C2^{-k}$ once $k$ exceeds an absolute constant, and this bound is at most $\rho^{10}$ by our choice of $k$. 

We next show that $S_c(D)P_{c,k}$ is also a good approximation of $H_c$. By the definition of $S_c(D)$, the coefficient of $u^j$ in $S_c(D)P_{c,k}$ is
\begin{equation*}
 \frac1{j!}\int z^j
 \bpth{\sum_{r=0}^{k-j}\beta_{c,r}z^r}
 e^{-z^2/2}\,d\mu_c(z),
 \qquad 0\le j\le k.
\end{equation*}
Therefore, $H_c(u) - S_c(D)P_{c,k}(u) = \sum_{j\ge 0} r_j u^j$, with
\begin{equation*}
 r_j=\frac1{j!}\int z^j
\bpth{S_c(z)-\sum_{r=0}^{k-j}\beta_{c,r}z^r}
 e^{-z^2/2}\,d\mu_c(z).
\end{equation*}
Here the sum is understood as $0$ if $j>k$. We claim that
\begin{equation}\label{eq:r-j-bound}
|r_j| \le \begin{cases}
    C2^{-k} &\text{if } 0\le j\le k \\
    C2^{-j} &\text{if } j > k
\end{cases}, 
\end{equation}
which clearly implies that $\norm{H_c-S_c(D)P_{c,k}}_{L_\infty([-1,1])} \le C\sum_{j\ge 0}2^{-\max\{j,k\}} = C(k+2)2^{-k} \le \rho^{10}$. 

For $0\le j\le k$, we bound $|r_j|$ by splitting the integral at $|z|=r_0R/2$, where we recall that $R=A_0\log^{5/2}(1/\rho)$ is the scale parameter of the cutoff $w$. For $|z|\le r_0R/2$, the coefficient bound \eqref{eq:cutoff-analytic} implies that 
\begin{equation*}
 \left|S_c(z)-\sum_{r=0}^{k-j}\beta_{c,r}z^r\right|
 \le 2C_{\rm w}
       \left(\frac{|z|}{r_0R}\right)^{k-j+1}.
\end{equation*}
Using $\sup_{t\ge 0} t^je^{-t^2/2}=(j/e)^{j/2}$ and $\|\mu_c\|_{\rm TV}\le 2$ again, the integral over $|z|\le r_0R/2$ in the definition of $|r_j|$ is at most
\[
 \frac{C}{j!}\left(\frac{k+1}{e}\right)^{(k+1)/2} \pth{\frac{1}{r_0R}}^{k-j+1}.
\]
Using $(k+1)!\ge ((k+1)/e)^{k+1}$ and $(k+1)!/j!\le (k+1)^{k+1-j}$, this is further bounded by
\begin{align*}
\frac{C(k+1)!}{j!}\pth{\frac{e}{k+1}}^{(k+1)/2} \pth{\frac{1}{r_0R}}^{k-j+1} 
\le C\pth{\frac{e}{k+1}}^{(k+1)/2} \pth{\frac{k+1}{r_0R}}^{k-j+1} \le C2^{-k}
\end{align*}
for sufficiently large $k$, where the last step uses $k+1\le r_0R$ for a large enough $A_0>0$. On $|z|>r_0R/2$, the coefficient bound $|\beta_{c,r}|\le C_{\rm w}(r_0R)^{-r}$ in \eqref{eq:cutoff-analytic} and $S_c(z)\le e^{|z|/R}$ in \eqref{eq:w-ratio} imply that
\begin{align*}
\left| S_c(z)-\sum_{r=0}^{k-j}\beta_{c,r}z^r \right| \le e^{|z|/R} + \sum_{r=0}^k C_{\rm w} \pth{\frac{|z|}{r_0 R}}^r \le e^{|z|/R} + C_{\rm w} e^{k|z|/(r_0 R)} \le Ce^{|z|}, 
\end{align*}
where the last step uses $R\ge 1$ and $r_0 R\ge k$ for $A_0>0$ large enough. Together with $|z|^j/j!\le e^{|z|}$, we have
\begin{equation*}
\left| \frac1{j!}\int_{|z|> r_0R/2} z^j
\bpth{S_c(z)-\sum_{r=0}^{k-j}\beta_{c,r}z^r}
 e^{-z^2/2}\,d\mu_c(z) \right| \le 2C\sup_{t\ge r_0R/2} e^{-t^2/2+2t} \le C'2^{-k}. 
\end{equation*}
This shows that $|r_j| \le C2^{-k}$ for $0\le j\le k$. 

For $j>k$, the sum is absent, and we directly use $S_c(z)\le e^{|z|/R}\le e^{|z|}$ from \eqref{eq:w-ratio}: 
\begin{align*}
|r_j| \le \frac{1}{j!}\int |z|^j e^{-z^2/2+|z|} d|\mu_c|(z) \le \frac{1}{j!}\int |z|^j e^{-z^2/4+1} d|\mu_c|(z) \le \frac{2e}{j!}\pth{\frac{2j}{e}}^{j/2}. 
\end{align*}
For large enough $j$, this is clearly at most $C2^{-j}$. Therefore the proof of \eqref{eq:r-j-bound} is complete. 
\end{proof}

\subsection{Proof of \texorpdfstring{\prettyref{prop:commutator}}{Proposition \getrefnumber{prop:commutator}}}
\label{app:proof-commutator}
We are ready to apply the approximation results in \prettyref{lem:poly-approx} to various short intervals. Partition $\R$ into
\[
 I_c=[c-\lambda/2,c+\lambda/2],\qquad c\in \lambda\mathbb Z, \qquad \lambda := \frac{1}{\sqrt{\log(1/\rho)}} \le 1. 
\]
We will prove that, for any fixed $\kappa>0$, choosing $A_0$ sufficiently large gives
\begin{equation}
 \int_{I_c}\frac{e(x)^2}{w(x)d(x)}\,dx
 \le\kappa\int_{I_c}\frac{|\K(w\mu)(x)|^2}{w(x)d(x)}\,dx
       +Cw(c)\rho^{19},
 \label{eq:block-to-energy}
\end{equation}
uniformly in $c$.

Fix one such interval. By \eqref{eq:kernel-factor} and $w(c+u)=w(c)S_c(u)$, we have
\begin{equation*}
 \frac{e(c+u)}{w(c)\phi(u)}=H_c(u)-S_c(u)F_c(u).
\end{equation*}
Define
\[
 \Omega_c(u):=\frac{\phi(u)^2}{d(c+u)},\qquad
 \norm{Q}_c^2 := \norm{Q}_{L_2(I_c-c,\Omega_c)}^2
 =\int_{-\lambda/2}^{\lambda/2}|Q(u)|^2\Omega_c(u)\,du.
\]
Under this notation, the change of variables $x=c+u$ gives
\begin{align*}
 \int_{I_c}\frac{e(x)^2}{w(x)d(x)}\,dx
 &=w(c)\int_{-\lambda/2}^{\lambda/2}
   \frac{|H_c-S_cF_c|^2}{S_c}\Omega_c\,du,\\
 \int_{I_c}\frac{|\K(w\mu)(x)|^2}{w(x)d(x)}\,dx
 &=w(c)\int_{-\lambda/2}^{\lambda/2}
   \frac{|H_c|^2}{S_c}\Omega_c\,du.
\end{align*}
By \eqref{eq:w-ratio}, $e^{-\lambda/(2R)}\le S_c(u)\le e^{\lambda/(2R)}$ for $|u|\le \lambda/2$. In particular, $1/2\le S_c(u)\le2$. It is therefore enough to prove
\begin{equation}
 \norm{H_c - S_cF_c}_c^2
 \le\frac{\kappa}{4} \norm{H_c}_c^2 +C\rho^{19}.
 \label{eq:block-commutator}
\end{equation}

Take $P=P_{c,k}$ from \prettyref{lem:poly-approx}, where $k=\lceil C\log(1/\rho)\rceil$. We use the following decomposition: 
\begin{align}
 H_c-S_cF_c
 &=(H_c-S_c(D)P)+(S_c(D)P-P)
   +(1-S_c)P+S_c(P-F_c).
 \label{eq:commutator-decomp}
\end{align}
We bound these terms separately. 
\begin{enumerate}
    \item For the first term $H_c-S_c(D)P$, \prettyref{lem:poly-approx} shows that $\|H_c-S_c(D)P\|_{L_\infty([-1,1])} \le \rho^{10}$. Since $\Omega_c\le \rho^{-1}$ and $\lambda\le1$, every bounded $Q$ satisfies
    \begin{equation}
\norm{Q}_c\le\sqrt{\lambda/\rho}\,\norm{Q}_{L_\infty([-1,1])}
 \le \rho^{-1/2}\norm{Q}_{L_\infty([-1,1])}.
 \label{eq:Omega-upper}
\end{equation}
This implies that $\|H_c-S_c(D)P\|_c \le \rho^{19/2}$. 
\item For the second term $S_c(D)P-P$, use \prettyref{lem:floor-score}. Since $\lambda\sqrt{\log(1/\rho)}=1$, this gives
\begin{equation*}
 e^{-C}d(c)\le d(c+u)\le e^Cd(c),\qquad
 \frac{c_1}{d(c)}\le\Omega_c(u)\le\frac{C}{d(c)},
 \qquad |u|\le \lambda/2.
\end{equation*}
Applying \prettyref{lem:short-block-Markov} and comparing the weighted and unweighted norms yields
\begin{equation*}
 \norm{P^{(r)}}_c
 \le C\left(\frac{Ck^2}{\lambda}\right)^r\norm{P}_c,
 \qquad 0\le r\le k.
\end{equation*}
Thus, by $\beta_{c,0}=1$ and the coefficient bound \eqref{eq:cutoff-analytic},
\begin{align}
 \norm{S_c(D)P-P}_c
 \le\sum_{r=1}^k|\beta_{c,r}|\norm{P^{(r)}}_c \le C\sum_{r=1}^k\left(\frac{Ck^2}{\lambda R}\right)^r\norm{P}_c
 \le\frac{C}{A_0}\norm{P}_c.
 \label{eq:SDP-operator-small}
\end{align}
For the last inequality, the ratio of the geometric sum is at most $C/A_0$, so a sufficiently large choice of $A_0$ makes it at most $1/2$.
\item For the third term $(1-S_c)P$, \eqref{eq:w-ratio} gives
\[
 \sup_{|u|\le \lambda/2}|1-S_c(u)|
 \le e^{\lambda/(2R)}-1\le \frac{C\lambda}{R}\le \frac{C}{A_0}.
\]
Its norm is consequently at most $(C/A_0)\norm{P}_c$.
\item For the last term $S_c(P-F_c)$, a similar analysis to the first term gives $\|P-F_c\|_c\le \rho^{19/2}$. As $|S_c|\le2$ on this interval, we have $\|S_c(P-F_c)\|_c\le 2\rho^{19/2}$. 
\end{enumerate}
 Combining the four bounds gives
\[
 \norm{H_c-S_cF_c}_c
 \le\frac{C}{A_0}\norm{P}_c+3\rho^{19/2}.
\]
The bound on $\norm{H_c-S_c(D)P}_c$ and \eqref{eq:SDP-operator-small} give
\[
 \norm{P}_c
 \le\norm{P-S_c(D)P}_c+\norm{S_c(D)P-H_c}_c+\norm{H_c}_c
 \le\frac{C}{A_0}\norm{P}_c+\rho^{19/2}+\norm{H_c}_c.
\]
Choosing a large enough $A_0$ with $C/A_0\le1/2$, the above inequality implies $\norm{P}_c\le2\norm{H_c}_c+2\rho^{19/2}$. Substituting this bound into the preceding estimate and using $(u+v)^2\le2u^2+2v^2$ gives
\[
 \norm{H_c-S_cF_c}_c^2
 \le\frac{C}{A_0^2}\norm{H_c}_c^2+C\rho^{19}.
\]
Choosing a large enough $A_0$ with $C/A_0^2\le \kappa/4$, the above inequality proves \eqref{eq:block-commutator}, and hence \eqref{eq:block-to-energy}.

Finally, sum \eqref{eq:block-to-energy} over $c\in \lambda\mathbb Z$. By \eqref{eq:w-tail}, the sum of the remainder is
\[
 \rho^{19}\sum_{c\in \lambda\mathbb Z}w(c)
 \le C\rho^{19}\left(1+\frac R\lambda\right)
 =C\rho^{19}\{1+A_0\log^3(1/\rho)\}
 \le C\rho^{10},
\]
for $\rho$ small enough. This proves \prettyref{prop:commutator}.

\section{Deferred proofs for Gaussian mixtures}
\label{app:gaussian}
\label{app:proofs-for-theorem-1-2}

\subsection{Proof of \texorpdfstring{\prettyref{thm:gaussian-LB}}{Theorem \getrefnumber{thm:gaussian-LB}}}
\label{app:proof-gaussian-LB}

We use Assouad's lemma \cite{Assouad1983} in the following form, which is a variant of \cite[Lemma~2.12]{Tsybakov2009}. 

\begin{lemma}
\label{lem:assouad}
Let $\{\Pp_\sigma:\sigma\in\{-1,1\}^N\}$ be probability measures on a common sample space, with expectations $\E_\sigma$, and let $\ell_1,\ldots,\ell_N$ be nonnegative loss functions. Suppose that there are $\alpha,\beta>0$ such that, whenever $\sigma$ and $\sigma'$ differ only in the $k$th coordinate,
\[
\ell_k(t,\sigma)+\ell_k(t,\sigma')\ge\alpha\quad\text{for every }t,
 \qquad
 \mathrm{TV}(\Pp_\sigma, \Pp_{\sigma'}) \le 1-\beta.
\]
Then
\[
\inf_T \max_{\sigma\in \{-1,1\}^N }\E_\sigma\sum_{k=1}^N\ell_k(T,\sigma)\ge\frac{N\alpha\beta}2.
\]
\end{lemma}

For mixture models, we apply \prettyref{lem:assouad} in the following form. Here $p_\theta$ is a generic parametric family, including both Gaussian and Poisson distributions, and $p_{G^\star} = \int p_\theta \,dG^\star(\theta)$. 

\begin{lemma}
\label{lem:assouad-blocks}
Let $U_1,\ldots,U_N$ be disjoint subintervals of $I$ with $N\le n$, and let $\theta_1,\theta_1',\ldots,\theta_N,\theta_N'\in\Theta$ satisfy, for some $\gamma,\Gamma>0$ and every $k$,
\begin{equation}
 \int_{U_k}|p_{\theta_k}-p_{\theta_k'}|\ge\gamma,
 \qquad
 \sum_{l=1}^N\int_{U_k}(p_{\theta_l}+p_{\theta_l'})\le\Gamma.
 \label{eq:assouad-conditions}
\end{equation}
Then there is an absolute constant $c>0$, depending only on $(\gamma,\Gamma)$, such that
\[
\inf_{\widehat p}\sup_{G^\star\in \cP(\Theta)}\E_{G^\star}H^2(\widehat p,p_{G^\star};I)\ge \frac{cN}{n}. 
\] 
\end{lemma}

\begin{proof}
Let $\omega=\frac14(N/n)^{1/2}\le\frac14$ and, for $\sigma\in\{-1,1\}^N$, construct
\[
 G_\sigma=\frac1{2N}\sum_{k=1}^N\bigl\{(1+\sigma_k\omega)\delta_{\theta_k}+(1-\sigma_k\omega)\delta_{\theta_k'}\bigr\},
 \qquad p_\sigma=p_{G_\sigma}.
\]
Let $\Pp_\sigma$ be the law of a sample of size $n$ from $p_\sigma$, and let $\ell_k(\widehat p,\sigma)=H^2(\widehat p,p_\sigma;U_k)$.  Since $U_1,\dots,U_N$ are disjoint subsets of $I$, we have $\sum_k\ell_k(\widehat p,\sigma)\le H^2(\widehat p,p_\sigma;I)$. 

Let $\sigma$ and $\sigma'$ differ only in the $k$th coordinate; we check the two conditions of \prettyref{lem:assouad}. In this case, $G_\sigma-G_{\sigma'}=\pm(\omega/N)(\delta_{\theta_k}-\delta_{\theta_k'})$ and $G_{\sigma'}\ge(1-\omega)(\delta_{\theta_k}+\delta_{\theta_k'})/(2N)$, so
\[
 p_\sigma-p_{\sigma'}=\pm\frac\omega N(p_{\theta_k}-p_{\theta_k'}),
 \qquad
 p_{\sigma'}\ge\frac{1-\omega}{2N}(p_{\theta_k}+p_{\theta_k'}).
\]
Using $|p_{\theta_k}-p_{\theta_k'}|\le p_{\theta_k}+p_{\theta_k'}$, the $\chi^2$ divergence is bounded by
\[
 \chi^2(p_\sigma\|p_{\sigma'})
 := \int\frac{(p_\sigma-p_{\sigma'})^2}{p_{\sigma'}}
 \le\frac{2\omega^2}{(1-\omega)N}\int\frac{(p_{\theta_k}-p_{\theta_k'})^2}{p_{\theta_k}+p_{\theta_k'}}
 \le\frac{4\omega^2}{(1-\omega)N}
 \le\frac1{3n}.
\]
As a result, $\mathrm{KL}(\Pp_\sigma\|\Pp_{\sigma'})=n\,\mathrm{KL}(p_\sigma\|p_{\sigma'})\le n\chi^2(p_\sigma\|p_{\sigma'})\le \frac 13$, and $\mathrm{TV}(\Pp_\sigma, \Pp_{\sigma'})\le \sqrt{\frac12 \mathrm{KL}(\Pp_\sigma\|\Pp_{\sigma'})}\le \frac{1}{\sqrt{6}}$ by Pinsker. Therefore, we can choose the constant $\beta = 1-\frac{1}{\sqrt{6}} > 0$ in \prettyref{lem:assouad}. 

For the loss separation, Cauchy--Schwarz inequality gives, for nonnegative $f$ and $g$,
\[
 \int_{U_k}|f-g|=\int_{U_k}|\sqrt f-\sqrt g|(\sqrt f+\sqrt g)
 \le H(f,g;U_k)\Bigl\{2\int_{U_k}(f+g)\Bigr\}^{1/2}.
\]
By \eqref{eq:assouad-conditions}, $\int_{U_k}|p_\sigma-p_{\sigma'}|\ge\omega\gamma/N$ and $\int_{U_k}(p_\sigma+p_{\sigma'})\le(1+\omega)\Gamma/N$.  Therefore
\[
 H^2(p_\sigma,p_{\sigma'};U_k)\ge\frac{\omega^2\gamma^2}{2(1+\omega)\Gamma N}\ge\frac{c}{n}.
\]
Since $H(\cdot,\cdot;U_k)$ satisfies the triangle inequality, we can choose $\alpha=\frac{c}{2n}$ in \prettyref{lem:assouad}. The claimed result then follows from \prettyref{lem:assouad}. 
\end{proof}

\begin{proof}[Proof of \prettyref{thm:gaussian-LB}]
Let $I=[a,b]$ and $N=\min\{\lfloor(b-a+4)/5\rfloor,n\}$.  For $k\le N$, choose $s_k=a+5(k-1)$, $U_k=[s_k,s_k+1]$, $\theta_k=s_k+\frac12$ and $\theta_k'=s_k+\frac92$. It is easy to verify that $U_1,\dots,U_N$ are disjoint subintervals of $I$, with $N\ge c\min\{b-a,n\}$ for some absolute constant $c>0$. 

Let $Z\sim N(0,1)$.  The interval $U_k$ has length one and is centered at $\theta_k$, and each of its points is at distance at least $7/2$ from $\theta_k'$.  Hence
\[
 \int_{U_k}|\phi(x-\theta_k)-\phi(x-\theta_k')|\,dx
 \ge\Pp(\theta_k+Z\in U_k)-\Pp(\theta_k'+Z\in U_k)
 \ge\Pp(|Z|\le\tfrac12)-\Pp(|Z|\ge\tfrac72),
\]
which is the first condition in \eqref{eq:assouad-conditions} with $\gamma=\Pp(|Z|\le1/2)-\Pp(|Z|\ge7/2)>0$.  For the second condition, among the list $\theta_1,\theta_1',\dots,\theta_N,\theta_N'$, there are at most $1$ of them with $\dist(\theta, U_k)=0$, at most $5$ of them with $\dist(\theta,U_k)\le 5$, at most $9$ of them with $\dist(\theta,U_k)\le 10$, etc. Therefore, for every $x\in U_k$, 
\begin{align*}
\sum_{\ell=1}^N (\phi(x-\theta_\ell) + \phi(x-\theta_\ell')) \le \phi(0)\pth{1+4\sum_{m\ge 0} e^{-(5m)^2/2} } =: \Gamma < \infty, 
\end{align*}
and we can choose the same $\Gamma$ in \eqref{eq:assouad-conditions}. Now \prettyref{lem:assouad-blocks}, applied to the Gaussian family $p_\theta=\phi(\cdot-\theta)$, gives a minimax lower bound of order $\Omega(N/n)=\Omega(\min\{(b-a)/n,1\})$.
\end{proof}

\subsection{Proof of \texorpdfstring{\prettyref{cor:global-gaussian}}{Corollary \getrefnumber{cor:global-gaussian}}}
\label{app:proof-global-gaussian}

Let $\widetilde G$ be any measurable choice from $\mathcal M_n(\varepsilon_n)$, and put
\[
 s_n=\sqrt{2\log(2n)},\qquad
 r_n=\frac{\log^5 n}{n}+\varepsilon_n.
\]
Integrating the tail bound in \prettyref{thm:local-gaussian} yields
\begin{equation}
 \E_{G^\star}H^2(p_{\widetilde G},p_{G^\star};I)\le Cr_n
 \qquad\text{whenever }|I|\le1.
 \label{eq:global-gaussian-local-mean}
\end{equation}

Fix a compact set $S\subseteq\R$, and set
\[
 D=\{\theta: \dist(\theta, S)>2s_n\},\qquad \alpha=\widetilde G(D).
\]
We form the nonnegative measure
\[
 \nu=\left(1-\frac12 1_D\right)\widetilde G
       +\frac{\alpha}{4n}\sum_{i=1}^n\delta_{X_i},
 \qquad \nu(\R)=1-\frac\alpha4.
\]
Since $\nu \ge \widetilde G/2$ pointwise, we have $p_\nu(X_i)\ge p_{\widetilde G}(X_i)/2$. We claim that a stronger bound $p_\nu(X_i)\ge p_{\widetilde G}(X_i)$ holds if $\dist(X_i,S)\le s_n$. In fact, 
\[
 p_\nu(X_i) - p_{\widetilde G}(X_i) \ge \frac{\alpha \phi(0)}{4n} - \frac12\int_D\phi(X_i-\theta)\,d\widetilde G(\theta) 
 \ge \frac{\alpha \phi(0)}{4n} - \frac{\alpha\phi(0)}2e^{-s_n^2/2}
 =0. 
\]
For the probability measure $H=\nu/(1-\alpha/4)$, the definition of approximate MLE gives
\begin{align*}
 \varepsilon_n
 &\ge P_n\log p_H-P_n\log p_{\widetilde G}\\
 &\ge-(\log2)P_n(\dist(X,S)>s_n)-\log(1-\alpha/4)\\
 &\ge-(\log2)P_n(\dist(X,S)>s_n)+\alpha/4.
\end{align*}
Consequently,
\begin{equation}
 \alpha = \widetilde G(\dist(\theta,S)>2s_n)
 \le4\varepsilon_n+4 P_n(\dist(X,S)>s_n).
 \label{eq:global-gaussian-mixing-tail}
\end{equation}
Convolving \eqref{eq:global-gaussian-mixing-tail} with the Gaussian kernel gives
\begin{equation}
 \int_{\{x:\dist(x,S)>3s_n\}}p_{\widetilde G}(x)\,dx
 \le4\varepsilon_n+4P_n(\dist(X,S)>s_n)+\frac1n.
 \label{eq:global-gaussian-fitted-tail}
\end{equation}

The representation $X=\theta+Z$, with $\theta\sim G^\star$ independent of $Z$, gives $P(\dist(X,S)>s_n)\le G^\star(S^c)+1/n$. Let
\[
 J=S+[-c_0\sqrt{\log n},c_0\sqrt{\log n}]
\]
with $c_0=6$. Since $3s_n\le c_0\sqrt{\log n}$ for $n\ge2$, taking expectations in \eqref{eq:global-gaussian-fitted-tail} and using the same Gaussian tail bound for $p_{G^\star}$ yields
\[
 \E_{G^\star}\int_{J^c}p_{\widetilde G}(x)\,dx
 \le C\left(\varepsilon_n+G^\star(S^c)+\frac1n\right),
 \qquad
 \int_{J^c}p_{G^\star}(x)\,dx\le G^\star(S^c)+\frac1n.
\]
This gives the tail control
\begin{align}\label{eq:contribution-tail}
\E_{G^\star} \int_{J^c} \pth{\sqrt{p_{\widetilde G}(x)} - \sqrt{p_{G^\star}(x)}}^2\,dx &\le \E_{G^\star}\int_{J^c}p_{\widetilde G}(x)\,dx + \int_{J^c}p_{G^\star}(x)\,dx \nonumber \\
&\le C\left(\varepsilon_n+G^\star(S^c)+\frac1n\right). 
\end{align}

For the contribution on the compact set $J$, note that $J$ is a finite union of disjoint closed intervals, each of length at least $2c_0\sqrt{\log n}\ge1$. Covering each component by intervals of length at most one therefore gives a cover of $J$ with at most $2|J|$ intervals. Summing \eqref{eq:global-gaussian-local-mean} on this cover gives
\begin{align}\label{eq:contribution-support}
\E_{G^\star} \int_{J} \pth{\sqrt{p_{\widetilde G}(x)} - \sqrt{p_{G^\star}(x)}}^2\,dx \le C|J|r_n = C|J|\pth{\frac{\log^5 n}{n}+\varepsilon_n}
\end{align}
Combining \eqref{eq:contribution-tail} and \eqref{eq:contribution-support} proves the corollary. 

\subsection{Proof of \texorpdfstring{\prettyref{lem:score-entropy}}{Lemma \getrefnumber{lem:score-entropy}}}
\label{app:proof-score-entropy}

We first show that thanks to the cutoff function $w$, the $L_\infty(\R)$ norm used in the covering can be replaced by $L_\infty(J)$ on a bounded interval $J$ with length $\mathrm{polylog}(1/\rho)$. To see it, let $x_0$ be the center of $w$, and 
\begin{equation}
 J:=[x_0-5R\log(1/\rho),x_0+5R\log(1/\rho)].
 \label{eq:J-window}
\end{equation}
By \eqref{eq:h-cutoff-bound}, $|v_{H,w}(x)|\le Cw(x)$, so that for every $H\in \cP(\R)$ and $x\notin J$, 
\begin{align*}
|\psi_{H,\rho}(x;v_w)| = \left| \frac{v_{H,w}(x)}{p_H(x) + v_{H,w}(x)/2+\rho}\right| \le \frac{|v_{H,w}(x)|}{\rho} \le \frac{C}{\rho}w(x) \le CC_{\rm w}\rho^4, 
\end{align*}
using the tail bound \eqref{eq:w-tail}. This is at most $\rho/2$ for sufficiently small $\rho$, and thus it suffices to cover the criterion functions on $J$ to accuracy $\rho$.

Next we construct a cover of $\Psi$ on $J$ by covering $p_H$ and $\K(wH)$ on $J$ separately. For both covers, we apply the moment-matching construction in the proof of Proposition~3 of Jiang and Zhang \cite[(A.7)--(A.9)]{JiangZhang2009}:   For every probability measure $\nu$, there is a discrete probability measure $\nu^\circ$, supported on $J^\circ = [x_0-5R\log(1/\rho)-T,x_0+5R\log(1/\rho)+T]$, such that
\begin{equation}
 \#\supp(\nu^\circ)\le N_*\le C(1+R\log(1/\rho)/T)T^2\le C\log^4(1/\rho),
 \qquad
 \norm{\K\nu-\K\nu^\circ}_{L_\infty(J)}\le C\eta.
 \label{eq:moment-matching-approx}
\end{equation}
Here we take $\eta=\rho^4$ and
\[
 T=\sqrt{\log\{1/(2\pi\eta^2)\}}\asymp\sqrt{\log(1/\rho)}, 
\]
and $N_*$ is a common upper bound on the support size. By a simple scaling, it is clear that the same approximation holds when both $\nu$ and $\nu^\circ$ are subprobability measures. 

We apply \eqref{eq:moment-matching-approx} separately to $H$ and $wH$, round each atom location to a grid of mesh $\eta$ in the interval $J^\circ$, and round each mass down to a multiple of $\eta/N_*$. The same proof of Proposition 3 of Jiang and Zhang \cite{JiangZhang2009} shows that the above rounding adds at most $C\eta$ to the approximation errors. In this way, we have arrived at two finite sets $\mathcal N_1, \mathcal N_2$ of subprobability measures such that for every $H\in \cP(\R)$, 
\begin{equation}
 \min_{H_1\in \mathcal N_1}\norm{p_H-p_{H_1}}_{L_\infty(J)}
 +\min_{H_2\in \mathcal N_2} \norm{\K(wH)-\K H_2}_{L_\infty(J)}
 \le C\eta.
 \label{eq:qb-net}
\end{equation}
In addition, the cardinalities of $\mathcal N_1$ and $\mathcal N_2$ satisfy
\begin{equation}
 \log|\mathcal N_1| + \log|\mathcal N_2|\le C N_*\log\left(\frac{|J^\circ|}{\eta}\right) + C N_*\log\left(\frac{N_*}{\eta}\right)
 \le C\log^5(1/\rho).
 \label{eq:moment-cover-count}
\end{equation}
 
Next we assign each $H\in \cP(\R)$ one such pair of approximations $(H_1,H_2)\in \mathcal N_1\times \mathcal N_2$ satisfying \eqref{eq:qb-net}. For the function
\begin{equation*}
\psi_{(H_1,H_2),\rho}(\cdot; v_w) := \frac{\K(wG^\star) - \K H_2}{p_{H_1} + (\K(wG^\star) - \K H_2)/2 + \rho }, 
\end{equation*}
we claim that
\begin{align}
 \norm{\psi_{H,\rho}(\cdot;v_w)-\psi_{(H_1,H_2),\rho}(\cdot;v_w)}_{L_\infty(J)}
 &\le\frac C\rho\left\{
 \norm{p_H-p_{H_1}}_{L_\infty(J)}
 +\norm{\K(wH)-\K H_2}_{L_\infty(J)}\right\} \nonumber \\
 &\le C\eta/\rho=C\rho^3\le\rho/2 \label{eq:discretization}
\end{align}
for sufficiently small $\rho$. In fact, write $v=v_{H,w}$, $v^\circ=\K(wG^\star)-\K H_2$, $d=p_H+v/2+\rho$, and $d^\circ=p_{H_1}+v^\circ/2+\rho$. Since $\|d^\circ-d\|_{L_\infty(J)}\le C\eta$ by \eqref{eq:qb-net}, we have $d^\circ\ge d-C\eta\ge\rho-C\rho^4\ge\rho/2$ on $J$ for all sufficiently small $\rho$. Using $|v|\le 2d$ from \eqref{eq:midpoint-lower}, we obtain
\begin{align*}
\left|\frac{v}{d}-\frac{v^\circ}{d^\circ}\right|=\frac{1}{d^\circ}\left|v-v^\circ+\frac{v}{d}(d^\circ-d)\right| &\le\frac{2}{\rho}\bigl(|v-v^\circ|+2|d^\circ-d|\bigr)\\
&\le\frac{4}{\rho}\bigl(|p_H-p_{H_1}|+|\K(wH)-\K H_2|\bigr)
\end{align*}
pointwise on $J$, which is the only non-trivial step of \eqref{eq:discretization}.

By \eqref{eq:discretization}, the finite set of functions $\{\psi_{(H_1,H_2),\rho}(\cdot; v_w): H_1\in \mathcal N_1, H_2\in \mathcal N_2\}$ is an improper $(\rho/2)$-cover of $\Psi$ under $L_\infty(J)$, with log cardinality at most $C\log^5(1/\rho)$ by \eqref{eq:moment-cover-count}. Since $L_\infty(J)$ satisfies the triangle inequality, every improper $(\rho/2)$-cover gives rise to a proper $\rho$-cover $\{\psi_{H^\circ,\rho}: H^\circ\in \mathcal N\}$ with at most the same cardinality. By the tail bounds at the start of the proof, the same finite set $\{\psi_{H^\circ,\rho}: H^\circ\in \mathcal N\}$ is a $\rho$-cover of $\Psi$ under $L_\infty(\R)$, as claimed. 

\section{Deferred proofs for Poisson mixtures}
\label{app:poisson}

We will repeatedly use Okamoto's inequality \cite[Eqs.~(15.21)--(15.22)]{PW-it}: for every $\theta\ge0$ and $t\ge0$,
\begin{equation}
 \Pp_{X\sim\Poi(\theta)}\bigl(|\sqrt X-\sqrt\theta|\ge t\bigr)
 \le2e^{-t^2}.
 \label{eq:poi-okamoto}
\end{equation}

\subsection{Proof of \texorpdfstring{\prettyref{cor:global-poisson}}{Corollary \getrefnumber{cor:global-poisson}}}
\label{app:proof-global-poisson}

The proof is similar to that of \prettyref{cor:global-gaussian}. Let $\widetilde G$ be any measurable choice from $\mathcal M_n(\varepsilon_n)$, and put
\[
 s_n=\sqrt{\log(2n)},\qquad
 r_n=\frac{\log^5 n}{n}+\varepsilon_n.
\]
Integrating the tail bound in \prettyref{thm:local-poisson} yields
\begin{equation}
 \E_{G^\star}H^2(p_{\widetilde G},p_{G^\star};[u,v])\le Cr_n
 \qquad\text{whenever }0\le u\le v,\quad\sqrt v-\sqrt u\le1.
 \label{eq:global-poisson-local-mean}
\end{equation}

Fix a nonempty compact set $S\subseteq\R_+$, and set
\[
 D=\{\theta\ge0:\dist(\sqrt\theta,\sqrt S)>2s_n\},\qquad
 \alpha=\widetilde G(D).
\]
We form the nonnegative measure
\[
 \nu=\left(1-\frac12 1_D\right)\widetilde G
       +\frac{\alpha}{4n}\sum_{i=1}^n\delta_{X_i},
 \qquad \nu(\R_+)=1-\frac\alpha4.
\]
Since $\nu\ge\widetilde G/2$, we have $p_\nu(X_i)\ge p_{\widetilde G}(X_i)/2$.  We claim that the stronger bound $p_\nu(X_i)\ge p_{\widetilde G}(X_i)$ holds if $\dist(\sqrt{X_i},\sqrt S)\le s_n$.  In fact, for such an observation and every $\theta\in D$, we have $|\sqrt{X_i}-\sqrt\theta|>s_n$.  By \eqref{eq:poi-kernel-tail} and $m_{X_i}=\Poi(X_i;X_i)$,
\begin{align*}
 p_\nu(X_i)-p_{\widetilde G}(X_i)
 \ge\frac{\alpha m_{X_i}}{4n}
      -\frac12\int_D\Poi(X_i;\theta)\,d\widetilde G(\theta)\ge\frac{\alpha m_{X_i}}{4n}
      -\frac{\alpha m_{X_i}}2e^{-s_n^2}=0.
\end{align*}
Using the same argument of \prettyref{cor:global-gaussian}, we obtain
\begin{equation}
 \alpha=\widetilde G(\dist(\sqrt\theta,\sqrt S)>2s_n)
 \le4\varepsilon_n+4P_n(\dist(\sqrt X,\sqrt S)>s_n).
 \label{eq:global-poisson-mixing-tail}
\end{equation}
By \eqref{eq:poi-okamoto} with $t=s_n$,
\[
 \Pp_{X\sim\Poi(\theta)}(|\sqrt X-\sqrt\theta|>s_n)
 \le2e^{-s_n^2}=\frac1n,\qquad \theta\ge0.
\]
Convolving \eqref{eq:global-poisson-mixing-tail} with the Poisson kernel and using \eqref{eq:poi-okamoto} gives
\begin{equation}
 \sum_{\substack{x\in\mathbb N:\,\dist(\sqrt x,\sqrt S)>3s_n}}p_{\widetilde G}(x)
 \le4\varepsilon_n+4P_n(\dist(\sqrt X,\sqrt S)>s_n)+\frac1n.
 \label{eq:global-poisson-fitted-tail}
\end{equation}

Integrating \eqref{eq:poi-okamoto} against $G^\star$ gives $P(\dist(\sqrt X,\sqrt S)>s_n)\le G^\star(S^c)+1/n$.  Let
\[
 B=\sqrt S+[-c_0\sqrt{\log n},c_0\sqrt{\log n}],\qquad
 J=\{x\ge0:\sqrt x\in B\},
\]
with $c_0=6$.  Since $3s_n\le c_0\sqrt{\log n}$ for $n\ge2$, taking expectations in \eqref{eq:global-poisson-fitted-tail} and applying \eqref{eq:poi-okamoto} to $p_{G^\star}$ yields
\[
\begin{aligned}
 \E_{G^\star}\sum_{x\in J^c\cap\mathbb N}p_{\widetilde G}(x)
 \le C\left(\varepsilon_n+G^\star(S^c)+\frac1n\right), \qquad 
 \sum_{x\in J^c\cap\mathbb N}p_{G^\star}(x)
 \le G^\star(S^c)+\frac1n.
\end{aligned}
\]
This gives the tail control
\begin{align}
 \E_{G^\star}\sum_{x\in J^c\cap\mathbb N}
 \left(\sqrt{p_{\widetilde G}(x)}-\sqrt{p_{G^\star}(x)}\right)^2
 &\le\E_{G^\star}\sum_{x\in J^c\cap\mathbb N}p_{\widetilde G}(x)
     +\sum_{x\in J^c\cap\mathbb N}p_{G^\star}(x)\notag\\
 &\le C\left(\varepsilon_n+G^\star(S^c)+\frac1n\right).
 \label{eq:poi-contribution-tail}
\end{align}

For the contribution on the compact set $J$, summing \eqref{eq:global-poisson-local-mean} on a cover gives
\begin{equation}
 \E_{G^\star}\sum_{x\in J\cap\mathbb N}
 \left(\sqrt{p_{\widetilde G}(x)}-\sqrt{p_{G^\star}(x)}\right)^2
 \le C|B|r_n
 =C|B|\left(\frac{\log^5 n}{n}+\varepsilon_n\right).
 \label{eq:poi-contribution-support}
\end{equation}
Combining \eqref{eq:poi-contribution-tail} and \eqref{eq:poi-contribution-support} proves the desired bound for every compact set $S\subseteq \R_+$, and taking the infimum proves the corollary.

\subsection{Proof of \texorpdfstring{\prettyref{thm:poisson-LB}}{Theorem \getrefnumber{thm:poisson-LB}}}
\label{app:proof-poisson-LB}

The proof applies \prettyref{lem:assouad-blocks} to Poisson mixtures. We begin with a lemma that establishes the lower bound side of Okamoto's inequality \eqref{eq:poi-okamoto}. 

\begin{lemma}
\label{lem:poi-anticoncentration}
There is an absolute constant $c>0$ such that $\Pp(|\sqrt X-\sqrt\theta|\le1/2)\ge c$ for every $\theta\ge0$ and $X\sim\Poi(\theta)$.
\end{lemma}

\begin{proof}
If $\theta\le1/4$, the event contains $\{X=0\}$, which has probability $e^{-\theta}\ge e^{-1/4}$.  If $1/4<\theta<1$, it contains $\{X=1\}$, which has probability $\theta e^{-\theta}\ge e^{-1}/4$.  Let $\theta\ge1$.  Since $|\sqrt x-\sqrt\theta|\le|x-\theta|/\sqrt\theta$, the event contains every integer $x$ with $|x-\theta|\le\sqrt\theta/2$, and there are at least $\sqrt\theta/2$ of them.  For each such $x$, \eqref{eq:poi-kernel-tail} gives
\begin{align*}
\Poi(x;\theta) = m_x e^{x-\theta-x\log(x/\theta)} \ge m_x e^{-(x-\theta)^2/\theta} \ge m_x e^{-1/4} \ge c\theta^{-1/2}, 
\end{align*}
and summing over $\Omega(\sqrt{\theta})$ choices of $x$ in the set proves the lemma.
\end{proof}

\begin{proof}[Proof of \prettyref{thm:poisson-LB}]
Let $c$ be the constant of \prettyref{lem:poi-anticoncentration}, and fix an absolute constant $T\ge1$ with $2e^{-(T-1/2)^2}\le c/2$.  Let $I=[a,b]$, $s=\sqrt b-\sqrt a\ge1$ and $N=\min\{\lfloor(s+T)/(T+1)\rfloor,n\}$.  For $k\le N$, choose $s_k=\sqrt a+(T+1)(k-1)$ and $U_k=[s_k^2,(s_k+1)^2]$, with $\theta_k=(s_k+\tfrac12)^2$ and $\theta_k'=(s_k+\tfrac12+T)^2$.  It is easy to verify that $U_1,\dots,U_N$ are disjoint subintervals of $I$, with $N\ge c'\min\{s,n\}$ for some absolute constant $c'>0$.

A count $x$ lies in $U_k$ exactly when $|\sqrt x-\sqrt{\theta_k}|\le1/2$, and then $\sqrt{\theta_k'}-\sqrt x\ge T-1/2$.  Hence \prettyref{lem:poi-anticoncentration} and Okamoto's inequality \eqref{eq:poi-okamoto} give
\[
 \sum_{x\in U_k\cap\mathbb N}|p_{\theta_k}(x)-p_{\theta_k'}(x)|
 \ge\Pp_{\theta_k}(X\in U_k)-\Pp_{\theta_k'}(X\in U_k)
 \ge c-2e^{-(T-1/2)^2}\ge\frac c2,
\]
which is the first condition in \eqref{eq:assouad-conditions} with $\gamma=c/2$.  For the second condition, if $\sqrt\theta$ is at distance $t$ from $[s_k,s_k+1]$, Okamoto's inequality gives $\Pp_\theta(X\in U_k)\le2e^{-t^2}$.  Consecutive points in the list $\sqrt{\theta_1},\sqrt{\theta_1'},\dots,\sqrt{\theta_N},\sqrt{\theta_N'}$ are at least one apart.  Hence at most $3$ of them are at distance less than one from $[s_k,s_k+1]$, and at most $2$ of them are at distance in $[m,m+1)$ for each integer $m\ge1$.  Therefore
\[
 \sum_{l=1}^N\sum_{x\in U_k\cap\mathbb N}\{p_{\theta_l}(x)+p_{\theta_l'}(x)\}
 \le3+4\sum_{m\ge1}e^{-m^2}=:\Gamma<\infty.
\]
Now \prettyref{lem:assouad-blocks}, applied to the Poisson family $p_\theta(x)=\Poi(x;\theta)$, gives a minimax lower bound of order $\Omega(N/n)=\Omega(\min\{(\sqrt b-\sqrt a)/n,1\})$.
\end{proof}

\subsection{Proof of \texorpdfstring{\prettyref{lem:poi-cutoff}}{Lemma \getrefnumber{lem:poi-cutoff}}}
\label{app:poi-cutoff}

We verify the conditions of \prettyref{defn:admissible-poisson}.
Clearly $0<w\le w(x_0)=1$.  As a function of $t=\sqrt\theta$, the function $V$ has derivative $R^{-1}(1+\rho^{-12}e^{-t/R})^{-1}$, which lies in $(0,1/R)$.  Since $|\tanh|\le1$, the function $\log\operatorname{sech}$ is $1$-Lipschitz, and this proves \eqref{eq:poi-w-slow}.  If $\theta\le4R^2$, then $0\le V(\theta)\le\rho^{12}e^2\le\rho^{10}$.  So $|\log w(\theta)-\log w(\theta')|\le\rho^{10}$ for $\theta,\theta'\in[0,4R^2]$, and \eqref{eq:poi-w-flat} follows from $e^{\rho^{10}}-1\le2\rho^{10}\le\rho^7$.

To verify \eqref{eq:poi-w-analytic}, let $c\ge R^2$ and $|z|<R/4$.  Along $\theta=ce^{2z/\sqrt c}$, the inequality $|e^u-1|\le|u|e^{|u|}$ with $|u|<1/4$ shows that $|\sqrt{\theta}-\sqrt{c}|\le R/3$.  The function $\xi\mapsto\log(1+e^\xi)$ is holomorphic on the strip $|\Ima\xi|<\pi/2$, with derivative $(1+e^{-\xi})^{-1}$ of modulus less than one.  Hence $\chi(z)=V(ce^{2z/\sqrt c})-V(c)$ is holomorphic on $|z|<R/4$, on which $|\chi|<1/3$.  Write $\tau=V(c)-V(x_0)\in\R$, so that
\[
 S_c(z)=\frac{\cosh\tau}{\cosh(\tau+\chi)}=\frac1{\cosh\chi+\tanh(\tau)\sinh\chi}.
\]
Since $|\tanh\tau|\le1$, the denominator differs from one by at most $\cosh|\chi|-1+\sinh|\chi|=e^{|\chi|}-1<\frac12$.  Therefore $S_c$ is holomorphic with $|S_c|<2$ on the disk $|z|<R/4$, and Cauchy's estimate gives the coefficient bound $|\beta_{c,r}|\le2(4/R)^r$. 

It remains to give explicit constants in the tail bounds \eqref{eq:poi-w-sum}--\eqref{eq:poi-w-window}. Since
\begin{align*}
\frac{\sqrt{x}}{R} - V(x) = \log \frac{e^{\sqrt{x}/R}}{1+\rho^{12}e^{\sqrt{x}/R}}\in [-\log(1+\rho^{12}), 12\log(1/\rho)] \subseteq [-e^{-12}, 12\log(1/\rho)], 
\end{align*}
for $x\ge 0$, we have
\begin{equation}
 |\sqrt{x}-\sqrt{x_0}|\le R\{|V(x)-V(x_0)|+12\log(1/\rho)+e^{-12}\}.
 \label{eq:poi-cutoff-coordinate}
\end{equation}
For $0<r<1$, the inequality $\operatorname{sech}u\le2e^{-|u|}$ shows that $w(x)>r$ implies $|V(x)-V(x_0)|<\log(2/r)$.  
Choosing $r=\rho^4$ gives the bound
\begin{align*}
 |\sqrt x-\sqrt{x_0}|
 &<R\{\log(2/\rho^4)+12\log(1/\rho)+e^{-12}\}\\
 &\le(16+\log 2+e^{-12})R\log(1/\rho)
 <17R\log(1/\rho)
\end{align*}
whenever $w(x)>\rho^4$, establishing \eqref{eq:poi-w-window}. As for \eqref{eq:poi-w-sum}, the range of $\sqrt x/R-V(x)$ displayed above places $\{x:w(x)>r\}$ in a $\sqrt x$-interval of length at most $R\{2\log(2/r)+12\log(1/\rho)+e^{-12}\}$, and \eqref{eq:poi-counting} gives
\[
 \sum_{x\in \mathbb N:\,w(x)>r}m_x
 \le1+R\{2\log(2/r)+12\log(1/\rho)+e^{-12}\}.
\]
Integrating over $r\in(0,1)$ yields
\begin{align*}
 \sum_{x\in \mathbb N} m_xw(x)
 &\le1+R\{2+2\log2+12\log(1/\rho)+e^{-12}\}\\
 &\le(15+2\log2+e^{-12})R\log(1/\rho)<17R\log(1/\rho),
\end{align*}
where we used $R\ge1$ and $\log(1/\rho)\ge1$. This establishes admissibility with $(C_{\rm w},r_0)=(17,\frac14)$.

\subsection{Proof of \texorpdfstring{\prettyref{prop:poi-commutator}}{Proposition \getrefnumber{prop:poi-commutator}}}
\label{app:proof-poi-commutator}

Throughout this subsection, let $w,\mu,\nu$ satisfy the assumptions of \prettyref{prop:poi-commutator}, and write $L=\log(1/\rho)$, $\lambda=L^{-1/2}$ and $R=A_0L^{5/2}$ with $A_0\ge1$.  We also set
\[
 e=\K(w\mu)-w\K\mu,\qquad d(x)=\K\nu(x)+\rho m_x.
\]

\subsubsection{Preliminaries}
\label{app:poi-preliminaries}

We first give the counterpart of \prettyref{lem:floor-score}: the denominator $\K\nu(x)+\rho m_x$ varies slowly in the coordinate $\sqrt x$.

\begin{lemma}
\label{lem:poi-floor-score}
Let $\nu$ be a finite nonnegative measure on $\R_+$ with $\nu(\R_+)\le3/2$, let $\rho\in(0,e^{-1}]$, and put $L=\log(1/\rho)$.  There is a universal constant $C>0$ such that, for all integers $x,y\ge CL$,
\begin{equation}
 \left|\log\frac{\K\nu(y)+\rho m_y}{\K\nu(x)+\rho m_x}\right|
 \le C\sqrt L\,|\sqrt y-\sqrt x|.
 \label{eq:poi-floor-score}
\end{equation}
\end{lemma}

\begin{proof}
We use the exponential-moment argument of Shen and Wu \cite[proof of Lemma~13]{shen2022empirical}, and improve the dependence from $L$ to $\sqrt{L}$. For an integer $k\ge1$, introduce the probability measure
\[
 d\pi_k(\theta)=\frac{\Poi(k;\theta)\,d\nu(\theta)+\rho m_k\,d\delta_k(\theta)}{\K\nu(k)+\rho m_k},
\]
where $\delta_k$ is the point mass on $\{k\}$. The two regions in their argument correspond to
\[
 h_1(\theta)=\frac{(\theta-k)^2}{4k}\mathbf1_{\{\theta\le2k\}},\qquad
 h_2(\theta)=\frac{\theta-k}{16}\mathbf1_{\{\theta>2k\}}.
\]
Since $\Poi(k;\theta)/m_k=e^{k-\theta}(\theta/k)^k\le e^{-h_j(\theta)}$ for $j=1,2$ by elementary algebra, Jensen's inequality gives
\[
 \int h_j\,d\pi_k
 \le\log\int e^{h_j}\,d\pi_k
 \le\log\frac{(\nu(\R_+)+\rho)m_k}{\K\nu(k)+\rho m_k}
 \le\log(2/\rho)\le2L.
\]
By Cauchy--Schwarz on $\{\theta\le2k\}$,
\[
\begin{aligned}
 \frac{\int|\theta-k|\Poi(k;\theta)\,d\nu(\theta)}{\K\nu(k)+\rho m_k}
 &=\int|\theta-k|\,d\pi_k\\
 &\le\left(\int(\theta-k)^2\mathbf1_{\{\theta\le2k\}}\,d\pi_k\right)^{1/2}
   +\int(\theta-k)\mathbf1_{\{\theta>2k\}}\,d\pi_k\\
 &=2\sqrt{k\int h_1\,d\pi_k}+16\int h_2\,d\pi_k
 \le C(\sqrt{kL}+L).
\end{aligned}
\]
As a result, 
\begin{align}
 \left|\frac{\K\nu(k+1)+\rho m_{k+1}}{\K\nu(k)+\rho m_k}-1\right| &\le \frac{|\K\nu(k+1)-\K\nu(k)|}{\K\nu(k)+\rho m_k} + \frac{\rho(m_k-m_{k+1})}{\K\nu(k)+\rho m_k} \notag \\
 &\stepa{\le} \frac{\int|\frac{\theta}{k+1}-1|\Poi(k;\theta)\,d\nu(\theta)}{\K\nu(k)+\rho m_k} + \frac{m_k-m_{k+1}}{m_k} \notag \\
 &\stepb{\le}  \frac{1}{k+1}\frac{\int|\theta-k|\Poi(k;\theta)\,d\nu(\theta)}{\K\nu(k)+\rho m_k} + \frac{1}{k+1}\frac{\int \Poi(k;\theta)\,d\nu(\theta)}{\K\nu(k)+\rho m_k} + \frac{1}{2k} \notag \\
 &\le C_0\bpth{\sqrt{\frac Lk}+\frac Lk},
 \label{eq:poi-floor-relative-difference}
\end{align}
where (a) uses the recurrence $\Poi(k+1;\theta)=\frac{\theta}{k+1}\Poi(k;\theta)$, (b) uses $0\le1-m_{k+1}/m_k\le1/(2k)$. When $k\ge CL$ for a large enough constant $C$, the final bound in \eqref{eq:poi-floor-relative-difference} is at most $1/2$, so that
\[
 \left|\log\frac{\K\nu(k+1)+\rho m_{k+1}}{\K\nu(k)+\rho m_k}\right|
 \le C\sqrt{\frac Lk}. 
\]
For $y>x\ge CL$, telescoping now gives
\[
 \left|\log\frac{\K\nu(y)+\rho m_y}{\K\nu(x)+\rho m_x}\right|
 \le C\sqrt L\sum_{k=x}^{y-1}k^{-1/2}
 \le C\sqrt L(\sqrt y-\sqrt x),
\]
which proves \eqref{eq:poi-floor-score}.
\end{proof}

To state the counterpart of \prettyref{lem:short-block-Markov}, let $c\ge R^2$, and 
\begin{equation}\label{eq:B_c}
 B_c:=\bigl\{x\in\mathbb N:\,-\lambda/8\le\sqrt x-\sqrt c<\lambda/8\bigr\}. 
\end{equation}
For each $x\in B_c$, we will write $u_x := 2(x-c)/\sqrt{c}$. Since $\sqrt{c}\ge R\ge \lambda$, we have $|u_x|\le \lambda$ for all $x\in B_c$. The following lemma is a discrete version of the Markov's inequality for polynomials. 

\begin{lemma}
\label{lem:poi-discrete-markov}
Fix $K\ge1$, let $\rho\in(0,e^{-1}]$, and $k=\lceil K\log(1/\rho)\rceil$.  If $A_0$ is sufficiently large depending only on $K$, then, for every block $B_c$ in \eqref{eq:B_c} and every polynomial $Q$ of degree at most $k$,
\begin{equation}
 \sum_{x\in B_c}|Q^{(r)}(u_x)|^2
 \le C\left(\frac{Ck^2}{\lambda}\right)^{2r}\sum_{x\in B_c}|Q(u_x)|^2,
 \qquad 0\le r\le k,
 \label{eq:poi-discrete-markov}
\end{equation}
where $C$ is an absolute constant. 
\end{lemma}

\begin{proof}
Our proof controls the discrete sum on both sides by the corresponding Riemann integral. Let $h=2/\sqrt c$ be the uniform spacing of the points $\{u_x: x\in B_c\}$, and $J_c$ be the union of the intervals of length $h$ centered at these points. Since $h\le 2/R \le \lambda$ for a large enough $A_0>0$, $J_c$ is an interval of length $\asymp \lambda$, and
\[
 \Bigl|h\sum_{x\in B_c}|Q(u_x)|^2-\int_{J_c}Q^2\Bigr|
 \stepa{\le} h\int_{J_c}|(Q^2)'|
 \stepb{\le} 2h\norm Q_{L_2(J_c)}\norm{Q'}_{L_2(J_c)}
 \stepc{\le} \frac{Chk^2}{\lambda}\norm Q_{L_2(J_c)}^2.
\]
Here (a) applies the fundamental theorem of calculus to $Q^2$ in each subinterval and uses the triangle inequality, (b) follows from Cauchy--Schwarz, and (c) is the Markov's inequality for polynomials (cf. \prettyref{lem:short-block-Markov} with $r=1$). Since $h=2/\sqrt{c}\le 2/R=2/(A_0\log^{5/2}(1/\rho))$, a large enough $A_0>0$ makes $Chk^2/\lambda \le 1/2$, and therefore
\begin{align*}
\frac{1}{2h}\int_{J_c} Q^2\le \sum_{x\in B_c}|Q(u_x)|^2 \le \frac{3}{2h}\int_{J_c} Q^2. 
\end{align*}
The same result also holds for $Q^{(r)}$ in place of $Q$. As a result, \eqref{eq:poi-discrete-markov} follows from the usual Markov's inequality in \prettyref{lem:short-block-Markov}. 
\end{proof}

\subsubsection{Local polynomial approximation}
\label{app:proof-poi-poly}

As in \prettyref{app:proof-poly-approx}, a main step in the proof of \prettyref{prop:poi-commutator} is a polynomial approximation result for $\K\mu$ and $\K(w\mu)$, now on a short block of counts.

Let $\mu$ be a finite signed measure on $\R_+$ with $\|\mu\|_{\rm TV}\le2$. For $c\ge R^2$, let 
\begin{equation}\label{eq:u-z}
u=\frac{2(x-c)}{\sqrt c}, \qquad z=\frac{\sqrt c}{2}\log(\theta/c)
\end{equation}
be the reparametrizations in the $x$-space and $\theta$-space. In this case, 
\begin{equation}
 \Poi(x;\theta)=\Poi(x;c)e^{uz-\Phi_c(z)},\qquad \text{with }
 \Phi_c(z)=c\left(e^{2z/\sqrt c}-1-\frac{2z}{\sqrt c}\right).
 \label{eq:poi-factorization}
\end{equation}
Therefore, for every integer $x\ge1$, the counterpart of \eqref{eq:kernel-factor} is
\begin{equation}
 \K\mu(x)=\Poi(x;c)F_c(u),\qquad\K(w\mu)(x)=w(c)\Poi(x;c)H_c(u),
 \label{eq:poi-kernel-factor}
\end{equation}
where
\begin{equation}
 F_c(u)=\int e^{uz-\Phi_c(z)}\,d\mu(\theta),\qquad
 H_c(u)=\int S_c(z)e^{uz-\Phi_c(z)}\,d\mu(\theta).
 \label{eq:poi-transforms}
\end{equation}
 As in \prettyref{app:proof-poly-approx}, we write $S_c(D)P=\sum_{r=0}^{\deg P}\beta_{c,r}P^{(r)}$ for a polynomial $P$, with the coefficients $\beta_{c,r}$ of \eqref{eq:poi-w-analytic}.  The following lemma is the counterpart of \prettyref{lem:poly-approx}.

\begin{lemma}
\label{lem:poi-poly}
Fix $C_{\rm w}\ge2$ and $r_0\in(0,1)$.  There are constants $C,\rho_0>0$, depending only on $C_{\rm w},r_0$, such that the following holds for every $\rho\in(0,\rho_0)$ and $A_0\ge1$.  Let $w$ be an admissible cutoff function in \prettyref{defn:admissible-poisson} with parameters $(C_{\rm w},r_0)$, center $x_0\ge0$ and scale $R=A_0\log^{5/2}(1/\rho)$, let $\mu$ be a finite signed measure on $\R_+$ with $\|\mu\|_{\rm TV}\le2$, and take $k=\lceil C\log(1/\rho)\rceil$.  For every $c\ge R^2$, there is a polynomial $P_{c,k}$ of degree at most $k$ such that
\begin{align*}
 \norm{F_c-P_{c,k}}_{L_\infty([-1,1])}&\le\rho^{10},\\
 \norm{H_c-S_c(D)P_{c,k}}_{L_\infty([-1,1])}&\le\rho^{10}.
\end{align*}
\end{lemma}

\begin{proof}
We first collect two bounds on $e^{-\Phi_c(z)}$, for $\Phi_c$ defined in \eqref{eq:poi-factorization}.  First, the inequality $e^t-1-t\ge c_1\min\{t^2,|t|\}$ gives $\Phi_c(z)\ge c_1\min\{z^2,\sqrt c\,|z|\}$.  As $\sqrt c\ge R$, it follows that
\begin{equation}
 e^{-\Phi_c(z)}\le
 \begin{cases}
 e^{-c_1z^2} & \text{if } |z|\le r_0R/2,\\
 e^{-c_1r_0R|z|/2} & \text{if } |z|>r_0R/2.
 \end{cases}
 \label{eq:poi-transform-tails}
\end{equation}
Second, by the relationship between $z$ and $\theta$ in \eqref{eq:u-z}, we have $S_c(z)=w(\theta)/w(c)$ and $\Phi_c(z)=\theta-c+c\log(c/\theta)$. Consequently,
\begin{align*}
\log S_c(z) = \log \frac{w(\theta)}{w(c)} \stepa{\le} \frac{|\sqrt{\theta}-\sqrt{c}|}{R} \stepb{\le} \frac{|\sqrt{\theta}-\sqrt{c}|^2}{2} + \frac{1}{2R^2} \stepc{\le} \frac{\Phi_c(z)+1}{2}, 
\end{align*}
where (a) follows from \eqref{eq:poi-w-slow}, (b) is the AM-GM inequality, and (c) uses \eqref{eq:poi-kernel-tail} and $R\ge 1$. As a result, this shows that
\begin{equation}
 S_c(z)e^{-\Phi_c(z)} 
 \le Ce^{-\Phi_c(z)/2},\qquad z\in\R.
 \label{eq:poi-S-envelope}
\end{equation}

As in the proof of \prettyref{lem:poly-approx}, let $P=P_{c,k}$ be the Taylor polynomial of $F_c$ of degree $k$ at $u=0$. In this case, 
\begin{equation}
\begin{aligned}
 F_c(u)-P(u)&=\int\Bigl\{e^{uz}-\sum_{j\le k}\frac{(uz)^j}{j!}\Bigr\}e^{-\Phi_c(z)}\,d\mu(\theta),\\
 H_c(u)-S_c(D)P(u)&=\int\Bigl\{S_c(z)e^{uz}-\sum_{j+r\le k}\frac{(uz)^j}{j!}\beta_{c,r}z^r\Bigr\}e^{-\Phi_c(z)}\,d\mu(\theta).
\end{aligned}
 \label{eq:poi-truncated-product}
\end{equation}
Since $\|\mu\|_{\rm TV}\le2$, it suffices to show that both integrands are at most $\rho^{10}/4$ in absolute value for $|u|\le1$.  As in the proof of \prettyref{lem:poly-approx}, we split at $|z|=r_0R/2$.

For $|z|\le r_0R/2$, let $q=\lceil k/2\rceil$.  The coefficient bound \eqref{eq:poi-w-analytic} gives $|\beta_{c,r}z^r|\le C_{\rm w}2^{-r}$, so $S_c(z)e^{uz}$ is the sum of the absolutely convergent double series $\sum_{j,r}(uz)^j\beta_{c,r}z^r/j!$.  Every term with $j+r>k$ has $j\ge q$ or $r\ge q$, and since $|u|\le1$,
\[
 \Bigl|S_c(z)e^{uz}-\sum_{j+r\le k}\frac{(uz)^j}{j!}\beta_{c,r}z^r\Bigr|
 \le2C_{\rm w}\sum_{j\ge q}\frac{|z|^j}{j!}+2C_{\rm w}e^{|z|}\Bigl(\frac{|z|}{r_0R}\Bigr)^q
 \le2C_{\rm w}e^{|z|}\Bigl\{\frac{|z|^q}{q!}+\Bigl(\frac{|z|}{r_0R}\Bigr)^q\Bigr\}.
\]
Here the first inequality uses $\sum_{r\ge0}|\beta_{c,r}z^r|\le2C_{\rm w}$ and $\sum_{r\ge q}|\beta_{c,r}z^r|\le2C_{\rm w}(|z|/(r_0R))^q$, and the second uses $\sum_{j\ge q}t^j/j!\le e^tt^q/q!$ for $t\ge0$.  The first integrand in \eqref{eq:poi-truncated-product} satisfies the same bound.  By \eqref{eq:poi-transform-tails}, both integrands are therefore at most
\[
 2C_{\rm w}e^{|z|-c_1z^2}\Bigl\{\frac{|z|^q}{q!}+\Bigl(\frac{|z|}{r_0R}\Bigr)^q\Bigr\}
 \le C\Bigl(\frac q{c_1e}\Bigr)^{q/2}\Bigl\{\Bigl(\frac eq\Bigr)^q+\Bigl(\frac1{r_0R}\Bigr)^q\Bigr\}
 \le C\Bigl(\frac Cq\Bigr)^{q/2},
\]
using $e^{|z|-c_1z^2}\le Ce^{-c_1z^2/2}$, $\sup_{t\ge0}t^qe^{-c_1t^2/2}=\{q/(c_1e)\}^{q/2}$, $q!\ge(q/e)^q$, and $r_0R\ge q$ for sufficiently small $\rho$.  This is at most $\rho^{10}/4$ by our choice of $k$.

For $|z|>r_0R/2$, the first integrand in \eqref{eq:poi-truncated-product} is at most $2e^{|z|-\Phi_c(z)}$.  For the second, by the coefficient bound \eqref{eq:poi-w-analytic},
\[
 \sum_{j+r\le k}\frac{|uz|^j}{j!}|\beta_{c,r}z^r|
 \le C_{\rm w}e^{|z|}\sum_{r=0}^k\Bigl(\frac{|z|}{r_0R}\Bigr)^r
 \le C_{\rm w}e^{|z|}e^{k|z|/(r_0R)}
 \le C_{\rm w}e^{2|z|},
\]
where the last step uses $k\le r_0R$ for sufficiently small $\rho$.  By \eqref{eq:poi-S-envelope} and \eqref{eq:poi-transform-tails}, both integrands are at most
\[
 Ce^{2|z|-\Phi_c(z)/2}\le Ce^{2|z|-c_1r_0R|z|/4}\le Ce^{-r_0^2R^2/C}
\]
for sufficiently small $\rho$, and this is at most $\rho^{10}/4$ since $R^2\ge\log^5(1/\rho)$.
\end{proof}

\subsubsection{Proof of \texorpdfstring{\prettyref{prop:poi-commutator}}{Proposition \getrefnumber{prop:poi-commutator}}}
\label{app:complete-poi-commutator}

We treat the counts $x<R^2$ and $x\ge R^2$ separately. For $x<R^2$, we show that
\begin{align}\label{eq:e-bound-small-x}
|e(x)|\le 2C_{\rm w}\rho^7w(x)m_x. 
\end{align}
Since $e(x)=\int (w(\theta)-w(x)) \Poi(x;\theta)\,d\mu(\theta)$ and $\|\mu\|_{\rm TV}\le2$, it suffices to show $|w(\theta)-w(x)|\Poi(x;\theta)\le C_{\rm w}\rho^7w(x)m_x$ everywhere. For $\theta\le4R^2$, this follows from $|w(\theta)-w(x)|\le C_{\rm w}\rho^7 w(x)$ in \eqref{eq:poi-w-flat}, and $\Poi(x;\theta)\le m_x$. For $\theta>4R^2$, we have 
\begin{align*}
\frac{|w(\theta)-w(x)|\Poi(x;\theta)}{w(x)m_x} \stepa{\le} (S_x(z) + 1)e^{-\Phi_x(z)} \stepb{\le} Ce^{-\Phi_x(z)/2} \stepc{\le} Ce^{-R^2/2}, 
\end{align*}
which is at most $C_{\rm w}\rho^7$ for $R\ge \log^{5/2}(1/\rho)$ and all sufficiently small $\rho$. Here (a) uses \eqref{eq:poi-kernel-tail}  and the parametrization $z$ in \eqref{eq:u-z} (with $c=x$), (b) follows from \eqref{eq:poi-S-envelope}, and (c) uses $\Phi_x(z)\ge |\sqrt{\theta}-\sqrt{x}|^2 \ge R^2$ from \eqref{eq:poi-kernel-tail}. Therefore \eqref{eq:e-bound-small-x} holds, which together with $d(x)\ge \rho m_x$ and \eqref{eq:poi-w-sum} gives
\begin{equation}
 \sum_{x<R^2}\frac{e(x)^2}{w(x)d(x)}
 \le4C_{\rm w}^2\rho^{13}\sum_{x\ge0}m_xw(x)\le C\rho^{13}R\log(1/\rho)\le C\rho^{10}
 \label{eq:poi-small-counts}
\end{equation}
for $\rho$ small enough.

For the counts $x\ge R^2$, we apply \prettyref{lem:poi-poly} to the blocks $B_c$ in \eqref{eq:B_c}, with $\sqrt{c}\in R + \frac{\lambda}{8} + \frac{\lambda}{4}\mathbb N$. We will prove that, for any fixed $\kappa>0$, choosing $A_0$ sufficiently large gives
\begin{equation}
 \sum_{x\in B_c}\frac{e(x)^2}{w(x)d(x)}
 \le\kappa\sum_{x\in B_c}\frac{|\K(w\mu)(x)|^2}{w(x)d(x)}+Cw(c)\rho^{19},
 \label{eq:poi-block-to-energy}
\end{equation}
uniformly in $c$.

Fix one block $B_c$, and recall the reparametrization $u = u_x = 2(x-c)/\sqrt{c}$ in \eqref{eq:u-z}. By \eqref{eq:poi-kernel-factor}, for $x\in B_c$,
\begin{equation*}
 \frac{e(x)}{w(c)\Poi(x;c)}=H_c(u_x)-W_c(u_x)F_c(u_x), \qquad W_c(u):=\frac{w(c+u\sqrt c/2)}{w(c)}. 
\end{equation*}
Define
\[
 \Omega_c(x):=\frac{\Poi(x;c)^2}{d(x)},\qquad
 \norm{Q}_c^2:=\sum_{x\in B_c}|Q(u_x)|^2\Omega_c(x).
\]
Under this notation,
\begin{align*}
 \sum_{x\in B_c}\frac{e(x)^2}{w(x)d(x)}
 &=w(c)\sum_{x\in B_c}\frac{|H_c(u_x)-W_c(u_x)F_c(u_x)|^2}{W_c(u_x)}\Omega_c(x),\\
 \sum_{x\in B_c}\frac{|\K(w\mu)(x)|^2}{w(x)d(x)}
 &=w(c)\sum_{x\in B_c}\frac{|H_c(u_x)|^2}{W_c(u_x)}\Omega_c(x).
\end{align*}
By \eqref{eq:poi-w-slow}, $e^{-\lambda/(8R)}\le W_c(u_x)\le e^{\lambda/(8R)}$ for $x\in B_c$.  In particular, $1/2\le W_c(u_x)\le2$.  It is therefore enough to prove
\begin{equation}
 \norm{H_c-W_cF_c}_c^2\le\frac\kappa4\norm{H_c}_c^2+C\rho^{19}.
 \label{eq:poi-one-block}
\end{equation}

Take $P=P_{c,k}$ from \prettyref{lem:poi-poly}.  As in \eqref{eq:commutator-decomp}, we use the decomposition
\begin{equation*}
 H_c-W_cF_c
 =(H_c-S_c(D)P)+(S_c(D)P-P)+(1-W_c)P+W_c(P-F_c),
\end{equation*}
and bound these terms separately.
\begin{enumerate}
\item For the first term $H_c-S_c(D)P$, \prettyref{lem:poi-poly} shows that $\norm{H_c-S_c(D)P}_{L_\infty([-1,1])}\le\rho^{10}$.  Since $\Poi(x;c)\le m_x$ and $d(x)\ge\rho m_x$, we have $\Omega_c(x)\le m_x/\rho$, and $\sum_{x\in B_c}m_x\le C$ by \eqref{eq:poi-counting}.  As $|u_x|\le1$ on $B_c$, every bounded $Q$ satisfies
\begin{equation}
 \norm{Q}_c\le C\rho^{-1/2}\norm{Q}_{L_\infty([-1,1])}.
 \label{eq:poi-Omega-upper}
\end{equation}
This implies that $\norm{H_c-S_c(D)P}_c\le C\rho^{19/2}$.
\item For the second term $S_c(D)P-P$, we first compare $\Omega_c$ with a constant on the block.  Since $\lambda\sqrt{\log(1/\rho)}=1$, \prettyref{lem:poi-floor-score} gives
\[
 \K\nu(x)+\rho m_x\asymp\K\nu(c)+\rho m_c,\qquad x\in B_c.
\]
Simple algebra also shows that $\Poi(x;c)^2\asymp \Poi(c;c)^2 \asymp c^{-1}$ for $x\in B_c$. Combining these bounds gives
\begin{equation*}
 \Omega_c(x)\asymp\frac1{c\{\K\nu(c)+\rho m_c\}},
 \qquad x\in B_c.
\end{equation*}
Applying \prettyref{lem:poi-discrete-markov} and comparing the weighted and unweighted norms yields
\begin{equation*}
 \norm{P^{(r)}}_c\le C\left(\frac{Ck^2}{\lambda}\right)^r\norm{P}_c,
 \qquad 0\le r\le k.
\end{equation*}
Thus, by $\beta_{c,0}=1$ and the coefficient bound \eqref{eq:poi-w-analytic},
\begin{equation}
 \norm{S_c(D)P-P}_c
 \le\sum_{r=1}^k|\beta_{c,r}|\norm{P^{(r)}}_c
 \le CC_{\rm w}\sum_{r=1}^k\left(\frac{Ck^2}{r_0\lambda R}\right)^r\norm{P}_c
 \le\frac C{A_0}\norm{P}_c,
 \label{eq:poi-SDP-operator-small}
\end{equation}
by choosing $A_0$ large enough. 
\item For the third term $(1-W_c)P$, since $|\sqrt{c+u\sqrt{c}/2}-\sqrt{c}|\le |u|/2$, \eqref{eq:poi-w-slow} gives
\[
 \max_{x\in B_c}|1-W_c(u_x)|\le e^{|u_x|/(2R)}-1 \le\frac C{A_0}.
\]
Its norm is consequently at most $(C/A_0)\norm{P}_c$.
\item For the last term $W_c(P-F_c)$, \prettyref{lem:poi-poly} and \eqref{eq:poi-Omega-upper} give $\norm{P-F_c}_c\le C\rho^{19/2}$.  As $W_c\le2$ on the block, we have $\norm{W_c(P-F_c)}_c\le C\rho^{19/2}$.
\end{enumerate}
Combining the four bounds gives
\[
 \norm{H_c-W_cF_c}_c\le\frac C{A_0}\norm{P}_c+C\rho^{19/2}.
\]
The bound on $\norm{H_c-S_c(D)P}_c$ and \eqref{eq:poi-SDP-operator-small} give
\[
 \norm{P}_c
 \le\norm{P-S_c(D)P}_c+\norm{S_c(D)P-H_c}_c+\norm{H_c}_c
 \le\frac C{A_0}\norm{P}_c+C\rho^{19/2}+\norm{H_c}_c.
\]
Choosing a large enough $A_0$ with $C/A_0\le1/2$, this implies $\norm{P}_c\le2\norm{H_c}_c+C\rho^{19/2}$.  Substituting this bound into the preceding estimate and using $(u+v)^2\le2u^2+2v^2$ gives
\[
 \norm{H_c-W_cF_c}_c^2\le\frac C{A_0^2}\norm{H_c}_c^2+C\rho^{19}.
\]
Choosing a large enough $A_0$ with $C/A_0^2\le\kappa/4$ proves \eqref{eq:poi-one-block}, and hence \eqref{eq:poi-block-to-energy}.

Finally, we sum \eqref{eq:poi-block-to-energy} over the blocks. Since each block has $\#B_c\asymp\lambda\sqrt c$ counts with $m_x\asymp c^{-1/2}$, and $w(x)\ge w(c)/2$ on it, we have $\lambda w(c)\le C\sum_{x\in B_c}m_xw(x)$.  By \eqref{eq:poi-w-sum}, the sum of the remainder is therefore
\[
 \rho^{19}\sum_cw(c)
 \le\frac{C\rho^{19}}\lambda\sum_{x\ge0}m_xw(x)
 \le C\rho^{19}A_0\log^4(1/\rho)
 \le C\rho^{10}
\]
for $\rho$ small enough.  Together with \eqref{eq:poi-small-counts}, this proves \prettyref{prop:poi-commutator}.

\subsection{Proof of \texorpdfstring{\prettyref{lem:poi-statistical}}{Lemma \getrefnumber{lem:poi-statistical}}}
\label{app:proof-poi-statistical}

For this proof, write
\[
\begin{aligned}
 d(x)&:=p_H(x)+v_{H,w}(x)/2+\rho m_x,\\
 \mathcal E_{H,w,\rho}&:=\sum_{x\in\mathbb N}
 \frac{|v_{H,w}(x)-w(x)v_H(x)|^2}{w(x)d(x)}.
\end{aligned}
\]

We first collect several facts.  The measure $\nu_H=(1-w/2)H+(w/2)G^\star$ of \eqref{eq:midpoint-mixture} is nonnegative with mass at most $3/2$, and $\K\nu_H+\rho m_x=d$.  As in \eqref{eq:midpoint-lower} and \eqref{eq:midpoint-upper},
\[
 \frac{\K(wG^\star)+\K(wH)}2+\rho m_x\le d\le p_H+p_{G^\star}+\rho m_x.
\]
In particular $|v_{H,w}|\le2d$ and $|\psi_{H,\rho}(\cdot;v_w)|\le2$.

\paragraph{Proof of \eqref{eq:poi-empirical}.}  The proof is identical to that of \prettyref{lem:regularized-Pn}. The only difference is that the data-dependent measure $\zeta_\rho=\rho\sum_{i=1}^n\delta_{X_i}$ now has mass $n\rho$ and satisfies $\K\zeta_\rho(X_i)\ge\rho \Poi(X_i;X_i)=\rho m_{X_i}$, explaining the change from $\rho$ to $\rho m_x$. 

\paragraph{Proof of \eqref{eq:poi-curvature}.}  The same computation of \eqref{eq:population-identity}, with $\rho m_x$ in place of $\rho$, gives
\begin{equation}
 P\psi_{H,\rho}(\cdot;v_w)-\Delta_{H,w}
 \ge\frac12\mathcal A_{H,w,\rho}-\sqrt{\mathcal E_{H,w,\rho}\mathcal A_{H,w,\rho}}-\rho\sum_{x\ge0}\frac{m_xv_{H,w}(x)}{d(x)}.
 \label{eq:poi-population-identity}
\end{equation}
For the second term, we apply \prettyref{prop:poi-commutator} with $\mu=G^\star-H$ and $\nu=\nu_H$.  With $\kappa=\frac1{16}$, it gives
\begin{equation}
 \mathcal E_{H,w,\rho}\le\frac1{16}\mathcal A_{H,w,\rho}+C\rho^{10},
 \label{eq:poi-energy}
\end{equation}
and therefore $\sqrt{\mathcal E_{H,w,\rho}\mathcal A_{H,w,\rho}}\le\frac14\mathcal A_{H,w,\rho}+C\rho^{10}$ as in the proof of \prettyref{lem:curvature-variance-loss}.  For the last term, 
\begin{align}
 \rho\sum_{x\ge0}\frac{m_x|v_{H,w}(x)|}{d(x)}
 &\stepa{\le}\Bigl(\mathcal A_{H,w,\rho}\cdot\rho^2\sum_{x\ge0}\frac{w(x)m_x^2}{d(x)}\Bigr)^{1/2}
 \stepb{\le}\Bigl(\rho\mathcal A_{H,w,\rho}\sum_{x\ge0}m_xw(x)\Bigr)^{1/2}\notag\\
 &\stepc{\le}\frac18\mathcal A_{H,w,\rho}+C\rho\log^{7/2}(1/\rho).
 \label{eq:poi-floor-error}
\end{align}
Here (a) is the Cauchy--Schwarz inequality, (b) follows from $d\ge\rho m_x$, and (c) uses \eqref{eq:poi-w-sum}, the AM-GM inequality $\sqrt{uv}\le u/8+2v$ and the choice of $R=A_0\log^{5/2}(1/\rho)$.  A combination of these three terms proves \eqref{eq:poi-curvature}, with $c=1/8$.

\paragraph{Proof of \eqref{eq:poi-variance}.}  As in \eqref{eq:d-dominates}, we claim that $d(x)\ge\frac16w(x)p_{G^\star}(x)$.  When $|\sqrt x-\sqrt\theta|\le R$, \eqref{eq:poi-w-slow} implies $w(\theta)\ge\frac13w(x)$.  Otherwise \eqref{eq:poi-kernel-tail} gives $\Poi(x;\theta)\le m_xe^{-R^2}\le\rho m_x$ for sufficiently small $\rho$.  Hence $\K(wG^\star)(x)\ge\frac13w(x)\{p_{G^\star}(x)-\rho m_x\}$, and
\[
 d(x)\ge\frac12\K(wG^\star)(x)+\rho m_x\ge\frac16w(x)p_{G^\star}(x).
\]
Therefore
\[
 P\{\psi_{H,\rho}(\cdot;v_w)^2\}
 =\sum_{x\ge0}\frac{v_{H,w}(x)^2}{w(x)d(x)}\cdot\frac{w(x)p_{G^\star}(x)}{d(x)}
 \le6\mathcal A_{H,w,\rho}.
\]

\paragraph{Proof of \eqref{eq:poi-loss}.}  By \eqref{eq:poi-interval} and \eqref{eq:poi-w-slow}, $w\ge e^{-1/(2R)}\ge e^{-1/2}$ on $I$.  The chain of inequalities in the proof of \eqref{eq:local-H-final} applies with sums over $\mathbb N$ and $\rho m_x$ in place of $\rho$.  The additive term $\rho$ of its step (c), which used $|I|\le1$, becomes a sum over the counts in $I$:
\[
 H^2(p_{G^\star},p_H;I)
 \le C(\mathcal A_{H,w,\rho}+\mathcal E_{H,w,\rho})
       +\rho\sum_{x\in I\cap\mathbb N}m_x.
\]
By \eqref{eq:poi-interval} and \eqref{eq:poi-counting}, $\sum_{x\in I\cap\mathbb N}m_x\le C$, and \eqref{eq:poi-energy} completes the proof.

\subsection{Proof of \texorpdfstring{\prettyref{lem:poi-entropy}}{Lemma \getrefnumber{lem:poi-entropy}}}
\label{app:proof-poi-entropy}

As in the proof of \prettyref{lem:score-entropy}, we first restrict the cover to a bounded interval.  By \eqref{eq:poi-kernel-tail} and \eqref{eq:poi-S-envelope}, we have $w(\theta)\Poi(x;\theta)\le Cw(x)m_x$, and hence
\begin{equation}
 |v_{H,w}(x)|\le Cw(x)m_x.
 \label{eq:poi-h-envelope}
\end{equation}
Since $d\ge\rho m_x$, \eqref{eq:poi-w-window} shows that $|\psi_{H,\rho}(x;v_w)|\le Cw(x)/\rho\le C\rho^3$ for $x$ outside
\[
 J=\{x\in\mathbb N:|\sqrt x-\sqrt{x_0}|\le C_{\rm w}R\log(1/\rho)\}.
\]
This is at most $\rho/2$ for sufficiently small $\rho$, and thus it suffices to cover the criterion functions on $J$ to accuracy $\rho$.

Next we use the following approximation result.  Put $L=\log(1/\rho)$, $\eta=\rho^4$, $T=2\sqrt L$ and $k=\lceil C_0L\rceil$ for a large enough constant $C_0>0$, and let
\[
 J^\circ=\bigl[(\sqrt{x_0}-C_{\rm w}RL-T)_+,\sqrt{x_0}+C_{\rm w}RL+T\bigr],
 \qquad S=\{\theta\ge0:\sqrt\theta\in J^\circ\}.
\]
For every subprobability measure $\nu$ on $\R_+$, there is a discrete subprobability measure $\nu^\circ$ supported on $S$ such that
\begin{equation}
 \#\supp(\nu^\circ)\le N_*\le C(1+RL/T)L\le CL^4,
 \qquad
 \max_{x\in J}\frac{|\K\nu(x)-\K\nu^\circ(x)|}{m_x}\le C\eta.
 \label{eq:poi-moment-matching}
\end{equation}
This is essentially the local moment-matching result of Shen and Wu \cite[Lemma~8]{shen2022empirical}, with two refinements: the additional factor $m_x$ in \eqref{eq:poi-moment-matching}, and an improved polynomial degree $O(L)$ rather than $O(L^2)$ per interval.  We give the proof of \eqref{eq:poi-moment-matching} for completeness. 

Write $q_x(\theta)=\Poi(x;\theta)/m_x$.  First replace $\nu$ by its restriction to $S$.  For $x\in J$ and $\theta\notin S$, the definition of $S$ gives $|\sqrt\theta-\sqrt x|\ge T$, so \eqref{eq:poi-kernel-tail} yields
\[
 \int_{S^c}q_x(\theta)\,d\nu(\theta)
 \le e^{-T^2}\nu(S^c)\le\eta.
\]
Following the partition and moment matching arguments in \cite[(5.2)--(5.3)]{shen2022empirical}, let $I_i=[i^2T^2,(i+1)^2T^2)$, $i\in\mathbb N$, and $\nu_i=\nu|_{S\cap I_i}$, with mass $\alpha_i$.  Carath\'eodory's theorem gives a measure $\nu_i^\circ$ supported on the closure of $S\cap I_i$, with at most $k+1$ atoms and
\[
 \int\theta^\ell\,d\nu_i^\circ(\theta)=\int\theta^\ell\,d\nu_i(\theta),
 \qquad 0\le\ell\le k.
\]
We set $\nu^\circ=\sum_i\nu_i^\circ$; in particular, $\nu_i^\circ(\R_+)=\alpha_i$ and $\sum_i\alpha_i\le1$.

Fix $x\in J\cap I_j$. We aim to bound $|\int q_x\,d(\nu_i-\nu_i^\circ)|$ for every $i$, and we start with the simple case $|i-j|\ge2$.  For every $\theta$ in the support of either $\nu_i$ or $\nu_i^\circ$, $|\sqrt\theta-\sqrt x|\ge T$ and hence $q_x(\theta)\le\eta$.  Thus
\[
 \left|\int q_x\,d(\nu_i-\nu_i^\circ)\right|
 \le\int q_x\,d(\nu_i+\nu_i^\circ)\le2\eta\alpha_i.
\]
It remains to obtain the same bound for $|i-j|\le1$ by polynomial approximation.

To this end, we develop two upper bounds of $|\partial_\theta^r\Poi(x;\theta)|$ for all $r\ge 1$. For the first bound, iterating $\partial_a\Poi(n;a)=\Poi(n-1;a)-\Poi(n;a)$ gives (for $n<0$, define $\Poi(n;a)=0$)
\begin{equation}\label{eq:derivative-bound-1}
 \partial_a^r\Poi(n;a)=\sum_{\ell=0}^r(-1)^{r-\ell}\binom r\ell\Poi(n-\ell;a),
 \qquad
 |\partial_a^r\Poi(n;a)|\le\sum_{\ell=0}^r\binom r\ell=2^r,
\end{equation}
for $a\ge0$. For $a>0$, Poisson--Charlier orthogonality \cite[(6.7)--(6.8)]{shen2022empirical} and Cauchy--Schwarz give
\[
\begin{aligned}
 \sum_{n\ge0}|\partial_a^r\Poi(n;a)|
\le\left(\sum_{n\ge0}\frac{|\partial_a^r\Poi(n;a)|^2}{\Poi(n;a)}\right)^{1/2}
       \left(\sum_{n\ge0}\Poi(n;a)\right)^{1/2}=\sqrt{r!}\,a^{-r/2}. 
\end{aligned}
\]
Using a Poisson convolution trick $\Poi(\theta)=\Poi(\theta/2)*\Poi(\theta/2)$, we can apply this $\ell_1$ bound and $\sup_n\Poi(n;a)\le C(1+a)^{-1/2}$ to get
\begin{align}
 |\partial_\theta^r\Poi(x;\theta)|
 &=\left|\sum_{n=0}^x
   \left.\partial_a^r\Poi(n;a)\right|_{a=\theta/2}\Poi(x-n;\theta/2)\right| \notag \\
 &\le\sup_{n\ge0}\Poi(n;\theta/2)\cdot\sqrt{r!}\left(\frac2\theta\right)^{r/2}
 \le\frac{C\sqrt{r!}}{\sqrt{1+\theta}}\left(\frac2\theta\right)^{r/2}.\label{eq:derivative-bound-2}
\end{align}

For $|i-j|\le1$, let $P_{x,i,k}$ be the degree-$k$ Taylor polynomial of $q_x$ at the left endpoint of $I_i$. Using the derivative bounds \eqref{eq:derivative-bound-1} for $j=0,1$ and \eqref{eq:derivative-bound-2} for $j\ge 2$, we have
\[
\begin{aligned}
 \sup_{\theta\in I_i}|q_x(\theta)-P_{x,i,k}(\theta)|
 &\le\frac{|I_i|^{k+1}}{(k+1)!\,m_x}\sup_{\theta\in I_i}|\partial_\theta^{k+1}\Poi(x;\theta)|\\
 &\le
 \begin{cases}
 C(CT)^{k+1}/\sqrt{(k+1)!} &j\ge2\\
 CT(CT^2)^{k+1}/(k+1)! &j=0,1
 \end{cases} \le\eta.
\end{aligned}
\]
Here when $j\ge 2$, we have $x\asymp \theta\asymp i^2T^2$ for all $\theta\in I_i$, and $|I_i|\asymp iT^2$; when $j=0, 1$, we have $x, |I_i|=O(T^2)$, and $m_x^{-1}\asymp (1+x)^{1/2} = O(T)$. The last inequality uses $O(T^2+\log(1/\eta))=O(L)$ and $k=\lceil C_0L\rceil$ for a large enough $C_0>0$. Therefore, since $\nu_i$ and $\nu_i^\circ$ match the first $k$ moments, we have
\[
 \left|\int q_x\,d(\nu_i-\nu_i^\circ)\right|
 =\left|\int(q_x-P_{x,i,k})\,d(\nu_i-\nu_i^\circ)\right|
 \le2\eta\alpha_i.
\]
Combining the truncation error with the bounds for all intervals yields
\[
 \max_{x\in J}\frac{|\K\nu(x)-\K\nu^\circ(x)|}{m_x}
 \le\eta+2\eta\sum_i\alpha_i\le3\eta.
\]
Finally, $|J^\circ|=O(RL)$, so only $O(1+RL/T)$ intervals meet $S$.  At most $k+1=O(L)$ atoms per interval give the support bound in \eqref{eq:poi-moment-matching}.

We apply \eqref{eq:poi-moment-matching} separately to $H$ and $wH$, round each atom location (in the $\sqrt{\theta}$ coordinate) to a grid of mesh $\eta$ in the interval $J^\circ$, and round each mass down to a multiple of $\eta/N_*$. The arguments in \cite[Lemma 9]{shen2022empirical} justify that rounding the mass only adds $O(\eta)$ to the errors. To justify location rounding under the square-root coordinate, recall $q_x(\theta)=\Poi(x;\theta)/m_x$.  For $x\ge 0$ and $s>0$, its explicit formula and \eqref{eq:poi-kernel-tail} give
\[
 \left|\frac{d}{ds}q_x(s^2)\right|
 =2\left|\frac xs-s\right|q_x(s^2)
 \le
 \begin{cases}
 6|s-\sqrt x|e^{-(s-\sqrt x)^2},&s\ge\sqrt x/2,\\
 4\sqrt x(e/4)^x,&0<s<\sqrt x/2.
 \end{cases}
\]
Both bounds are uniform in $x,s$, thus $q_x(\theta)$ is uniformly Lipschitz in $\sqrt\theta$ and bounded by one, and rounding adds $O(\eta)$ to the errors.

As a result, we obtain finite sets $\mathcal N_1,\mathcal N_2$ of subprobability measures with
\[
 \log|\mathcal N_1|+\log|\mathcal N_2|\le CN_*L\le CL^5,
\]
and, for every $H$, a pair $(H_1,H_2)\in\mathcal N_1\times\mathcal N_2$ satisfying
\[
 \max_{x\in J}\frac{|p_H(x)-p_{H_1}(x)|}{m_x}
 +\max_{x\in J}\frac{|\K(wH)(x)-\K H_2(x)|}{m_x}\le C\eta.
\]
This is the counterpart of \eqref{eq:qb-net} in the proof of \prettyref{lem:score-entropy}. As in \prettyref{app:proof-score-entropy}, this gives an improper cover of $\{\psi_{H,\rho}(\cdot;v_w): H\in \cP(\R_+)\}$ with covering radius at most $C\eta/\rho\le\rho/2$ under $L_\infty(J)$, and passing to a proper cover and using the tail bound outside $J$ proves the lemma. 

\section{The compound setting}
\label{app:compound}

In the compound (i.n.i.d.) setting, let $\theta_1,\ldots,\theta_n\in\R$ be deterministic, and suppose that
$X_i\sim N(\theta_i,1)$ independently.  Write
\[
 G_n=\frac1n\sum_{i=1}^n\delta_{\theta_i},\qquad
 p_{G_n}(x)=\frac1n\sum_{i=1}^n\phi(x-\theta_i),\qquad
 \Pp_{\boldsymbol\theta}=\bigotimes_{i=1}^n N(\theta_i,1).
\]
We continue to fit the mixture likelihood $P_n\log p_G$, and use exactly
the set $\mathcal M_n(\varepsilon_n)$ in \eqref{eq:approx-MLE}.
We claim that all our results extend to approximate MLEs in the compound setting, with $G^\star$ replaced by $G_n$. For simplicity, we prove only the counterpart of \prettyref{thm:local-gaussian} below.

\begin{theorem}
\label{thm:local-gaussian-compound}
There exists an absolute constant $C<\infty$ such that, for every
$n\ge2$, every deterministic vector $\boldsymbol\theta\in\R^n$, every
$\delta\in(0,1)$, every deterministic $\varepsilon_n\ge0$, and every
deterministic interval $I=[a,b]\subseteq\R$ with $b-a\le1$,
\begin{equation*}
 \Pp_{\boldsymbol\theta}\Bigl\{
 \sup_{\widetilde G\in\mathcal M_n(\varepsilon_n)}
 H^2(p_{\widetilde G},p_{G_n};I) >C\Big(\frac{\log^5 n+\log(1/\delta)}n
+\varepsilon_n\Big)\Bigr\}\le\delta.
\end{equation*}
\end{theorem}

\begin{proof}
We follow the proof in \prettyref{sec:proof-local}, replacing $G^\star$ by $G_n$ and the population operator $P$ by
\begin{equation}
 \overline P_n f
 =\frac1n\sum_{i=1}^n\E_{\boldsymbol\theta}[f(X_i)]
 =\int f(x)p_{G_n}(x)\,dx.
 \label{eq:compound-population}
\end{equation}
All auxiliary parameters are chosen as before. We verify that properties \prettyref{property:final-1}--\prettyref{property:final-5} and the uniform concentration bound in \prettyref{lem:score-concentration} remain valid: 
\begin{enumerate}
 \item Property \prettyref{property:final-1} (empirical mean):
 The proof of \prettyref{lem:regularized-Pn} holds for every sample $X^n$ and every approximate MLE, without any assumption on the joint distribution of the observations.

 \item Properties \prettyref{property:final-2}--\prettyref{property:final-4} (population moments and local Hellinger loss):
 The deterministic bounds in \prettyref{lem:curvature-variance-loss} hold for every $G^\star\in\cP(\R)$, hence also for $G_n$, with $P$ replaced by $\overline P_n$.

 \item Property \prettyref{property:final-5} (metric entropy):
 The proof of \prettyref{lem:score-entropy} applies uniformly over all fixed $G^\star\in\cP(\R)$, so it also applies to $G_n$.

 \item Uniform concentration:
 The only change in \prettyref{lem:score-concentration} is to apply Bernstein's inequality to i.n.i.d. observations. Fix the vector $\boldsymbol\theta$, and let $\mathcal N$ be the deterministic proper $\rho$-net supplied by \prettyref{lem:score-entropy}. For each $f\in\mathcal N$, the variables
 \[
  Z_i=\E_{\boldsymbol\theta}[f(X_i)]-f(X_i)
 \]
 are independent and centered. Since $\|f\|_\infty\le2$, they satisfy $|Z_i|\le4$ and
 \[
  \sum_{i=1}^n\Var_{\boldsymbol\theta}(f(X_i))
  \le\sum_{i=1}^n\E_{\boldsymbol\theta}[f(X_i)^2]
  =n\overline P_n f^2.
 \]
 Bernstein's inequality therefore gives
 \[
  (\overline P_n-P_n)f
  \le\sqrt{\frac{2t\overline P_n f^2}{n}}+\frac{4t}{3n}
 \]
 with probability at least $1-e^{-t}$. Taking $t=\log|\mathcal N|+u$ and repeating the union bound and approximation argument in \prettyref{lem:score-concentration} yields the same uniform concentration bound, with $P$ replaced by $\overline P_n$.
\end{enumerate}
The argument in \prettyref{subsec:proof-local-main} then proves \prettyref{thm:local-gaussian-compound}, with constants uniform in $\boldsymbol\theta$.
\end{proof}

\section{Fisher's species problem: Proof of \texorpdfstring{\prettyref{thm:fisher}}{Theorem \getrefnumber{thm:fisher}}}\label{app:fisher}
Throughout the proof we write $K = n^3$. We begin with an additional assumption that $|\mathcal X| \le K$, and defer the case of general $\mathcal X$ to the end of the proof. By padding $\mathcal X$ with zero-probability symbols, we may assume that $\mathcal X = [K]$. Since $\sum_{j\ge 1}\Phi_j\le |\mathcal X| = K$, the estimator $\widehat G$ defined in \eqref{eq:NPMLE-fisher} is always the Poisson mixture NPMLE fitted to the observed histogram $\{N_x\}_{x\in [K]}$. We also recall that the true mixing distribution is
\begin{align*}
G^\star := \frac{1}{K}\sum_{x\in \mathcal X} \delta_{np_x}. 
\end{align*}

Motivated by the argument in \cite[Section 5.2]{polyanskiy2019dualizing}, we construct the following function: 
\begin{align}\label{eq:Fz}
F(z) &= \frac{K}{n}\int_{\R_+} \bpth{\sum_{j\ge 1} \Poi(j;\theta)z^{j-1}} d(G^\star-\widehat{G})(\theta) \notag \\
&= \frac{K}{n}\int_{\R_+} \frac{e^{(z-1)\theta}-e^{-\theta}}{z} d(G^\star-\widehat{G})(\theta) \qquad \text{on } \Rea(z)\le 1.  
\end{align}
By simple algebra, we have
\begin{align}\label{eq:complex-inequality}
\left| \frac{e^{(z-1)\theta}-e^{-\theta}}{z} \right| \le 1-e^{-\theta}, \qquad \text{for }\Rea(z) \le 1.
\end{align}
Since the integrand is entire in $z$ for every $\theta\ge 0$ and uniformly bounded for all $\Rea(z)\le 1$, dominated convergence, Fubini, and Morera imply that $F(z)$ is holomorphic on $\Rea(z)<1$. In addition, 
\begin{align}\label{eq:Fat-r}
F(-r) = K\int_{\R_+} \frac{e^{-\theta}(1-e^{-r\theta})}{nr} d(G^\star-\widehat{G})(\theta) = \frac{\E[U] - \widehat{U}^{\rm NPMLE}}{m}. 
\end{align}
In the sequel, we will upper bound $\sup_{\Rea(z)\le 1}|F(z)|$ and $\sup_{|z|\le 1} |F(z)|$, and use the same complex interpolation argument as in \cite{polyanskiy2019dualizing} to bound $|F(-r)|$. 

\paragraph{Upper bound on $\sup_{\Rea(z)\le 1}|F(z)|$.} By \eqref{eq:Fz} and \eqref{eq:complex-inequality}, for $\Rea(z)\le 1$ we have
\begin{align*}
|F(z)| \le \frac{K}{n}\int_{\R_+} (1-e^{-\theta}) d(G^\star+\widehat{G})(\theta) \le \frac{K}{n}\int_{\R_+} \theta d(G^\star + \widehat{G})(\theta). 
\end{align*}
It is clear that the mean of $G^\star$ is $\frac{1}{K}\sum_{x} np_x = \frac{n}{K}$. For the mean of $\widehat{G}$, it is well-known, e.g. in \cite[Sec 3.1.1]{bohning2005nonparametric}, from the first-order optimality (KKT) condition of the NPMLE that
\begin{align}\label{eq:NPMLE-mean}
\int_{\R_+} \theta d\widehat{G}(\theta) = \frac{1}{K}\sum_{x\in [K]} N_x = \frac{N}{K}. 
\end{align}
Combining these two identities gives
\begin{align}\label{eq:complex-line}
\sup_{\Rea(z)\le 1} |F(z)| \le 3 \qquad \text{on } \{N \le 2n\}. 
\end{align}

\paragraph{Upper bound on $\sup_{|z|\le 1} |F(z)|$.} For $|z|\le 1$, Fubini's theorem allows us to interchange the sum and the integral in the first line of \eqref{eq:Fz}. As a result, 
\begin{align*}
\sup_{|z|\le 1} |F(z)| &\le \frac{K}{n} \sum_{j\ge 1} |p_{G^\star}(j) - p_{\widehat{G}}(j)| \\
&\le \frac{K}{n} \bpth{\underbrace{\sum_{j\ge 1} \frac{1}{j}(\sqrt{p_{G^\star}(j)}-\sqrt{p_{\widehat G}(j)})^2}_{=:S_1}}^{1/2} \bpth{\underbrace{\sum_{j\ge 1} j(\sqrt{p_{G^\star}(j)}+\sqrt{p_{\widehat G}(j)})^2}_{=:S_2}}^{1/2}
\end{align*}
by Cauchy--Schwarz. For $S_2$, since the means of $p_G$ and $G$ are the same, the analysis above gives
\begin{align*}
S_2 \le 2\sum_{j\ge 1} j(p_{G^\star}(j) + p_{\widehat{G}}(j)) = \frac{2n}{K}\pth{1+\frac{N}{n}} \le \frac{6n}{K} \qquad \text{on } \{N\le 2n\}. 
\end{align*}
For $S_1$, partition $[1,\infty)$ into intervals $I_\ell = [\ell^2,(\ell+1)^2)$, $\ell\ge 1$, so that $S_1\le \sum_{\ell\ge 1} H^2(p_{G^\star},p_{\widehat G}; I_\ell)/\ell^2$. Since each $I_\ell$ has unit length in the square-root coordinate, the local guarantee in \prettyref{thm:local-poisson} (adapted to the compound setting as in \prettyref{app:compound}) implies that
\begin{align*}
\E[S_1] \le \frac{C\log^5 K}{K} \sum_{\ell\ge 1} \frac{1}{\ell^2} = O\bpth{\frac{\log^5 n}{K}}. 
\end{align*}
As a result, 
\begin{align}\label{eq:complex-disk}
\E\bqth{ \mathbf{1}_{\{N\le 2n\}} \sup_{|z|\le 1} |F(z)|^2 } \le \frac{C\log^5 n}{n}. 
\end{align}

\paragraph{Complex interpolation.} We use the following complex interpolation lemma that bounds $|F(-r)|$ in terms of $\sup_{\Rea(z)\le 1}|F(z)|$ and $\sup_{|z|\le 1} |F(z)|$. This follows from the proof of \cite[Lemma~14]{polyanskiy2019dualizing} via a conformal map and Hadamard's three-lines theorem.

\begin{lemma}\label{lem:complex-interpolation}
Let $F$ be holomorphic on $\Rea(z)<1$, with $\sup_{\Rea(z)\le 1} |F(z)|\le B$ and $\sup_{|z|\le 1} |F(z)|\le \varepsilon$. Then for $r>0$, 
\begin{align*}
|F(-r)| \le B^{1-\alpha} \varepsilon^{\alpha}, \qquad \alpha:= \frac{2}{\max\{2,1+r\}}
. \end{align*}
\end{lemma}

Applying \prettyref{lem:complex-interpolation} to \eqref{eq:complex-line} and \eqref{eq:complex-disk} yields
\begin{align*}
\E\qth{\mathbf{1}_{\{N\le 2n\}}|F(-r)|^2} \le C\bpth{\frac{\log^5 n}{n}}^{\frac{2}{\max\{2,1+r\}}}. 
\end{align*}
On the event $N>2n$, the same argument as in \eqref{eq:complex-line} shows that $|F(-r)|\le 1+N/n$. Integrating the tail of $N\sim \Poi(n)$ therefore gives
\begin{align*}
\frac{1}{m^2}\E\qth{(\E[U] - \widehat{U}^{\rm NPMLE})^2} \overset{\eqref{eq:Fat-r}}{=} \E[|F(-r)|^2] \le C\bpth{\frac{\log^5 n}{n}}^{\frac{2}{\max\{2,1+r\}}}. 
\end{align*}
Finally, since
\begin{align*}
\E[(U-\E[U])^2] = \Var(U) \le \sum_x e^{-np_x}(1-e^{-mp_x}) \le \sum_x mp_x = m, 
\end{align*}
the triangle inequality gives
\begin{align}\label{eq:final-guarantee}
\frac{1}{m^2}\E\qth{(U - \widehat{U}^{\rm NPMLE})^2} &\le \frac{2}{m^2}\E\qth{(\E[U] - \widehat{U}^{\rm NPMLE})^2} + \frac{2}{m^2}\E[(U-\E[U])^2] \notag \\
&= O_r\bpth{ \bpth{\frac{\log^5 n}{n}}^{\frac{2}{\max\{2,1+r\}}} }. 
\end{align}
This completes the proof of \prettyref{thm:fisher} under the additional assumption $|\mathcal X|\le K$. 

\paragraph{Dropping the assumption $|\mathcal X|\le K$.} In the general scenario where $|\mathcal X|$ might be $\infty$, we use a binning trick to reduce to the previous scenario with $|\mathcal X| \le K$. For each symbol $x\in \mathcal X$, we assign a uniformly random color $c(x)\in [K]$, independently for different $x\in \mathcal{X}$; the coloring map $c$ collapses the original distribution $(p_x)_{x\in \mathcal X}$ into a ``binned'' distribution $(q_k)_{k\in [K]}$ over a new domain $[K]$, with $q_k = \sum_{x: c(x)=k} p_x$. Now we redefine both the target $U_{\rm C}$ and the NPMLE-based estimator $\widehat{U}_{\rm C}^{\rm NPMLE}$ based on the colored observations, i.e., $U_{\rm C} = |\{c(X_1'),\dots,c(X_M')\}\backslash \{c(X_1),\dots,c(X_N)\}|$, and use the profile counts $\Phi_j$ of the colored observations in \eqref{eq:NPMLE-fisher}. Since the new domain size is $K$, \eqref{eq:final-guarantee} in our previous analysis shows that
\begin{align}\label{eq:colored-guarantee}
\frac{1}{m^2}\E\qth{(U_{\rm C} - \widehat{U}_{\rm C}^{\rm NPMLE})^2} = O_r\bpth{ \bpth{\frac{\log^5 n}{n}}^{\frac{2}{\max\{2,1+r\}}} }. 
\end{align}
Note that in general $U_{\rm C}\neq U$, and $\widehat{U}_{\rm C}^{\rm NPMLE}\neq \widehat{U}^{\rm NPMLE}$. A simple yet important observation is that both identities $U_{\rm C}= U$ and $\widehat{U}_{\rm C}^{\rm NPMLE}= \widehat{U}^{\rm NPMLE}$ hold on the event 
\begin{align*}
E := \{c(x)\neq c(x') \text{ whenever }x, x' \in \{X_1,\dots,X_N,X_1',\dots,X_M'\} \text{ are distinct}\}. 
\end{align*}
In other words, $E$ states that different symbols in $X_1,\dots,X_N,X_1',\dots,X_M'$ are assigned different colors. By our random color assignment, we have
\begin{align}\label{eq:prob-E}
\Pp(E^c\mid X_1,\dots,X_N,X_1',\dots,X_M') \le \frac{\binom{N+M}{2}}{K} \le \frac{(N+M)^2}{2K}.  
\end{align}
In addition, almost surely $0\le \widehat{U}^{\rm NPMLE} \le rN$: this is because of \eqref{eq:NPMLE-mean} and $0\le e^{-\theta}(1-e^{-r\theta})\le r\theta$ if $\sum_{j\ge 1}\Phi_j \le K$, and our choice of $\widehat G = \delta_0$ otherwise. Therefore, by \eqref{eq:colored-guarantee} and \eqref{eq:prob-E}, 
\begin{align*}
\frac{1}{m^2}\E\qth{(U - \widehat{U}^{\rm NPMLE})^2} &= \frac{1}{m^2}\E\qth{(U - \widehat{U}^{\rm NPMLE})^2 \mathbf{1}_{E}} + \frac{1}{m^2}\E\qth{(U - \widehat{U}^{\rm NPMLE})^2 \mathbf{1}_{E^c}} \\
&\le \frac{1}{m^2}\E\qth{(U_{\rm C} - \widehat{U}_{\rm C}^{\rm NPMLE})^2 \mathbf{1}_{E}} + \frac{1}{m^2}\E\qth{(M+rN)^2 \mathbf{1}_{E^c}}  \\
&\le \frac{1}{m^2}\E\qth{(U_{\rm C} - \widehat{U}_{\rm C}^{\rm NPMLE})^2} + \frac{1}{2m^2 K}\E\qth{(M+rN)^2(N+M)^2} \\
&= O_r\bpth{ \bpth{\frac{\log^5 n}{n}}^{\frac{2}{\max\{2,1+r\}}} } + O_r\bpth{\frac{n^2}{K}} = O_r\bpth{ \bpth{\frac{\log^5 n}{n}}^{\frac{2}{\max\{2,1+r\}}} }, 
\end{align*}
by our choice of $K=n^3$, as desired. 

\bibliographystyle{alpha}
\bibliography{refs}

\end{document}